\documentclass[11pt,a4paper]{article}
\usepackage[T1]{fontenc}
\usepackage{lmodern}
\usepackage{amsmath,amsthm,amssymb}
\usepackage[margin=27mm]{geometry}
\usepackage{microtype,enumitem,booktabs,array,xcolor,fancyhdr}
\definecolor{paperlink}{RGB}{0,0,114}
\usepackage{hyperref}
\hypersetup{colorlinks=true,linktoc=all,linkcolor=paperlink,citecolor=paperlink,urlcolor=paperlink,pdfstartview=Fit}
\setlist{leftmargin=2em,itemsep=.25em,topsep=.35em}
\newtheorem{theorem}{Theorem}[section]
\newtheorem{lemma}[theorem]{Lemma}
\newtheorem{corollary}[theorem]{Corollary}
\newtheorem{proposition}[theorem]{Proposition}
\theoremstyle{definition}
\newtheorem{example}[theorem]{Example}
\numberwithin{equation}{section}

\DeclareMathOperator{\rank}{rank}
\DeclareMathOperator{\cf}{cf}
\DeclareMathOperator{\Ord}{Ord}
\newcommand{\ZFC}{\mathsf{ZFC}}
\newcommand{\Pow}{\mathcal P}

\newcommand{\Sat}{\operatorname{Sat}}
\newcommand{\Con}{\operatorname{Con}}

\newcommand{\K}{\mathsf K}
\newcommand{\ZR}{\mathsf Z_{\rm r}}
\newcommand{\ZRC}{\mathsf{ZC}_{\rm r}}
\newcommand{\Dp}{\Delta^{\mathcal P}_0}
\newcommand{\Sp}{\Sigma^{\mathcal P}_2}

\newcommand{\Sep}{\mathsf{Sep}}
\newcommand{\Comp}{\mathsf{Comp}}
\newcommand{\Bound}{\mathsf{Bound}}
\newcommand{\Tail}{\operatorname{Tail}}
\newcommand{\Coll}{\mathsf{Coll}}
\newcommand{\one}{\mathsf{One}}
\newcommand{\unb}{\mathsf{Unb}}
\newcommand{\su}{\operatorname{Suit}}
\newcommand{\cl}[1]{\ulcorner #1\urcorner}
\newcommand{\WF}{\mathsf{WF}}

\title{How much set theory does a model\\of mathematics require?\\[.45em]
{\large Eventual truth and Collection in the cumulative hierarchy}}
\author{Mihai Prunescu\thanks{Research Center for Logic, Optimization and Security (LOS),
Faculty of Mathematics and Computer Science, University of Bucharest, Academiei 14,
RO-010014 Bucharest, Romania. \texttt{mihai.prunescu@gmail.com}.}
\thanks{Simion Stoilow Institute of Mathematics of the Romanian Academy, Research Unit 5,
P.O. Box 1-764, RO-014700 Bucharest, Romania. \texttt{mihai.prunescu@imar.ro}.}
\and Radu Negulescu\thanks{Independent Researcher.
\texttt{radu.negulescu@uwaterloo.ca}, \texttt{rnegules@gmail.com}.}}
\hypersetup{pdftitle={How much set theory does a model of mathematics require? Eventual truth and Collection in the cumulative hierarchy},
pdfsubject={Eventual truth and Collection in the cumulative hierarchy},
pdfkeywords={cumulative hierarchy, eventual truth, Loewenheim number, Hanf number, Separation, Collection, MSC 2020: 03E30, 03C62, 03C85, 03E35}}
\hypersetup{pdfauthor={Mihai Prunescu and Radu Negulescu},bookmarksnumbered=true}

\newtheorem{definition}[theorem]{Definition}
\begin{document}
\maketitle

\begin{abstract}
Which axioms suffice for a set to interpret all parameter-free definitions
whose values stabilize in the cumulative hierarchy? In ZFC let $u$ be
the first height realizing all eventual sentences and $s$ their least
common stabilization height.
We sharpen V\"a\"an\"anen's comparison $\ell_2<c_2$ to
$\ell_2<u<c_2<s$, where $c_2$ is the first $\Sigma_2$-correct height
and $\ell_2$ and $s$ are respectively the L\"owenheim and Hanf numbers
of full second-order logic. One formula eventually defines $c_2$ and has a smaller ordinal as its
unique value in $V_u$.
Over a weak ranked base, elementary agreement for every naturally
presented structure is equivalent to separation of disjoint classes
of integers defined by $\exists x\,\forall y$ over a subset-bounded
matrix. Recognition of eventual truth and stabilizing definitions is
equivalent to comprehension for these classes. Some level contains all
eventual values if and only if, for each such predicate, one ordinal
bounds the rank of a witness for every true integer instance. Over the respective ranked bases
the least sufficient ordinary schemes are $\Sigma_3$-Separation for an
abstract realization and $\Pi_2$-Collection for a well-founded one.
A countable transitive countermodel admits ordinary $\Pi_2$-Collection
with parameters on exactly its internally countable domains. We also
determine the Collection and Replacement bounds for obtaining higher
levels that recognize the eventual codes, and compare the consistency
strengths of requiring finitely many, a sequence, or unboundedly many
such levels.

\end{abstract}

\section{Which mathematics must a set contain?}\label{intro}

Imagine choosing a foundation immediately after Russell's paradox. A
universal set looks like a convenient domain for definitions, until one
asks for the set of its members that do not belong to themselves.
Separation already illustrates the restriction on comprehension. For a given set $a$, Separation gives a set $r_a$
with
\[
 \forall x\,[x\in r_a\ \longleftrightarrow\ (x\in a\ \land\ x\notin x)].
\]
Substituting $r_a$ for $x$ shows that $r_a\notin a$. If $a$ contained
every set, this conclusion would be impossible. For an ordinary set $a$
the power set of $a$ contains $r_a$, since $r_a$ is a subset of $a$.
Can an ordinary set, equipped with the ordinary membership relation,
still contain the number systems and other structures on which
mathematicians work?

We can ask the question with the benefit of the cumulative hierarchy.
In the language $\{\in,=\}$ its levels are given by
\[
 V_0=\varnothing,\qquad V_{\xi+1}=\mathcal P(V_\xi),\qquad
 V_\lambda=\bigcup_{\xi<\lambda} V_\xi
 \quad(\lambda\text{ a nonzero limit ordinal}).
\]
The set $V_\xi$ is the \emph{level of height $\xi$}. Earlier and
later levels have respectively smaller and larger heights. A level above an ordinal
$\gamma$ has height greater than $\gamma$. A property holds in every
sufficiently high level if it holds in $V_\xi$ for every $\xi$ greater than
or equal to some ordinal. A limit level has nonzero limit height. Satisfaction at a level means satisfaction
in $(V_\xi,\in)$. For a set $x$ its \emph{rank} is the ordinal
\[
  \rank(x)=\min\{\xi\in\Ord:x\in V_{\xi+1}\},\qquad
  x\in V_\eta\ \longleftrightarrow\ \rank(x)<\eta .
\]
Indeed, given $x\in V_\eta$, its hierarchy graph and bounded Separation on
$\eta+1$ give the least $\beta\le\eta$ with $x\in V_\beta$. This index is a successor, by the limit clause.
Thus $\rank(V_\xi)=\xi$ and $\rank(\xi)=\xi$ for an ordinal $\xi$.
Inside a model $M$ these terms refer to the hierarchy and ordinals of
$M$. We write $V_\xi^M$ when the distinction matters.
Each $V_\xi$ is transitive. If $a\in V_\xi$, every subset of $a$ is
already an element of $V_\xi$. For example, the subsets of a given set of rationals are the same in
every level containing that set.
The question of how a foundational theory represents an intended
structure was studied by Barton, M\"uller and Prunescu \cite{BMP}.
Here the comparison structures are the levels themselves.

\paragraph{The first realization in V\"a\"an\"anen's comparison.}
Call a parameter-free sentence \emph{eventual} if every sufficiently high
$V_\beta$ satisfies it. In ambient $\ZFC$, let $u$ be the first height at
which all eventual sentences hold and $s$ the least height from which
they hold at every level. Let $c_2$ be the least infinite limit $\gamma$
such that $V_\gamma$ agrees with $V$ on all ordinary $\Sigma_2$
formulas with parameters in $V_\gamma$. V\"a\"an\"anen proved
$\ell_2<c_2$ (his $t_2=c_2$), where $\ell_2$ is the supremum of the ordinals
$\alpha$ for which $x\in\alpha$ has a parameter-free $\Pi_2$ definition.
It is the L\"owenheim number of full second-order logic~\cite[Corollary~4.7(2)
and Lemma~5.8]{Vaa}. Theorem~\ref{sup-gap} locates $u$ strictly inside
this interval and gives the chain
\[
                            \ell_2<u<c_2<s .
\]
For $\ell_2<u$, one height $\gamma<u$ bounds every ordinal whose
membership predicate has such a $\Pi_2$ definition. Every satisfiable
second-order sentence has a full model on an ordinal below this same $\gamma$.
For $u<c_2$, the real of eventual sentence
codes serves as a parameter in a reflection argument. The classical
inequality $c_2<h$ gives $c_2<s$ once V\"a\"an\"anen's characterization
of the second-order Hanf number $h$ is shown to yield $h=s$%
~\cite[Corollary~5.7(1), Lemma~5.9 and Theorem~5.16]{Vaa}.

The same theorem gives a parameter-free formula with eventual value $c_2$.
The sentence asserting that it defines a unique ordinal is eventual, so it
holds in $V_u$. Its value there must be an ordinal below $u$.

\paragraph{A model that collects on exactly its countable domains.}
Corollary~\ref{domain} gives a countable transitive set $A$ with the
following property. For every $a\in A$, all instances of ordinary
$\Pi_2$-Collection on $a$, with arbitrary parameters in $A$, hold in $A$
exactly when $A$ contains an injection from $a$ into $\omega$.
For example, inside $A$ every real has a definition and a threshold from
which the formula has that real as its unique solution in every subsequent internal level, including the level at the threshold. If a single set
collected such witnesses for all its reals, one level above the collected
thresholds would suffice to evaluate all the definitions. Assigning to
each real its least defining code at that level would inject
$\mathcal P^A(\omega)$ into $\omega$ inside $A$, contrary to Cantor's
theorem. The same Collection scheme holds on $\omega$ in $A$, although
both domains are countable in the surrounding universe.

\paragraph{Eventual sentences and natural definitions.}
Write $V_\beta\models\sigma$ for $(V_\beta,\in)\models\sigma$. For a
formula $\psi(x)$ with no other free variable, put
\[
 \operatorname{Val}(\psi,\beta,a)\quad\Longleftrightarrow\quad
 a\in V_\beta\ \land\ \forall x\in V_\beta\,
           (V_\beta\models\psi[x]\ \longleftrightarrow\ x=a).
\]
All level indices are ordinals. With a fixed coding of formulas by
integers, introduce the following predicates on sentence codes and on codes of one-variable formulas, respectively.
\begin{align*}
 \cl{\sigma}\in N
   &\quad\Longleftrightarrow\quad
     \exists\alpha>0\ \forall\beta\geq\alpha\ (V_\beta\models\sigma),\\
 \operatorname{Out}(\cl{\psi},a)
   &\quad\Longleftrightarrow\quad
     \exists\alpha>0\ \forall\beta\geq\alpha\,
         \operatorname{Val}(\psi,\beta,a),\\
 \cl{\psi}\in F
   &\quad\Longleftrightarrow\quad \exists a\,\operatorname{Out}(\cl{\psi},a).
\end{align*}
For a sentence code $e=\cl{\sigma}$ and a one-variable formula
code $d=\cl{\psi}$ we use two \emph{stabilization predicates}.
For $\alpha\in\Ord$ they are
\[
\begin{aligned}
 \Tail(e,\alpha)&\ \Longleftrightarrow\
   0<\alpha\ \land\ \forall\beta\in\Ord\,
                 (\beta\ge\alpha\ \to\ V_\beta\models\sigma),\\
 \operatorname{StabVal}(d,\alpha,a)&\ \Longleftrightarrow\
   0<\alpha\ \land\ \forall\beta\in\Ord\,
        (\beta\ge\alpha\ \to\operatorname{Val}(\psi,\beta,a)).
\end{aligned}
\]
A positive ordinal $\alpha$ satisfying the corresponding predicate is a
\emph{stabilization threshold} for the sentence or for the value $a$ of
the definition. The coded predicates include the appropriate syntax conditions.
Lemma~\ref{tables} specifies their membership-language versions, including their
interpretation when a structure has a hierarchy graph only for some indices.
A \emph{common stage} is a positive ordinal $b$ satisfying both
$\Tail(e,b)$ for every eventual sentence code $e$ and
$\operatorname{StabVal}(d,b,a)$ for every $d,a$ with
$\operatorname{Out}(d,a)$. It need not be the least such ordinal.
Lemma~\ref{propagate} proves that its sentence condition alone implies
the condition on values. When a common stage exists, $s$ denotes the least one.
A set $a$ is \emph{natural} if
$\operatorname{Out}(e,a)$ holds for some code $e$. A given code has at most one such output: at the larger of two proposed thresholds the same formula would have to define both outputs uniquely. The quantifier for $a$
in the definition of $F$ precedes the universal quantifier for the
level. Uniqueness separately at every level would allow the value to
vary. The symbols $N$ and $F$ initially abbreviate predicates. The
existence of their extensions as sets will itself be a mathematical
question.

A \emph{natural presentation} of a structure in a finite relational
language is a formula with fixed output a code
$\mathcal A=(A,R_1,\ldots,R_m)$, where $A$ is a nonempty domain and
$R_j\subseteq A^{k_j}$ for the specified arity $k_j$. Functions can
be presented by their graphs and named constants by singleton
predicates. The interpretation of the presentation in a membership
structure $M=(D,E)$ will be denoted $\mathcal A^M$ when it exists.
Structural soundness requires each presentation to have a uniquely
decoded interpretation in $M$ and, for every sentence $\theta$ of its
language, requires
\[
 \mathcal A^M\models\theta\ \longleftrightarrow\ \mathcal A\models\theta.
\]
Lemma~\ref{struct} will express this entire condition
using $N$.

\begin{example}[Arithmetic and its graphs]
Choose the von Neumann ordinal $\omega$ as domain. The least nonzero
limit ordinal defines it uniquely in every level containing it.
Addition can be read from finite sequences. For $m,n,k\in\omega$,
$m+n=k$ exactly when there is a sequence $(a_j)_{j\leq n}$ with
$a_0=m$, $a_{j+1}=a_j\cup\{a_j\}$ for $j<n$, and $a_n=k$.
For multiplication start at $0$ and add $m$ at each step. These finite
computations are hereditarily finite. Their graphs on $\omega^3$ and
the finite tuple presenting the structure all belong to a fixed level.
For example, the sequence $(3,4,5,6)$ witnesses $3+3=6$ at every
level containing this sequence and the arithmetic data. The same
argument for arbitrary inputs shows that the presentation gives the
same arithmetic on every sufficiently high level. Structural soundness transfers
\[
 \forall n\,\exists! (q,r)\,[\,(r=0\lor r=1)\ \land\ n=(q+q)+r\,]
\]
to the interpreted arithmetic. The same applies to every first-order
sentence of arithmetic, whatever its quantifier complexity.
\end{example}

\begin{example}[An ordered field built from cuts]
Fix the rationals as reduced fractions of signed integers with positive
denominator. A real in the Dedekind presentation is a set
$d\subseteq\mathbb Q$ satisfying
\begin{align*}
 &d\ne\varnothing,\quad d\ne\mathbb Q,\\
 &\forall q\in d\ \forall t\in\mathbb Q\ (t<q\ \longrightarrow\ t\in d),
 \qquad \forall q\in d\ \exists t\in d\ (q<t).
\end{align*}
Inclusion orders the cuts. Addition is given by
$d+e=\{q+t:q\in d,\ t\in e\}$, and the product of two positive cuts
consists of all negative rationals together with the rationals strictly
below some $qt$ for positive $q\in d,t\in e$. Zero and change of sign
give the remaining products. In a level containing $\mathbb Q$ and its
arithmetic, every subset of $\mathbb Q$ is present. In every sufficiently
high level the sets of cuts, their relation and operation graphs, and
their finite presentation are present as well. The displayed bounded
tests then select the same sets. For example,
\[
 d_2=\{q\in\mathbb Q:q<0\ \lor\ q^2<2\}
\]
contains $7/5$ and omits $3/2$. For $q\geq0$ in this cut, the rational
$t=(2q+2)/(q+2)$ is larger and still belongs to it, since
$t^2-2=2(q^2-2)/(q+2)^2$. This gives the no-greatest-element test
explicitly. The cut is the unique positive cut whose square is the cut
for $2$. A structurally sound model satisfies the corresponding ordered-field
sentence. A countable model can do so, even while the actual set of
all ambient cuts is uncountable. Containing that actual set is a
separate requirement.
\end{example}

\paragraph{Three requirements.}
For a set structure $M=(D,E)$, the notation $M\models N$ means
$\forall e\in\omega\,(e\in N\rightarrow M\models e)$. Let $\mathsf N(e)$ and
$\mathsf F(e)$ be the membership-language formulas defining $e\in N$ and $e\in F$, respectively. Their precise coding is given
in Lemma~\ref{tables}. Write $\bar e$ for the numeral specifying the
ambient finite ordinal $e$ inside a sentence. We consider the following
three assertions.
\begin{enumerate}[label=\textup{(\roman*)}]
\item $\exists M\,(M\models N)$. Every natural presentation must give
its intended first-order theory in this one structure.
\item There exists a set structure $M\models N$ such that, on the
respective valid ambient codes,
\[
 M\models\mathsf N(\bar e)\ \longleftrightarrow\ e\in N,
 \qquad M\models\mathsf F(\bar e)\ \longleftrightarrow\ e\in F .
\]
We say that $M$ \emph{agrees on $N,F$} when these two equivalences hold.
For a valid code $e$ and the appropriate symbol $P\in\{\mathsf N,\mathsf F\}$, the corresponding positive or negative sentence is $P(\bar e)$ or $\neg P(\bar e)$, respectively.
\item $\exists b>0\ \forall e\,\forall a\,
(\operatorname{Out}(e,a)\longrightarrow a\in V_b)$.
A level must contain each actual output. We prove that this is equivalent
to the existence of a single threshold beyond which every eventual
sentence holds and every natural definition gives its actual value.
\end{enumerate}
The quantifier over presentations in (i) has a consequence even for a
one-point structure. Conjoin an eventual sentence $\sigma$ to the formula
naming that structure. The new presentation has the same eventual value,
but a model interpreting it must satisfy $\sigma$. This is how
Lemma~\ref{struct} recovers every eventual sentence from (i).
In (i) and (ii), $E$ is initially an arbitrary relation on the set $D$.
We will also ask what is needed to require well-foundedness,
transitivity, or $M=(V_\delta,\in)$. Among hierarchy levels we can ask both for the least
height realizing $N$ and for the least height from which every level
realizes $N$. Theorem~\ref{sup-gap} places the first height above $\ell_2$ and places $c_2$ strictly between the two heights.

Parameters matter in this question. The coded definitions above have
no parameters. Permitting an arbitrary set $p$ as a parameter would
allow $x=p$ to define each set $p$, and (iii) would then demand a level
containing every set. For the axiom schemes below, the parameters
are specified in each case. Section~\ref{sup-first} considers the
intermediate choices of one fixed real and of finite tuples from the
set of all reals.

What if the level must itself carry out the Collection arguments that produce $s$? Section~\ref{suitable-heights} defines $t_{\min}$ as the least height above $s$ satisfying the required Collection theory and correctly recognizing the eventual codes. Section~\ref{suit-strength} determines which axioms prove the existence of that level, and which prove existence above every prescribed ordinal. Section~\ref{suit-families} studies the intervening theories. Requiring a suitable level for each entry of a finite list gives one theory for each list length. We show where their union lies, and why the answer changes when one quantifier ranges over all finite lengths inside the model.

\subsection{Earlier answers to the question}

\emph{Which definitions determine sets?} Zermelo's answer in 1908 was to start a separation with a set already given. This is precisely what licenses the construction of $r_a$ above. His seven axioms were Extensionality, Elementary Sets (empty set, singletons and unordered pairs), Separation for definite properties, Power Set, Union, Choice for disjoint families of nonempty sets, and Infinity in the form of a set containing $\varnothing$ and closed under $x\mapsto\{x\}$. In 1930 he asked a different question about entire domains of sets. His isomorphism theorems classified normal domains by the cardinality of their atoms and by their ordinal height. In the pure case the hierarchy up to the specified height determines the domain. Both the rule for forming sets and the choice of a height thus have historical precedents~\cite{Zer08,Zer30}.

\emph{Can a level suffice for a proof?} Montague and Vaught studied natural models of set theories, and L\'evy's work developed reflection principles~\cite{MV,Levy}. The finite reflection theorem in $\mathsf{ZF}$ gives an exact answer. Given finitely many membership formulas $\Phi$ and any starting ordinal $\rho$, some limit $\alpha>\rho$ satisfies, for every $\varphi\in\Phi$,
\[
   \forall\vec a\in V_\alpha\quad
      \bigl(\varphi(\vec a)\longleftrightarrow\varphi^{V_\alpha}(\vec a)\bigr).
\]
Here each entry of the tuple lies in the level. A finite proof uses only finitely many formulas. The level may therefore be chosen after the proof is given. The common-height question reverses this dependence. One bound must work simultaneously for every formula whose interpretation stabilizes, and it must work at all later heights~\cite[Theorem~12.14]{Jech}.

\emph{Can one fix a universe for everyday constructions?} Category theory supplied two precise answers. In the Grothendieck convention a nonempty universe $U$ is transitive, contains $\{x,y\}$ for $x,y\in U$, contains $\Pow(x)$ for $x\in U$, and satisfies the following family closure condition in the surrounding universe:
\[
    I\in U,\quad f:I\longrightarrow U
      \quad\Longrightarrow\quad \bigcup_{i\in I}f(i)\in U .
\]
The graph of $f$ may be outside $U$. These four conditions explain the role of a strongly inaccessible cardinal $\kappa$. Its strong-limit property, together with regularity, bounds the sizes of all earlier levels, and regularity then bounds the ranks of the members of any such family. Thus $V_\kappa$ provides a universe containing $\omega$ in which this construction can always be carried out. Here \emph{strongly inaccessible} means an uncountable regular cardinal with $2^\mu<\kappa$ for every cardinal $\mu<\kappa$~\cite[Expos\'e~I, \S0 and Appendix]{SGA}.

Feferman's small-set convention instead specifies a set $S$ by reflection. In the presentation $\ZFC/S$, the axioms are those of $\ZFC$ listed in Section~\ref{sec:axioms}, with a new constant $S$, the two closure axioms
\[
  \forall x\in S\ (x\subseteq S),\qquad
  \forall x\in S\ \forall y\subseteq x\ (y\in S),
\]
and, for each formula $\varphi$ in the original language, the axiom
$\forall\vec a\in S\,(\varphi(\vec a)\leftrightarrow\varphi^S(\vec a))$.
The resulting theory is conservative over $\ZFC$ for sentences in the original language. A proof uses finitely many reflection instances, so a single reflecting level interprets its uses of $S$. This gives one symbol for smallness throughout a proof. In particular it distinguishes proving each fixed relativized axiom from proving a single internal assertion that all coded axioms hold~\cite{Feferman,Shulman}.

\emph{What was already known about the common height?}
Let $h$ be the Hanf number of full second-order logic, the least cardinal
such that every sentence having a model of at least that size has
arbitrarily large models. Barwise proved a lower bound for the existence of $h$. In his formulation
with a power-set function $\mathcal P$, even retaining full Separation,
restriction of Collection to $\Sigma_1(\mathcal P)$ leaves the existence
of $h$ unprovable. Friedman subsequently proved, under the
hypotheses of his Theorem~2, that existence of $h$ implies
$V_h\prec_{\Sigma_1(\mathcal P)}V$ in that language
\cite{Barwise,Friedman}. V\"a\"an\"anen characterized $h$ by formulas that
hold in all levels from some height onward and fail cofinally below that
height. Section~\ref{sup-first} shows that, for hereditarily finite
parameters, the ordinals in his Definition~5.15 and our least
stabilization thresholds have the same supremum. His characterization
of $h$ therefore gives $s=h$~\cite[Theorem~5.16]{Vaa}.

Kaufmann's Theorem~1(a,b) gives a second precise comparison. Under its
existence hypothesis, $h$ is the least cardinal $\lambda$ such that, for
every closed sentence $\exists x\,\forall y\,\theta(x,y)$ with $\theta$
bounded in the language with power set,
\[
  (\exists x\,\forall y\,\theta(x,y))
       \quad\Longrightarrow\quad
  \exists x\in V_\lambda\,\forall y\,\theta(x,y).
\]
The final $\forall y$ ranges over the ambient universe. The same height bounds the witnesses
for every sentence in this characterization~\cite[Theorem~1]{Kauf}.
Our witness-bound scheme~\eqref{eq:bound} starts with a fixed formula
$\exists x\,\forall y\,\theta(n,x,y)$ with subset-bounded matrix and
allows the bound to depend on the formula. It requires one ordinal bounding the ranks of witnesses for
every true integer instance of that formula. Over the base $\K$ of
Section~\ref{sec:axioms}, Theorem~\ref{three} derives existence of a
common stage from this scheme and recovers the scheme from a level
containing the actual outputs. The same theorem characterizes two
weaker demands on a model by separation and comprehension principles.
The lower bounds here already apply to requests for much less than a
common height. Section~\ref{lower} constructs a transitive model of ranked
Zermelo theory with Choice and ordinary $\Pi_1$-Collection which has no
internally well-founded realization of its eventual sentences.
Section~\ref{hull} constructs a transitive model with ordinary
$\Sigma_2$-Separation in which even an abstract realization fails.
Corollary~\ref{domain} determines exactly which domains in this second
model support ordinary $\Pi_2$-Collection.

\emph{Which parameters may a level use?} Hamkins and Linnebo studied the interpretation in which an extension of $V_\delta$ is a level $V_\gamma$ with $\gamma\ge\delta$. They proved that the following condition, taken for all membership formulas and all parameters $\vec a$ in $V_\delta$, characterizes $\Sigma_3$-correctness of the level:
\[
 \bigl[\exists\lambda\ge\delta\ \forall\beta\ge\lambda\
           (V_\beta\models\varphi[\vec a])\bigr]
       \ \longrightarrow\ V_\delta\models\varphi[\vec a].
\]
This is the characterization with parameters~\cite[Theorem~12]{HL}.
For the parameter-free eventual sentences defining $u$, Theorem~\ref{sup-gap}
gives $u<c_2$.

\emph{Which axioms prove these existence assertions?} Mathias showed how much mathematics can be recovered in weak systems with power sets and how Replacement can fail there. For example, his version of Mac~Lane set theory consists of (1)--(7) and (12) of Section~\ref{sec:axioms}, $\Delta_0$-Separation (9), and transitive containment
$\forall x\,\exists t\,[x\subseteq t\land\forall z\in t\,(z\subseteq t)]$.
Even the collection of all hereditarily finite sets can fail to be a set in Zermelo theory. McKenzie compared the strength of successive restrictions of Collection. These results explain two choices made below. The hierarchy graphs are axioms of our weak bases, and the domain on which witnesses are to be collected is part of the hypothesis. The bounds for (i)--(iii) depend on these choices~\cite{MacMathias,slim,Mc}. McKenzie's finite approximations already produce a level that is elementary for a fixed formula class and satisfies a lower Collection fragment~\cite[Lemma~4.5(ii) and proof of Theorem~4.6]{Mc}. Section~\ref{suit-strength} uses this construction for the stronger requirement at $t_{\min}$, isolates the single parameterized Collection instance on $\omega$, and gives the corresponding argument for Replacement.

A related question about definitions occurs in Schweber's discussion of countable ordinals in $L$. Its uniform variant asks whether one parameter-free formula defines a given ordinal in every $L_\gamma$ for all countable $\gamma$ above some countable bound~\cite{Schweber}. In Corollary~\ref{domain} the objects are arbitrary members of a weak model $A$, and the structures are its internal cumulative levels $V_\beta^A$. The proof uses the thresholds of such definitions to determine, for each $a\in A$, whether every ordinary $\Pi_2$-Collection instance on $a$ holds. Section~\ref{hull} compares this conclusion with the results of Chong and McKenzie~\cite{Chong,McEnd}.

\section{Axioms and principles}\label{sec:axioms}

We use classical first-order logic with equality and the single nonlogical
symbol $\in$. Write $x\subseteq y$ for $\forall z\in x\,(z\in y)$,
$0=\varnothing$, $x^+=x\cup\{x\}$, and
$\langle x,y\rangle=\{\{x\},\{x,y\}\}$. Functions are graphs in this
coding. $\Ord(\alpha)$ says that $\alpha$ is a von Neumann ordinal.
One can use the bounded test that $\alpha$ is transitive, its members are
transitive, and $\in$ linearly orders them. Foundation, or set induction,
then supplies well-foundedness. The order $\xi<\alpha$ on ordinals
means $\xi\in\alpha$.

An ordinary $\Delta_0$ formula is built from atomic formulas by Boolean
connectives and the bounded quantifiers $\exists x\in a$, $\forall x\in a$.
The class $\Dp$ permits in addition $\exists x\subseteq a$ and
$\forall x\subseteq a$. In each bound $a$ is independent of the bound
variable. Our ordinary $\Sigma_n$ and $\Pi_n$ formulas are written in
prenex form with $n$ alternating unbounded blocks followed by an ordinary
$\Delta_0$ matrix, beginning respectively with an existential and a
universal block when $n>0$. The superscript $\mathcal P$ changes the matrix to
$\Dp$. Blocks can be finite tuples, and adding vacuous unbounded quantifiers includes all smaller indices. These subset bounds give the Takahashi hierarchy; its comparison with the ordinary hierarchy depends on the theory in which equivalence is proved~\cite[Section~2]{Mc}.
Whenever we change the form of a formula in a weak theory, the
equivalence must hold in that theory.

\paragraph{The axiom list.}
In the schemes below $\vec p$ denotes an arbitrary finite tuple of
parameters. All free parameters and displayed inputs are universally
quantified. Symbols for sets described by a unique membership condition
are definitional abbreviations.
\begin{enumerate}[label=\textup{(\arabic*)},leftmargin=2.5em]
\item \textbf{Extensionality.}
$\displaystyle
  \forall a\,\forall b\,
  [\forall x\,(x\in a\leftrightarrow x\in b)\longrightarrow a=b]$.

\item \textbf{Empty set.}
$\displaystyle \exists a\,\forall x\,(x\notin a)$.

\item \textbf{Pairing.}
$\displaystyle \forall a\,\forall b\,\exists c\,\forall x\,
   [x\in c\leftrightarrow(x=a\lor x=b)]$.

\item \textbf{Union.}
$\displaystyle \forall a\,\exists u\,\forall x\,
   [x\in u\leftrightarrow\exists y\in a\,(x\in y)]$.

\item \textbf{Power set.}
$\displaystyle \forall a\,\exists b\,\forall x\,
   (x\in b\leftrightarrow x\subseteq a)$.

\item \textbf{Infinity.}
$\displaystyle \exists I\,(0\in I\land\forall x\in I\,(x^+\in I))$.
We write $\omega$ for the least nonzero limit ordinal.

\item \textbf{Foundation.}
$\displaystyle \forall a\,
 [a\ne0\longrightarrow\exists x\in a\,\forall y\in x\,(y\notin a)]$.

\item \textbf{Set induction.} For each allowed $\varphi$,
\[
  \big[\forall x\,((\forall y\in x\,\varphi(y,\vec p))
       \longrightarrow\varphi(x,\vec p))\big]
       \longrightarrow \forall x\,\varphi(x,\vec p).
\]

\item \textbf{Separation.} For each allowed $\varphi$,
\[
 \forall a\,\exists b\,\forall x\,
    [x\in b\leftrightarrow(x\in a\land\varphi(x,\vec p))].
\]

\item \textbf{Collection.} For each allowed $Q$,
\[
 \forall a\,\big[(\forall x\in a\,\exists y\,Q(x,y,\vec p))
 \longrightarrow\exists b\,\forall x\in a\,\exists y\in b\,
                              Q(x,y,\vec p)\big].
\]
In particular $\Delta_0$-Collection is this implication for every membership-bounded $Q$, and $\Dp$-Collection is this implication for each
subset-bounded $Q$. The hypothesis applies to the whole set $a$.
The collecting set may have extra elements. For Collection on countable domains the full assertion is
\[
 \forall a\,\Big[
 \big((\exists f\ (f:a\hookrightarrow\omega))\land
          \forall x\in a\,\exists y\,Q(x,y,\vec p)\big)
 \ \longrightarrow\ \exists b\,\forall x\in a\,\exists y\in b\,Q(x,y,\vec p)\Big].
\]
The injection is sought in the model. Collection on $\omega$ fixes $a=\omega$.

\item \textbf{Replacement.} For each allowed $Q$,
\[
 \forall a\,\big[(\forall x\in a\,\exists!y\,Q(x,y,\vec p))
 \longrightarrow\exists b\,\forall y\,
        (y\in b\leftrightarrow\exists x\in a\,Q(x,y,\vec p))\big].
\]

\item \textbf{Choice.} In choice-function form this is
\[
  \forall a\,\big[(\forall x\in a\,x\ne0)\longrightarrow
       \exists f\,(f\text{ is a function}\land\operatorname{dom}(f)=a
                         \land\forall x\in a\, f(x)\in x)\big].
\]

\item \textbf{Existence of hierarchy graphs.}
$\displaystyle\forall\alpha\,[\Ord(\alpha)\longrightarrow
\exists h\,\mathcal H(\alpha,h)]$.
Here $\mathcal H(\alpha,h)$ says that $h$ is a function with domain
$\alpha^+$ satisfying the following recursion.
\begin{align*}
 h(0)&=0,\\
 h(\xi^+)&=\Pow(h(\xi)) &&(\xi<\alpha),\\
 h(\lambda)&=\bigcup_{\xi<\lambda}h(\xi)
                 &&(0<\lambda\le\alpha,\ \lambda\text{ a limit ordinal}).
\end{align*}
In the last line equality means that every element of $h(\lambda)$
lies in some $h(\xi)$ for $\xi<\lambda$, and
$h(\xi)\subseteq h(\lambda)$ for each such $\xi$. For a successor index require
that each member of $h(\xi^+)$ is a subset of $h(\xi)$ and that
every subset of $h(\xi)$ is a member of $h(\xi^+)$. With the graph
supplied, $\mathcal H$ is $\Dp$ and also has an ordinary $\Pi_1$
expression. Induction gives uniqueness. We write $V_\xi=h(\xi)$.

\item \textbf{Containment in the hierarchy.}
$\displaystyle \forall x\,\exists\alpha\,\exists h\,
 [\Ord(\alpha)\land\mathcal H(\alpha,h)\land x\in h(\alpha)]$.
\end{enumerate}

\begin{center}
\small
\setlength{\tabcolsep}{5pt}
\begin{tabular}{@{}lcccccc@{}}
\toprule
Axiom or scheme & $\K^-$ & $\K$ & $\ZR$ & $\ZRC$ & $\mathsf{ZF}$ & $\ZFC$\\
\midrule
(1)--(6) & yes & yes & yes & yes & yes & yes\\
(7) Foundation & --- & --- & yes & yes & yes & yes\\
(8) Set induction & all & all & --- & --- & --- & ---\\
(9) Separation & $\Delta_0$ & $\Dp$ & all & all & all & all\\
(10) Collection & --- & $\Dp$ & --- & --- & --- & ---\\
(11) Replacement & --- & --- & --- & --- & all & all\\
(12) Choice & --- & --- & --- & yes & --- & yes\\
(13)--(14) Hierarchy axioms & yes & yes & yes & yes & --- & ---\\
\bottomrule
\end{tabular}
\end{center}
We call a theory \emph{ranked} here when it includes the hierarchy axioms (13) and (14). Thus $\ZR$ denotes ranked Zermelo theory and $\ZRC$ its extension by Choice. The unranked Zermelo theory with Foundation and without Choice has (1)--(7) and full (9). The names $\mathsf{ZF}$ and $\ZFC$ denote Zermelo--Fraenkel theory without and with Choice, respectively. The table specifies the axioms chosen for each presentation. A dash omits
a clause from its axiom list, and \emph{all} allows every first-order formula
of the membership language. In $\mathsf{ZF}$ both hierarchy axioms are
theorems. In the first two columns set induction implies Foundation.
In a ranked theory with full Separation, Foundation gives set induction
by separating the counterexamples in a transitive level containing one
of them. This also gives full induction on $\omega$ in the bases used
below. When an extension is denoted by $T+\Pi_n\text{-}\Coll$, its axioms
are precisely those of $T$ together with (10) for every ordinary
$\Pi_n$ formula. Restricted Separation and Replacement use (9) and (11)
in the same way. The hypotheses on the existence of hierarchy levels matter already for
forming $V_\omega$ in weak versions of Zermelo theory \cite{slim}.

\paragraph{Bounded quantifiers and the sharpness statements.}
There is also a convention closing each ordinary formula class under bounded quantification. The countermodels for our sharpness results satisfy prenex $\Pi_1$-Collection on all sets. In them the two conventions agree for indices $n\le 2$. Here is the normalization step. For a prenex $\Pi_1$ relation $Q$, this instance of Collection gives
\[
 \forall x\in a\,\exists w\,Q(x,w)
 \quad\longleftrightarrow\quad
 \exists B\,\forall x\in a\,\exists w\in B\,Q(x,w).
\]
With $Q$ bounded this moves a bounded universal past an existential block for $n=1$. Negation gives the dual step. With $Q$ universal bounded-matrix, the part after $\exists B$ on the right is a bounded-quantifier combination of $\Pi_1$ formulas, which can now be put in universal prenex form by the normalization for $n=1$. The other bounded quantifier in each $\Sigma_n$ class joins the leading block directly. Together with negation and the usual finite conjunction and disjunction rules, induction gives the claimed normalizations. Thus allowing the larger syntax also on the lower side preserves both counterexamples.

\subsection{Separation of classes, comprehension and witness bounds}

A real is a subset of $\omega$. Consider the following parameter-free predicates on $\omega$, with the displayed meaning of $\Sp$:
\begin{equation}\label{normal}
 P(n)\ \longleftrightarrow\ \exists x\,\forall y\,\theta(n,x,y),
                    \qquad \theta\in\Dp .
\end{equation}
Finite tuples can be included in the unbounded blocks. We call such predicates \emph{lightface} to emphasize that the only free variable is the integer $n$. Write $P_i(n)=\exists x\,\forall y\,\theta_i(n,x,y)$ for $i=0,1$. The following three displays are schemes, one axiom for each choice of the indicated formulas:
\begin{align}
 \Sep:\quad
 &\bigl[\forall n\in\omega\,\neg(P_0(n)\land P_1(n))\bigr]\ \longrightarrow
       \exists r\subseteq\omega\,
 \begin{aligned}[t]
  \forall n\in\omega\ \bigl[ &(P_0(n)\to n\in r)\\[-2pt]
                         {}\land{} &(P_1(n)\to n\notin r)\bigr];
 \end{aligned}\label{eq:sep}\\
 \Comp:\quad
 &\exists r\subseteq\omega\ \forall n\in\omega\
                     (n\in r\longleftrightarrow P(n));\label{eq:comp}\\
 \Bound:\quad
 &\exists\eta\in\Ord\ \forall n\in\omega\
 [P(n)\longrightarrow\exists x\in V_\eta\ \forall y\,\theta(n,x,y)].
 \label{eq:bound}
\end{align}
Thus $\Sep$ permits either answer when neither predicate holds; $\Comp$ prescribes both answers. The last scheme asks for a common bound for witnesses to the true instances. In weak theories there may be no set of all positive indices on which to apply an ordinary instance of Collection.

\begin{theorem}[Three forms of soundness]\label{three}
Over $\K$, demands \textup{(i)}, \textup{(ii)} and \textup{(iii)} are respectively equivalent to $\Sep$, $\Comp$ and $\Bound$. In the first two demands the witnessing model can be required to be countable. For the existence assertion in \textup{(ii)}, correct judgment on either $N$ or $F$ suffices to obtain a model judging both correctly.
\end{theorem}
For example, the precise meaning of the first equivalence is
\[
  \K+\Sep\ \vdash\ {\rm(i)},\qquad
  \K+{\rm(i)}\ \vdash\ A\quad\text{for each instance }A\text{ of }\Sep .
\]
Thus $\K+\Sep$ is least in deductive strength among the extensions of $\K$ proving \textup{(i)}. These equivalences do not establish three distinct consistency strengths. Section~\ref{strength} makes the separate comparison with $\ZFC$.

\begin{theorem}[Ordinary Collection]\label{scale}
Already $\ZR$ proves \textup{(i)}. Over $\ZRC$, the least sufficient index $n$ for ordinary $\Pi_n$-Collection, starting with $n=0$, is $n=2$ for each of the following assertions:
\begin{enumerate}[label=\textup{(\alph*)}]
\item There is a well-founded set model of $N$.
\item There is a transitive set model of $N$ agreeing on $N,F$.
\item There is a level $V_\delta\models N$.
\item There is a common stage.
\end{enumerate}
The upper bound uses a single ordinary $\Pi_2$-Replacement instance on a subset of $\omega$. In $\ZFC$ there is a transitive set model of $\ZRC+\Pi_1\text{-}\Coll$ in which \textup{(a)} fails.
\end{theorem}

The implications used to compare these demands are
\[
 {\rm(d)}\ \Longrightarrow\ {\rm(c)}\
 \overset{\text{Lemma~\ref{first}}}{\Longrightarrow}\ {\rm(b)}\
 \Longrightarrow\ {\rm(a)}.
\]
Thus one countermodel to \textup{(a)} gives the stated lower bound for all four demands. For ordinary Separation, a single $\Sigma_3$ instance on $\omega$ suffices over $\K$ for both \textup{(i)} and \textup{(ii)}. The countermodel in Theorem~\ref{ordinary} has $\Sigma_2$-Separation on all sets, Choice and $\Pi_2$-Collection on countable sets. Sections~\ref{abstract}--\ref{common} establish the positive results by completing the eventual decisions, testing which definitions stabilize, and bounding their least thresholds. Sections~\ref{lower} and~\ref{hull} give the two different countermodels.

The following implications and nonprovability results summarize the sharpness claims. The nonprovability assertions follow in the ambient $\ZFC$ from the set countermodels constructed below.
\begin{align*}
 \K+\Sigma_3\text{-Separation}&\ \vdash\ {\rm(ii)},&
 \K+\Sigma_2\text{-Separation}&\ \nvdash\ {\rm(i)},\\
 \ZRC+\Pi_2\text{-}\Coll&\ \vdash\ {\rm(d)},&
 \ZRC+\Pi_1\text{-}\Coll&\ \nvdash\ {\rm(a)}.
\end{align*}
Here (i)--(ii) refer to the abstract models in the introduction, while (a)--(d) refer to Theorem~\ref{scale}. Section~\ref{sup-first} also identifies the common height in full $\ZFC$ with the Hanf number of second-order logic. Section~\ref{strength} makes the separate comparison of consistency strengths.

\section{Coding and structural soundness}\label{coding}

The arguments of this section work in~$\K^-$, and hence also in~$\K$ and~$\ZR$. In the latter, full Separation on a transitive set containing a counterexample gives set induction from Foundation. Work with finite strings coded by integers, using raw G\"odel codes for the predicates $N,F,\operatorname{Out}$. Invalid codes fail the corresponding predicates. When a total enumeration $i\mapsto\sigma_i$ of sentences is wanted, use the sentence with code $i$ at valid indices and a fixed tautology at the other indices. Thus the index in an enumeration and the code of its entry have distinct roles. Ordered pairs are Kuratowski pairs. The natural numbers and their finite strings can be handled in~$V_\omega$, with the required relations on~$\omega$ built by bounded Separation. In particular a finite computation on integers can be represented by a finite list satisfying a bounded formula. In an unbounded existential or universal test, the necessary arithmetic data can be included in the proposed data. The ordinal~$\omega$ itself is characterized as the least nonzero limit ordinal by a bounded formula.

A \emph{satisfaction table} for a set structure is the set of pairs
consisting of a formula code and an adequate assignment under which the
formula is true in that structure. A table for a set of indexed structures
adds the structure index to each entry. A \emph{certificate} for a formula
presented as $\exists d\,K(d,\vec p)$ means a tuple $d$ satisfying the
specified formula $K(d,\vec p)$.

\begin{lemma}\label{tables}
Even in~$\K^-$, for a set structure one can form its satisfaction relation. One can also form a single satisfaction table for all nonempty levels of a given hierarchy. With the domains, assignment spaces and auxiliary syntax data supplied, the table is verified by an ordinary bounded formula. Checking the hierarchy is~$\Dp$ and also ordinary~$\Pi_1$. Consequently membership in~$N,F$ has the form~\eqref{normal}. For a fixed positive ordinal and, for a definition, a proposed output, the stabilization predicates $\Tail(e,\alpha)$ and $\operatorname{StabVal}(e,\alpha,a)$ are ordinary~$\Pi_2$.
\end{lemma}
\begin{proof}
For a domain $D$, code a finite assignment by its graph, a subset of $\omega\times D$ with domain some $n\in\omega$. Products are available by Power Set and ordinary bounded Separation. From $\Pow(\omega\times D)$ ordinary bounded Separation gives the set of all finite assignments. When the assignment space is supplied as a candidate, check that every entry is a finite assignment, that the empty assignment occurs, and that each entry can be extended in it by every element of $D$. Induction on length proves completeness of this check. Supply the syntax tables on finite powers of $\omega$ and check their defining recursions there. The ordinal $\omega$ is specified by the bounded ordinal test above.

Let $U$ be the product of the formula codes and the adequate assignments (assignments long enough to interpret the formula). For a hierarchy with last domain $D=V_\beta$, add an ordinal index coordinate $\xi\leq\beta$ and require the assignment values to lie in $V_\xi$. Truth at an entry is determined from the entries for its immediate subformulas by the usual atomic, Boolean and quantifier clauses. A bound variable can be assigned a value by searching the supplied domain and the supplied assignment space. For definiteness one can use assignments covering all variable indices of the formula, including bound variables, and retain that length at its subformulas. Universal verification of the recursion ranges only over the supplied sets. Induction on formulas proves existence and uniqueness on a finite subformula tree, for all adequate assignments at once. At a Boolean connective combine the tables for its immediate subformulas, which agree on overlaps by uniqueness. At a quantifier obtain the new entries by bounded Separation using the table for its immediate subformula. In particular these finite-tree tables are subsets of $U$. Separate from $U$ the entries for which some tree table in the already supplied set $\Pow(U)$ gives the value true. This produces the full satisfaction relation with ordinary bounded Separation. With the index coordinate the same construction gives the satisfaction relation for all those levels simultaneously. The products, power sets and assignment spaces have ranks bounded by the maximum of the ranks of the supplied domains and $\omega$, plus a fixed finite ordinal, independent of the lengths of the formulas.

A hierarchy graph~$f$ through~$\beta$ has domain~$\beta+1$ and the usual empty, successor and limit clauses. The only clause that requires an unbounded quantifier in ordinary syntax asserts that every subset of an earlier level occurs at the next level. This is subset-bounded. Any graph satisfying the hierarchy clauses in an ambient level is the actual hierarchy graph of that length, since $a\in V_\gamma$ and $z\subseteq a$ imply $\rank(z)\leq\rank(a)<\gamma$. The same observation gives absoluteness of~$\Dp$ formulas between any level and the universe for parameters present there.

For precision, let $d$ list an index $\beta$, its hierarchy, the assignment spaces, syntax data and the truth table. Write $K(d)$ for correctness of these data at $\beta$ and $A(d,e,a)$ for the bounded predicate for the corresponding truth-table entry. For a definition, $A$ requires $a\in V_\beta$ and checks at every $x\in V_\beta$ that the formula is true exactly when $x=a$. For a sentence the value argument is omitted. On valid codes and at a proposed positive threshold $\alpha$ the stabilization predicate for the corresponding kind of code has the following form
\[
 \forall d\;\bigl[(\beta\geq\alpha\land K(d))\longrightarrow A(d,e,a)\bigr].
\]
All components of $d$ may equivalently be universally quantified as separate variables. Each actual index has a correct certificate. The check $K$ is $\Dp$ and has an ordinary form $\forall z\,B(d,z)$ with $B$ bounded, since the only unbounded ordinary requirement is completeness of the successor powersets. In ordinary syntax each stabilization predicate can therefore be written $\forall d\,\exists z\,[\beta<\alpha\lor\neg B(d,z)\lor A(d,e,a)]$, with the condition on the ordinal index included in the antecedent. This gives the asserted $\Pi_2$ test. In the subset-bounded syntax the same clause is $\forall d\,\Dp$. Existentially specifying the threshold, and the output when needed, gives \eqref{normal}. Validity of a code is checked on the arithmetic data. If these are needed outside the stabilization predicate, use existentially supplied correct arithmetic tables for the $\Sigma$ form, and a universal implication conditioned on correctness of such tables for the $\Pi$ form. Their defining recursions on $\omega$ are bounded, and they exist uniquely. This also handles invalid codes.
\end{proof}

A level $V_\beta$ is \emph{available} in $V_\gamma$ if the graph
$\{\langle\xi,V_\xi\rangle:\xi\le\beta\}$ belongs to $V_\gamma$.
In a limit level every earlier level is available. Indeed, the graph through~$\beta$ has rank~$\beta+3$ with our coding. For a limit~$\delta>\omega$ all the tables for any one earlier level also belong to~$V_\delta$, by the same finite bound on the increase in rank. Statements about arbitrary external codes below are uniform statements over the~$\omega$ of the ambient theory. An assertion about a model on just the externally standard codes of a nonstandard metatheory would be a different requirement.

\begin{lemma}\label{struct}
Even in~$\K^-$, $M\models N$ is equivalent to the following requirement. For every natural presentation of a set structure in a finite relational language, the presenting formula defines a unique structure code in~$M$, whose interpreted structure satisfies exactly the same sentences as the original.
\end{lemma}
\begin{proof}
Fix a signature with relation arities $k_1,\ldots,k_m$ and a presenting formula $\psi(c)$. Use a membership-language assertion $B_\psi$ saying that there is a unique $c$ satisfying $\psi$, the tuple $c$ has a unique decoding $(d,r_1,\ldots,r_m)$, $d$ is nonempty, and the $r_j$ are relations on $d$ of the indicated arities. Include existence and uniqueness of the tuple codes for tuples of these arities from $d$. These conditions are first-order because the signature is fixed. For the assertion about $\theta$, use $B_\psi$ and the translation $\theta^*$ on the decoded components. For instance, its atomic and existential clauses are
\begin{align*}
 R_j(x_1,\ldots,x_{k_j})^*&\equiv
   \exists t\,(t\text{ codes }(x_1,\ldots,x_{k_j})\land t\in r_j),\\
 (\exists x\,\chi)^*&\equiv \exists x\in d\;\chi^*.
\end{align*}
Equality is unchanged and the Boolean clauses commute with translation. In an arbitrary set structure $(D,E)$ satisfying $B_\psi$, the interpreted domain is the set $\{x\in D:xEd\}$. The first clause defines the interpreted relations on that set. Thus induction on $\theta$ proves that the internal translation has exactly the truth value of $\theta$ in this external decoded structure. If a separate formula $\psi_D$ names the domain, the formula defining membership in the interpreted domain is $\exists d\,(\psi_D(d)\land x\in d)$. For $d=\{0,1\}$ it gives two domain elements. Several defining formulas can be encoded by a single tuple since a finite list of thresholds has a common upper bound by induction. Functions and constants can be read from their graphs and singleton predicates.

In every $V_\beta$ containing the code of the structure and all required tuple codes, with $\beta$ at least the stabilization threshold for $\psi$, the sentence $B_\psi$ holds. The translation then agrees with truth in the actual structure. If $\theta$ is true, the assertion $B_\psi$ with $\theta^*$ is eventual. If $\theta$ is false, $B_\psi$ with $(\neg\theta)^*$ is eventual. A model of $N$ therefore gives the claimed interpretation and its complete theory. Conversely, for $\varphi\in N$ conjoin $\varphi$ to a formula naming a fixed one-point equality structure. The new presentation has the same eventual code. Its required output in $M$ entails $M\models\varphi$. This uses the quantifier over all presentations of a given structure.
\end{proof}

\paragraph{Countable compactness in the bases.} In a countable language a set of sentences has a model if each finite subset does~\cite[Sections~2.5--2.6]{Enderton}. For a proof in the base theory, take a set of sentence codes with every finite part satisfiable. Then there is no formal contradiction by soundness for finite proofs. Add countably many Henkin constants and the associated witness axioms, using successive groups of constants for formulas in the previous language. Finite lists are consistent by elimination of fresh constants in reverse order. Decide sentences in numerical order, adjoining the positive sentence whenever consistent with the theory and the preceding decisions. Proof tests and all finite decision histories are arithmetic relative to the given real, so Separation on~$\omega$ suffices. For example, quantification over proof numbers is bounded by~$\omega$, and the graphs of the primitive recursive operations are available on finite products of~$\omega$. The term model uses the least codes in the equality classes, with the truth lemma by induction. This construction needs neither arbitrary choices of witnesses in the original structures nor Replacement.

It follows already in~$\ZR$ that \textup{(i)} holds. Form~$N$ by full Separation. Each finite part holds above the maximum of finitely many thresholds. For internally finite lists the existence of a common bound is proved by induction on the list length, using the full induction available here.

\section{An exact test for an abstract model}\label{abstract}

Let $\operatorname{neg}(e)$ be the code of the negation of the sentence with code $e$. A real $r$ \emph{separates the eventual answers} when it witnesses the axiom
\[
 \mathsf E:\quad \exists r\subseteq\omega\;\forall e\in\operatorname{Sent}\,
 \bigl[(\mathsf N(e)\to e\in r)\land
       (\mathsf N(\operatorname{neg}(e))\to e\notin r)\bigr].
\]
Here $\operatorname{Sent}$ is the set of valid sentence codes. For a sentence code $e$ such that neither it nor its negation belongs to $N$, the separation condition imposes no requirement on membership of $e$ in $r$.

\begin{lemma}\label{separate}
In~$\K$ a real separating the eventual answers exists if and only if~$\Sep$ holds.
\end{lemma}
\begin{proof}
The two classes are disjoint and of the form~\eqref{normal} by Lemma~\ref{tables}, so~$\Sep$ gives a real. Conversely fix disjoint predicates~$P_0,P_1$ of that form. Fix $n$ and write $W_i(x)\equiv\forall y\,\theta_i(\bar n,x,y)$. Let $\sigma_n$ assert that some available level contains a witness to $W_0$ and no witness to $W_1$. Explicitly its formula is
\[
 \exists \xi\,\exists h\
 \bigl[\mathcal H(\xi,h)\land
       (\exists x\in h(\xi)\ W_0(x))\land(\forall x\in h(\xi)\ \neg W_1(x))\bigr],
\]
where $\xi$ is required to be an ordinal. The displayed formula bounds $x$ by $h(\xi)$ and quantifies $y$ over the whole structure in which $\sigma_n$ is evaluated.

Suppose~$P_0(n)$ holds. Take a level~$V_\xi$ containing an ambient witness to $W_0$. Every $x\in V_\xi$ has a counterexample to $W_1(x)$. Collect these by~$\Dp$-Collection on~$V_\xi$ and choose a level containing the collecting set. In every sufficiently high level, $V_\xi$ is available, its witness satisfies $W_0$, and each $x\in V_\xi$ fails $W_1(x)$. Thus~$\sigma_n\in N$.

If~$P_1(n)$ holds, take~$V_\xi$ containing a witness to $W_1$ and collect counterexamples to $W_0(x)$ for every $x\in V_\xi$. Eventually no level of height less than~$\xi$ can satisfy the displayed existential requirements and every level of height at least~$\xi$ contains the witness to $W_1$. Thus~$\neg\sigma_n\in N$. The computable preimage of~$r$ under~$n\mapsto\cl{\sigma_n}$ separates the given predicates. Numerals can be introduced by quantifying the uniquely specified finite ordinal.
\end{proof}

\begin{proof}[Proof of Theorem~\ref{three}, part \textup{(i)}]
The theory of any set model of~$N$ separates the eventual answers. For sufficiency, let~$\sigma_0,\sigma_1,\ldots$ enumerate all sentences. For a finite binary string~$p$, let~$C_p$ consist of the positive ordinals $\alpha$ such that $p(j)=1$ if and only if $V_\alpha\models\sigma_j$, for every $j<|p|$. Start with the empty string. We maintain that~$C_p$ is unbounded, in the sense that it has a member above each ordinal.

For~$i=0,1$ let~$D_i(p)$ assert that some index in~$C_{p^\frown i}$ is greater than every index in~$C_{p^\frown(1-i)}$. In symbols,
\[
 D_i(p)\ \longleftrightarrow\
 \exists\alpha\in C_{p^\frown i}\;\forall\beta\in C_{p^\frown(1-i)}
                                  \,(\beta<\alpha).
\]
Quantifiers restricted to a class here abbreviate membership in its defining predicate. If both predicates held, each proposed index would be smaller than the other. To see the required normal form, let $B_j(p,\alpha,h,T)$ be the subset-bounded certificate that $\alpha$ is positive, $h$ is its hierarchy, and the supplied table and auxiliary data $T$ give exactly the prefix $p^\frown j$ at its last level. Then $D_i$ is
\[
 \exists\alpha,h,T\;\forall\beta,k,S\;
 \Big[B_i(p,\alpha,h,T)\land
       \big(B_{1-i}(p,\beta,k,S)\to\beta<\alpha\big)\Big].
\]
Every actual realizing index has such data. Thus this is a pair of disjoint predicates of the required form on integer codes of strings. By~$\Sep$ take a real containing all the strings satisfying~$D_1$ and none satisfying~$D_0$. Append~$1$ on this real and~$0$ elsewhere.

Write $C_{p^\frown 0}$ and $C_{p^\frown 1}$ for the two subclasses of $C_p$. If one is bounded, the other is unbounded and its predicate~$D_i$ holds. If both are unbounded, either next bit preserves unboundedness. Full induction therefore proves that every chosen prefix is realized unboundedly often. The path is obtained by arithmetic recursion on the real. Its decisions give a finitely satisfiable complete theory containing~$N$, since a prefix contradicting any eventual answer has bounded realizations. Countable compactness gives the model.
\end{proof}

\begin{example}[Completing two sentences whose truth does not stabilize]
In ambient $\ZFC$, start the enumeration with the sentence $G$ asserting that there is a largest ordinal, followed by its negation. At successor heights $G$ holds and at nonzero limit heights $\neg G$ holds. Both classes are unbounded. A separator could assign both sentences the answer $1$. The construction can choose $1$ at the first step, retaining all successor indices. At the second step $C_{(1,1)}$ is empty and $C_{(1,0)}$ still contains every successor index. Thus the construction chooses $0$, giving the consistent prefix $(1,0)$. Choosing $0$ first forces the other consistent prefix $(0,1)$.
\end{example}

\begin{proposition}\label{bare}
Already over~$\K^-$, target \textup{(i)} is equivalent to the existence of a single real separating the eventual answers, as asserted by $\mathsf E$.
\end{proposition}
\begin{proof}
Necessity uses only the truth table. To get the path directly from such a real, form for each~$p$ the sentence saying that some available level realizes~$p^\frown 1$ and every available level realizing~$p^\frown 0$ has smaller index. Relativize the quantifiers of each sentence in the finite list to the indicated level. Follow the answer of the real on this new sentence.

When $C_{p^\frown 1}$ is unbounded and $C_{p^\frown 0}$ bounded, fix a realizing index for~$1$ above the bound for~$0$. Once its level is available the sentence stays true. In the reverse case an index for~$0$ above the bound for~$1$ makes the sentence permanently false once available. Thus the same induction and arithmetic construction work without any Collection. If both extensions are realized at unboundedly many indices, either choice preserves unboundedness.
\end{proof}

Thus~$\K^-+\mathsf E$ is the least extension of~$\K^-$ proving \textup{(i)}, in the deductive ordering. The axiom places no condition on the code of a sentence when neither it nor its negation is eventual. Over~$\K$ we can also require the model in \textup{(i)} to satisfy~$\ZR$. Restrict the classes~$C_p$ in the preceding path argument to limit ordinals above~$\omega$, restricting both $C_{p^\frown 0}$ and $C_{p^\frown 1}$ accordingly. Such indices are unbounded by Lemma~\ref{iteration} applied to~$\eta=\xi+1$, and the corresponding levels satisfy~$\ZR$ by the argument of Corollary~\ref{agreement}.

\section{Recognizing which definitions stabilize}\label{judgments}

Fix the formulas $\mathsf N(e)$ and $\mathsf F(e)$ furnished by
Lemma~\ref{tables}. Their universal tests use the hierarchy graphs and
satisfaction tables available in the universe evaluating the formula.
In a limit level $V_\delta$ with $\delta>\omega$, every earlier positive level has both. To state the test for an arbitrary set model $M$, let $\bar e$ be the
finite description of the ordinal $e$ by zero and successor. The sentence
$\mathsf N(\bar e)$ asserts the existence of the uniquely so described
ordinal and the truth of $\mathsf N$ at it. Use the same convention for
$\mathsf F$. The agreement requirement in \textup{(ii)} is
\[
 \begin{aligned}
  M\models\mathsf N(\bar e)&\ \Longleftrightarrow\ \mathsf N(e)
       &&\text{for every ambient sentence code }e,\\
  M\models\mathsf F(\bar e)&\ \Longleftrightarrow\ \mathsf F(e)
       &&\text{for every ambient one-variable formula code }e .
 \end{aligned}
\]
Substitution of these numerals is effective. This formulation makes sense
even when $M$ has additional integers.

\begin{lemma}[Iteration of bounded searches]\label{iteration}
Work in $\K$. Let $B(\xi,\eta,h,\vec p)$ be a fixed $\Dp$ formula,
where $h=h_\eta$ is the hierarchy graph through $\eta$. Suppose that
for every $\xi\ge\xi_0$ some $\eta>\xi$ satisfies
$B(\xi,\eta,h_\eta,\vec p)$. Then above each prescribed ordinal there
is a limit $\delta$ such that
\[
  \forall\gamma<\delta\ \exists\xi,\eta<\delta\,
       (\gamma\le\xi<\eta\ \land\ B(\xi,\eta,h_\eta,\vec p)).
\]
\end{lemma}
\begin{proof}
Fix $a$ above the prescribed ordinal and at least $\xi_0$. A certificate
for $n$ consists of a finite sequence $a=\xi_0',\ldots,\xi_n'$ and the
hierarchy graph through $\xi_n'$. For each successive pair $u,v$ check
$u<v$ and $B(u,v,h_v,\vec p)$, and check $\neg B(u,w,h_w,\vec p)$ for
every $u<w<v$. The graphs $h_w$ are restrictions of the displayed graph.
Quantification over its subsets and the bounded test for restriction give
a $\Dp$ check. Bounded Separation supplies each restriction. For each $u\ge a$ there is some $v>u$ satisfying $B(u,v,h_v,\vec p)$, by hypothesis. Ordinal induction gives the least such $v$. Induction on $n$ thus gives a certificate for every $n\in\omega$.

Apply $\Dp$-Collection on $\omega$ to the certificates and choose a level
$R$ containing the collecting set. Separate from $R$ the ordinals that
occur as the last entry of a valid collected certificate, using the
bounded domain of certificates and the preceding $\Dp$ check. Every
collected certificate for $n$ has the same entries as the initial part of
one for $n+1$, by uniqueness of the least steps. Hence this set of last
entries has no largest member. Its union $\delta$ is a limit above $a$.
Given $\gamma<\delta$, choose a last entry $\xi\ge\gamma$ and take the
next entry $\eta$. Both are below $\delta$, and this pair satisfies $B$.
\end{proof}

\begin{lemma}\label{truth}
Over $\K$,
\[
  \exists r\subseteq\omega\ \forall e\in\omega\,
       (e\in r\leftrightarrow\mathsf N(e))
       \quad\Longleftrightarrow\quad \Comp .
\]
Here and below an equivalence with a scheme has the deductive meaning of
Theorem~\ref{three}.
\end{lemma}
\begin{proof}
Comprehension applies to $\mathsf N$ by Lemma~\ref{tables}.
For the reverse direction, let $P(n)\equiv\exists x\,\forall y\,
\theta(n,x,y)$ with $\theta\in\Dp$. Form the sentence
$\sigma_n=P(\bar n)$. We claim that
\[
                         P(n)\ \Longleftrightarrow\ \cl{\sigma_n}\in N .
\]
An ambient witness satisfies the same universal formula in every sufficiently high level by subset-bounded
absoluteness. If $P(n)$ fails, Collection on the whole set $V_\xi$
gives a common bound for counterexamples to its candidates. Thus for every
sufficiently large $\xi$ one can find $\eta>\xi$ such that
\[
       \forall x\in V_\xi\ \exists y\in V_\eta\ \neg\theta(n,x,y).
\]
Transitivity of a level containing the collecting set ensures that it
contains the selected counterexamples. On a supplied hierarchy the
displayed search has the $\Dp$ matrix
$\mathord{\forall x\in h(\xi)}\,\exists y\in h(\eta)\,\neg\theta(n,x,y)$.
At a limit $\delta$ supplied by Lemma~\ref{iteration}, each candidate
belongs to some $V_\xi$ for which the displayed condition holds with some $\eta<\delta$.
Its counterexample belongs to $V_\delta$ and still refutes the test
there by subset-bounded absoluteness. These
limits are arbitrarily high, proving the claim. The computable preimage of
the set $N$ under $n\mapsto\cl{\sigma_n}$ now gives the required real.
\end{proof}

\begin{example}[A false existential--universal sentence]
Let $G$ say $\exists m\,\forall z\,(z\subseteq m)$. At $V_{\xi+1}$ take
$m=V_\xi$. In a positive limit level, for every $m$ the singleton $\{m\}$
is present, and $\{m\}\subseteq m$ would give $m\in m$. Thus $G$ fails
at every such limit and holds at every successor. Thus both $G$ and $\neg G$ hold at arbitrarily large heights.
\end{example}

\begin{proof}[Proof of Theorem~\ref{three}, part \textup{(ii)}]
Agreement on $N$ gives the set $N$ by bounded quantification over
the satisfaction table of $M$. Agreement on $F$ gives the same
set, since
\[
   \cl{\sigma}\in N\ \Longleftrightarrow\
          \cl{x=\varnothing\ \land\ \sigma}\in F .
\]
Both implications apply to any model satisfying the structural condition of Lemma~\ref{struct}.

Conversely, $\Comp$ gives the sets $N$ and $F$. Extend $N$ by the
positive or negative sentence true in the ambient universe for each valid code of either kind. This theory
of integers exists by bounded Separation using $N,F$ and the substitution
tables. Fix a finite list from it. Start above $\omega$, the thresholds for
all its eventual sentences and positive sentences, and levels containing
the specified eventual values. For each negated sentence and each index
$\xi$ above the start, there is one of the following certificates beyond
$\xi$.
\begin{enumerate}
\item For $e\notin N$, one level falsifies the coded sentence.
\item For $e\notin F$, one level fails to have a unique value or two levels
have different unique values.
\end{enumerate}
For the second assertion, if all levels beyond $\xi$ had unique values
and every two agreed, the value at $\xi+1$ would be its unique value at every height greater than $\xi$. For a fixed $\xi$, take the certificates along the finite list and
increase a single rank bound at each step. This argument uses finite
induction, including for the internally finite lists in compactness.
Given the hierarchy $h$ through $\eta$, ask that for every negative
entry in the list some certificate in $h(\eta)$ gives indices above
$\xi$, with the actual lower hierarchy graphs and correct tables displaying
one of the indicated failures. All these witnesses are bounded by
$h(\eta)$ and the verification is $\Dp$ by Lemma~\ref{tables}.
At a limit $\delta$ from Lemma~\ref{iteration}, each negated sentence
therefore has refutations beyond every proposed internal threshold.
Each positive sentence holds there since all earlier levels are available,
and the original sentences on the list hold as well. Countable compactness
gives the claimed countable model.
\end{proof}

\begin{example}[Two ways for a definition to fail]
The formula $x\ne x$ fails uniqueness everywhere. For a different
failure, define $x$ to be $\varnothing$ when $G$ holds and
$\{\varnothing\}$ when $G$ fails. Every sufficiently high level has a
unique value, and for every ordinal $\alpha$ each of the two values occurs at some height greater than $\alpha$. A
single failure-of-uniqueness test would miss this case.
\end{example}

\begin{corollary}\label{agreement}
The model in \textup{(ii)} can also satisfy $\ZR$. For each $\psi\in F$
one can require its unique current value in the model to equal its unique
internal eventual output. The structure interpreted using the latter
output then has the intended first-order theory.
\end{corollary}
\begin{proof}
Include every axiom of $\ZR$ and one agreement sentence per code in $F$
in the preceding theory. Each limit level $V_\delta$ used for a finite
list satisfies $\ZR$. The hierarchy graphs for earlier indices belong to $V_\delta$. For Separation, use the ambient satisfaction table for
$V_\delta$ and bounded Separation to form the desired subset of the
given set. Every subset of a member of $V_\delta$ belongs to $V_\delta$.
The remaining axioms follow by closure of a limit level under constructions that increase set rank by at most a fixed finite ordinal, Infinity and
well-foundedness. For each of the finitely many agreements, begin the
search above its actual threshold and output rank. In the resulting limit level $V_\delta$, the definition has
its ambient eventual value $a$ both at height $\delta$ and at every
height $\beta$ with $\alpha\le\beta<\delta$, where $\alpha$ is its
chosen threshold. Finite satisfiability and Lemma~\ref{struct} give the result.
\end{proof}

\section{A level containing the actual objects}\label{common}

By the definition in Section~\ref{intro}, $b>0$ is a common stage exactly when for every $\beta\ge b$ the
level $V_\beta$ realizes $N$ and, for every $\psi\in F$ with eventual
output $a$, one has
$\{x\in V_\beta: V_\beta\models\psi(x)\}=\{a\}$.

\begin{lemma}[Propagation of values]\label{propagate}
Over $\K^-$,
\[
       (\forall\beta\ge b\ V_\beta\models N)
                  \quad\Longrightarrow\quad b\text{ is a common stage}.
\]
\end{lemma}
\begin{proof}
Fix $\psi\in F$. Consider the following three sentences, expressed using
literal relativization of $\psi$ to the indicated set.
\begin{enumerate}
\item There is exactly one $x$ satisfying $\psi(x)$.
\item If $m$ is a greatest set under inclusion, the structure $(m,\in)$
has the same unique value for $\psi$ as the current universe.
\item There is a positive ordinal $t$ such that every available level
of index at least $t$ has the same unique value for $\psi$ as the
current universe.
\end{enumerate}
All three are eventual. For the second, a greatest set exists at a
successor level and is then precisely the preceding level. For the third,
use a true threshold after the output stabilizes. Consequently all three
sentences hold at every index at least $b$. By induction starting at $b$,
the unique value there persists. At successors use the second sentence.
At a limit $\gamma>b$, take $\max(b,t)<\gamma$ for the $t$ given by
the third sentence. That level is available, so its value is the one at
$b$ by induction. Far enough out this common value is the actual output.
\end{proof}

\begin{proof}[Proof of Theorem~\ref{three}, part \textup{(iii)}]
Apply $\Bound$ to $\mathsf N(e)$ in its form~\eqref{normal}, including
the threshold in the existential witness. If the bounded witness is a tuple, its threshold is a coordinate of
its Kuratowski code. A transitive level containing the tuple contains that
coordinate as well. Thus the index of the bounding level exceeds each
actual witness threshold, and every level from that index on realizes $N$. Lemma~\ref{propagate} then gives a common stage $b$ such that $V_b$ contains all natural objects.

Conversely suppose $V_\eta$ contains every natural object. Fix a true
instance $P(n)\equiv\exists x\,\forall y\,\theta(n,x,y)$ of~\eqref{normal}.
Let $\xi$ be the least index such that $V_\xi$ contains an ambient witness.
Ordinal induction gives the least index without forming a set of ambient
witnesses. Since $V_0$ is empty and limit levels are unions,
$\xi=\zeta+1$. Every candidate in $V_\zeta$ has a counterexample, and
$\Dp$-Collection on $V_\zeta$ bounds them all. Write $n$ as a numeral in
the formula which selects the least available index containing an $x$ such that $\forall y\,\theta(n,x,y)$ holds in the level in which the formula is evaluated. At sufficiently large heights, $V_\xi$ is available, its ambient witness still satisfies this universal formula, and no member of any earlier level satisfies it. Thus $\xi$ is natural, so $\xi\in V_\eta$ and
$\xi<\eta$. An ambient witness belongs to $V_\xi\subseteq V_\eta$.
This proves each instance of $\Bound$.
\end{proof}

\paragraph{Naming a threshold.}
For a fixed sentence code $e\in N$ let $\tau_e$ be the least positive
index after which the sentence holds, including that index. Let $t_e$
denote the formula specifying the least positive ordinal with this
property when only available levels are tested. Here the coded sentence
is literally relativized to the level. In every sufficiently high level
$t_e$ defines $\tau_e$. Indeed, once a hierarchy through $\tau_e$ is
present, its restrictions through all smaller ordinals are present. For
each $0<\zeta<\tau_e$ a refutation occurs at an index in
$[\zeta,\tau_e)$. These refutations exclude every smaller positive candidate. All available hierarchy graphs agree with the ambient ones, so $\tau_e$ satisfies the required universal condition. This proves in $\K^-$ that
each $\tau_e$ is a natural ordinal.

\begin{example}[Exact thresholds]
For a fixed finite ordinal $k$, the sentence that the ordinal $k$ exists
has least threshold $k+1$, since $k\in V_\beta$ exactly when $k<\beta$.
The sentence that a nonzero limit ordinal exists first holds at
$V_{\omega+1}$ and holds thereafter. Its threshold is $\omega+1$, although
its least ordinal witness is $\omega$.
\end{example}

\begin{lemma}[Least realization]\label{first}
In $\K^-$, if any positive level realizes $N$, the least such level
$V_\delta$ satisfies $\ZR$, agrees with the ambient universe on $\mathsf N,\mathsf F$ for
ambient codes, and identifies the current and internal eventual values of
each $\psi\in F$.
\end{lemma}
\begin{proof}
The least $\delta$ exists by induction and exceeds $\omega$, since the
existence of a nonzero limit ordinal is eventual. For each $e\in N$,
the conditional asserting that any greatest set under inclusion satisfies
$e$ is also eventual. If $\delta=\gamma+1$, it would follow that
$V_\gamma\models N$, contrary to minimality. Thus $\delta$ is a limit.
The verification of $\ZR$ in Corollary~\ref{agreement} for a given limit
uses only $\K^-$.

For $e\in N$, the sentence that $t_e$ has a unique value is eventual,
so $V_\delta$ has its own least threshold $t_e^\delta$. All levels and
their truth tables below $\delta$ are available there. This gives the
correct positive sentence. Moreover,
\[
       \forall\gamma<\delta\ \exists e\in N\ (\gamma<t_e^\delta).
\]
Indeed, a positive common upper bound below $\delta$ would itself index
an earlier level realizing every member of $N$. This cofinality assertion
does not presuppose that the thresholds form a set.

For a valid $d\notin N$, the sentence saying that some available level
above $t_e$ refutes $d$ is eventual for each $e\in N$. After $t_e$
stabilizes, one fixed refuting level above $\tau_e$ suffices. Hence
$V_\delta$ has such refutations cofinally, which proves $d\notin N^{V_\delta}$. For $d\notin F$ use a failure of uniqueness or two different
unique values as before. For $d\in F$, the first and third sentences in
Lemma~\ref{propagate} give $d\in F^{V_\delta}$ and identify the internal eventual value with its value in $V_\delta$.
\end{proof}

In particular the least realizing level has the correct \emph{codes}.
Identification of its individual outputs with the ambient sets is the
stronger demand measured by a common stage. The preceding results give,
over $\K$,
\[
                             \Bound\ \Longrightarrow\ \Comp
                                      \ \Longrightarrow\ \Sep .
\]

\begin{corollary}\label{joint}
Over $\K$, \textup{(iii)} holds if and only if there are arbitrarily high
limit levels satisfying $\ZR$, realizing $N$, agreeing on both predicates, and giving every natural object as both the current and the
internal eventual value of its defining formula.
\end{corollary}
\begin{proof}
Take a common stage $b$. The least realization and part \textup{(ii)}
give $\Comp$, so $N$ and $F$ are sets. For each $\xi>b$, perform the
search of Section~\ref{judgments} on the entire tagged set of negative
codes. Each code has a refuting certificate beyond $\xi$, checked by a
$\Dp$ formula. Apply $\Dp$-Collection on this set of codes to obtain
certificates bounded in a single level. Searching for such a bound is
again a $\Dp$ test on the supplied hierarchy, with $N,F$ as fixed
parameters. Lemma~\ref{iteration} yields arbitrarily high limits at
which the negative refutations are cofinal. Their positive answers and
actual outputs follow from the common stage. Conversely, even one
of the indicated levels contains every natural object.
\end{proof}

\begin{proposition}\label{single}
In $\K^-$, suppose $N$ exists as a set. Either one ordinary
$\Pi_2$-Collection instance on $N$, or one ordinary $\Pi_2$-Replacement
instance on $N$, suffices for a common stage.
\end{proposition}
\begin{proof}
Use the sentence stabilization predicate $\Tail(e,\alpha)$ in its ordinary $\Pi_2$ form from Lemma~\ref{tables}.
Collection for this relation gives a set containing a threshold for each
$e\in N$. Separate its ordinals, take their supremum (enlarged to $1$
if needed), and apply Lemma~\ref{propagate}.

For Replacement use the relation $L(e,\alpha)$ saying that
$\Tail(e,\alpha)$ holds and that, for every supplied hierarchy through
$\alpha$ and simultaneous correct truth table $T$ for it,
\[
 \forall\zeta\in\alpha\,
   \bigl(0<\zeta\ \longrightarrow\
       \exists\beta\in\alpha\ (\zeta\le\beta\ \land\ T(\beta,e)=0)\bigr).
\]
For a supplied hierarchy, table and auxiliary data $d$, write the
correctness check as $\forall v\,A(\alpha,d,v)$ with $A$ ordinary
bounded, and the displayed clause as $C(e,\alpha,d)$, also bounded.
The extra condition on a least threshold then has the prenex form
\[
        \forall d\,\exists v\,[\neg A(\alpha,d,v)\lor C(e,\alpha,d)].
\]
Together with $\Tail(e,\alpha)$ this remains ordinary $\Pi_2$ by
combining the two universal blocks and the two existential blocks.
A correct simultaneous table exists in the base. If $\alpha$ is a
threshold, every failure at or above $\zeta$ is already below $\alpha$.
Consequently the clause excludes precisely the smaller positive thresholds,
and $L(e,\alpha)$ holds exactly for $\alpha=\tau_e$ when $e\in N$. The required Replacement instance produces a set $c$
such that
\[
       \forall\alpha\,
        (\alpha\in c\ \longleftrightarrow\ \exists e\in N\,L(e,\alpha)),
\]
since $\forall e\in N\,\exists!\alpha\,L(e,\alpha)$. Its supremum is a
common stage.
\end{proof}

\begin{corollary}[Characterization of common stages]\label{exactstage}
For every positive ordinal $b$, already over $\K^-$,
\[
 b\text{ is a common stage}\quad\Longleftrightarrow\quad
                 V_b\text{ contains every natural object}.
\]
Over the same base, \textup{(iii)} is equivalent to existence of the set
$N$ together with the least-threshold Replacement instance of
Proposition~\ref{single}. Over $\ZR$ that instance alone is equivalent
to \textup{(iii)}.
\end{corollary}
\begin{proof}
The forward implication follows by evaluating each definition at $b$.
For the converse every $\tau_e$ with $e\in N$ is natural, so
$\tau_e\in V_b$ and $\tau_e<b$. Thus every $V_\beta$ for $\beta\ge b$
realizes $N$, and Lemma~\ref{propagate} applies.

Given a common stage, Lemma~\ref{first} and bounded quantification over the
satisfaction table of the least realization supply the real $N$. To
form the range of $e\mapsto\tau_e$, use a simultaneous truth table
through $b$. For $e\in N$ its least threshold is exactly the least
positive $\alpha\le b$ such that the table records the sentence as true at every
index from $\alpha$ through $b$. The sentence also holds at every later index.
Bounded Separation from $b+1$, with $N$ and the table as parameters,
therefore gives the range. This proves the indicated instance with
domain $N$. If it is formulated with the universal domain quantifier
of axiom~(11), include the condition that $e$ codes a sentence in $L(e,\alpha)$. Any set on which
$L$ is total then consists of members of $N$, and the same bounded
table test, restricted to this set, gives its exact range.
Proposition~\ref{single} gives the reverse implication. Full Separation in $\ZR$ supplies $N$ unconditionally.
\end{proof}

This proves the upper bounds of Theorem~\ref{scale}. Choice is
unnecessary for these upper bounds. The single Separation instance
forming $N$ on $\omega$ is ordinary $\Sigma_3$ by Lemma~\ref{tables}.

\section{The first realizing level in ambient \texorpdfstring{$\ZFC$}{ZFC}}\label{sup-first}

Work in ambient $\ZFC$ throughout this section. For transitive structures $A\subseteq B$ write $A\prec_{\Sigma_n}B$ if, for every $\Sigma_n$ formula $\varphi$ and every tuple $\vec a$ from $A$,
\[
                 A\models\varphi[\vec a]\quad\Longleftrightarrow\quad
                 B\models\varphi[\vec a].
\]
When $B=V$ the right-hand side denotes the corresponding assertion of the ambient theory. For fixed $n$, partial truth for that syntactic class makes the condition first-order expressible. The distinction between
realizing $N$ and containing every natural object is witnessed below by a specific ordinal. Its construction uses the thresholds that the first realizing level assigns to its own predecessors.

Let $P$ be $\varnothing$, $\{r\}$ for a fixed real $r\subseteq\omega$,
or $\mathcal R=\mathcal P(\omega)$. An instance $i=(e,\vec p)$ consists
of a formula code and a tuple from $P$ of the indicated length. Define
\begin{align*}
 i\in N_P\quad\Longleftrightarrow\quad&
 \exists\alpha>0\ \forall\beta\geq\alpha\,
 (\vec p\in V_\beta^{\,\ell(\vec p)}\ \land\ V_\beta\models e[\vec p]),\\
 u(P)=\min\{\xi>0:{}&P\subseteq V_\xi\text{ and }
 V_\xi\models e[\vec p]\text{ for every }(e,\vec p)\in N_P\}.
\end{align*}
Here $V_\beta^{\,k}$ denotes the set of $k$-tuples of elements of $V_\beta$.
Separation forms $N_P$ and Replacement collects the least thresholds of its
members. Their supremum, enlarged to contain the parameters, witnesses that
the minimum exists. Write $u=u(\varnothing)$ and $\delta=u(P)$. In the parameter-free case the first realizing height and the first common height are
\[
 u=\min\{\xi>0:V_\xi\models N\},\qquad
 s=\min\{b>0:\forall\beta\ge b\ (V_\beta\models N)\}
    =\sup_{e\in N}\tau_e .
\]
Indeed every common height bounds the least positive threshold $\tau_e$ of each sentence, and their supremum is itself a threshold for each of them.

\begin{proposition}\label{sup-thresholds}
For each $i\in N_P$ let $t_i$ be the least positive threshold as computed
in $V_\delta$ using its available levels. Then
\[
                         \sup_{i\in N_P}t_i=\delta ,
\]
and, for every instance $i=(e,\vec p)$,
\begin{equation}\label{sup-character}
 i\in N_P\ \Longleftrightarrow \exists\xi\in(0,\delta)\ \forall\beta\in[\xi,\delta)\,
 [\vec p\in V_\beta^{\,\ell(\vec p)}\land V_\beta\models e[\vec p]].
\end{equation}
Moreover $\beth_\delta=\delta$, $V_\delta=H_\delta$, and
$V_\delta\prec_{\Sigma_1}V$ with all parameters in $V_\delta$.
Here $H_\kappa=\{x:|\operatorname{tc}(\{x\})|<\kappa\}$, where
$\operatorname{tc}$ denotes transitive closure.
\end{proposition}
\begin{proof}
The argument for Lemma~\ref{first} permits a finite tuple of parameters
at each step. For clarity, $\delta>\omega+\omega$ since the existence of
that ordinal is eventual. At a successor height, the conditional saying
that a largest set under inclusion contains every coordinate of $\vec p$ and satisfies the
given eventual formula there holds eventually. The preceding level would
therefore realize all of $N_P$. Hence $\delta$ is a limit and all levels
below it are available. For each fixed $i\in N_P$ the formula computing
the least threshold from available levels eventually gives its true value
$\tau_i$. A hierarchy through $\tau_i$ displays all earlier failures,
and every available hierarchy is correct. Existence of this threshold
is consequently eventual and holds in $V_\delta$. A common bound for
the $t_i$ below $\delta$ would itself give an earlier realizing level,
including all parameters by their tautological instances.
If $j\notin N_P$, the assertion that some available level above the
computed threshold for $i$ contains the parameters of $j$ and falsifies
$j$ is eventual. Use one fixed such level above $\tau_i$. The combined
parameter tuple is allowed, so the assertion holds at $\delta$. This
gives failures cofinally below $\delta$ and proves \eqref{sup-character}.

For each $i\in N_P$ the assertion that the beth sequence exists through
the computed threshold for $i$ is eventual. The sequence starts with
$\beth_0=\aleph_0$, has $\beth_{\xi+1}=2^{\beth_\xi}$, and takes suprema
at limits. Once the true threshold is fixed, all data verifying that
particular initial sequence belong to a fixed level. Inside the limit level
$V_\delta$ every displayed sequence is correct. Indeed it contains every
subset of each of its ordinals and every bijection between any two of
its ordinals. A bijection there from an ordinal to a power set is consequently a bijection in the ambient universe. Thus $\beth_{t_i}<\delta$ for cofinally many $t_i$,
and continuity gives $\beth_\delta\leq\delta$. The reverse inequality follows by induction from $\xi\leq\beth_\xi$. Thus $\delta$ is an uncountable strong limit cardinal and every earlier level has size
less than $\delta$. Conversely, if the transitive closure of $\{x\}$
has infinite size $\mu<\delta$, its well-founded relation has height
less than $\mu^+<\delta$. The finite case gives finite rank.
This proves $V_\delta=H_\delta$.

For every uncountable cardinal $\kappa$, $H_\kappa\prec_{\Sigma_1}V$.
Given a witness to an existential bounded-matrix formula in $V$, take
an elementary substructure of a sufficiently high $V_\theta$ containing
the witness and containing the transitive closures of the parameters
pointwise. Downward L\"owenheim--Skolem gives such a substructure of size
at most the larger of $\aleph_0$ and the sizes of these finitely many
closures. Its transitive collapse fixes the parameters, and the collapsed
witness belongs to $H_\kappa$. Bounded absoluteness gives the assertion
there and gives the reverse implication as well. For the convention
allowing bounded quantifier closure, choose $V_\theta$ reflecting the
particular $\Sigma_1$ formula. The transitive collapse of the
elementary substructure lies pointwise in $H_\kappa$, and ordinary
$\Sigma_1$ formulas are upward absolute between transitive sets, by
induction. Apply this to
$\kappa=\delta$.
\end{proof}

\begin{example}[One real and all reals]\label{sup-cf}
The cofinality of the first realizing height satisfies
\[
 \cf(u)=\cf(u(\{r\}))=\aleph_0,\qquad
 \aleph_1\leq\cf(u(\mathcal R))\leq 2^{\aleph_0}.
\]

In the first two cases the cofinal family of Proposition~\ref{sup-thresholds}
is countable, and $\delta$ is a limit. For $P=\mathcal R$, fix any
sequence $(i_n:n<\omega)$ in $N_{\mathcal R}$. A single real $q$
codes all the syntax, tuple lengths, and bits of the real parameters,
using an arithmetic pairing function. With $q$ as its only parameter,
assert that there is an $\alpha>0$ such that, for every
$n\in\omega$ and every verified hierarchy and satisfaction table
at an index $\beta\ge\alpha$, the level contains the parameters of
$i_n$ and the table records $i_n$. The decoding is absolute once the
fixed arithmetic data and decoded tuples are present.
Ambient Replacement bounds all the true thresholds. Above a level
containing this bound, every table that occurs gives a correct answer,
so the displayed assertion is eventual, including at successor levels.
At $V_\delta$ complete tables occur for every $\beta<\delta$.
Its $\alpha$ therefore bounds every $t_{i_n}$. If $\cf(\delta)=\aleph_0$,
we could choose a sequence $t_{i_n}$ cofinal in $\delta$, a contradiction.
The upper bound counts the instances. In particular
$2^{\aleph_0}=\aleph_1$ implies $\cf(u(\mathcal R))=\aleph_1$.

\end{example}

\paragraph{A uniform local test for two quantifier blocks.}
For a code $d$ of a prenex $\Sigma_2$ formula and a matching finite
tuple $\vec a$, define one first-order predicate $L(d,\vec a)$.
It asserts the existence of an ordinal $\kappa$, a hierarchy graph with
last level $M=V_{\kappa+\omega}$, and the sequence $n\mapsto\kappa+n$
verifying the index. Inside the displayed $M$, require that $\kappa$
is an uncountable cardinal, that $\vec a$ has its entries in
$H_\kappa$, and that the satisfaction relation of $H_\kappa$ holds at
$d[\vec a]$. Cardinalhood is tested in $M$. The outer formula only
checks the graph and the ordinal sequence and relativizes these
remaining tests to the set $M$.

Any witness to $L(d,\vec a)$ in an ambient level contains the true hierarchy graph.
The set $M$ contains all bijections relevant to cardinalhood of
$\kappa$. In $M$ one forms $H_\kappa$ by taking those $x\in V_\kappa$
belonging to a transitive set of size $<\kappa$. Every actual such $x$
has rank $<\kappa$, since a well-founded relation on $\mu$ elements
has height $<\mu^+$ for infinite $\mu$. A transitive cover can be
taken to be $\operatorname{tc}(\{x\})$, and its enumeration, as well
as all finite assignments and satisfaction data for $H_\kappa$, belong
to $M$. Thus the displayed domain equals the ambient $H_\kappa$ and its table gives satisfaction in that structure.
If $L(d,\vec a)$ holds in one level, the same witnesses verify $L(d,\vec a)$ in every level of greater height.

For $\sigma(\vec a)\equiv\exists b\,\forall z\,D(b,z,\vec a)$ with
bounded $D$, the preceding $\Sigma_1$ absoluteness gives
\[
             L(\cl{\sigma},\vec a)\quad\longleftrightarrow\quad
             \sigma(\vec a)\qquad\text{in } V .
\]
A witness $b$ in the ambient universe satisfies the same universal condition in any sufficiently large $H_\kappa$
containing it and $\vec a$. Conversely, an ambient counterexample to
a universal matrix with parameters in $H_\kappa$ would already have
a witness there. This is the hereditary-size form of the local test
for $\Sigma_2$ truth~\cite{Local}. For any \emph{set} $I$ of instances,
use ambient Separation to select its true instances and Collection to
bound one complete set of verification data for each. Above a level
containing these data and the inputs, the test gives the ambient answer
to every member of $I$, at limit and successor heights alike.

In $V_\delta$ the same predicate computes its own prenex $\Sigma_2$
truth. For each of its witnesses and parameters choose
$\kappa<\delta$ above their hereditary sizes. This is possible since
$V_\delta=H_\delta$ and $\delta$ is a limit cardinal. The verifying
hierarchy through $\kappa+\omega$ is then available. Both $H_\kappa$
and $V_\delta$ share $\Pi_1$ truth with $V$ on their respective
parameters.

\begin{theorem}\label{sup-coll}
Let $\delta=u(P)$ for any of the parameter sets $P$ specified above.
\begin{enumerate}[label=\textup{(\roman*)},ref=(\roman*)]
\item\label{sup-coll:sentences} For parameters $\vec p$ from $P$ and
bounded $D$, allowing finite blocks of variables, one has
\[
 V_\delta\models\exists x\,\forall y\,\exists z\,D(x,y,z,\vec p)
 \quad\Longleftrightarrow\quad
 V\models\exists x\,\forall y\,\exists z\,D(x,y,z,\vec p).
\]
\item\label{sup-coll:cofinal} The heights $\gamma<\delta$ for which
$V_\gamma\prec_{\Sigma_2} V_\delta$ are cofinal in $\delta$. Explicitly,
let $\Sigma_2(n)$ denote the codes of ordinary prenex $\Sigma_2$ formulas
with $n$ free variables, taken in the fixed order used for assignments.
Then
\[
 \begin{gathered}
   \forall\rho<\delta\quad \exists\gamma\in(\rho,\delta)\quad
   \forall n\in\omega\quad \forall\varphi\in\Sigma_2(n)\quad
   \forall\vec a\in V_\gamma^{\,n}\\
   \bigl(V_\gamma\models\varphi[\vec a]\;\longleftrightarrow\;
         V_\delta\models\varphi[\vec a]\bigr).
 \end{gathered}
\]
For each $\rho$ one infinite limit ordinal $\gamma$ works for all these
formulas and tuples, including the empty tuple for a sentence.
\item With arbitrary parameters in $V_\delta$, the level satisfies
ordinary $\Pi_1$-Collection and fails ordinary $\Pi_2$-Collection.
\end{enumerate}
\end{theorem}
\begin{proof}
Put $\sigma(x,\vec p)=\exists y\,\forall z\,\neg D(x,y,z,\vec p)$ and
$\chi(\vec p)=\exists x\,\neg L(\cl{\sigma},(x,\vec p))$. For this fixed arity we may use the entries directly as free variables in the local test, forming their tuple only inside a proposed $M$. A true ambient
witness to the displayed three-block formula witnesses $\chi$ in every
sufficiently high level because every witness to $L$ yields the asserted ambient truth.
Thus $V_\delta\models\chi[\vec p]$, giving the forward transfer into
$V_\delta$ by its local test. Conversely, an internal witness makes
$\chi[\vec p]$ hold in every earlier level containing it and the
parameters, since witnesses to $L$ remain witnesses in higher levels. By \eqref{sup-character}
$\chi[\vec p]$ is eventual in $V$. Reflection of the single formula
$\chi$ at arbitrarily high levels containing $\vec p$ gives
$V\models\chi[\vec p]$, as required.

Write $\operatorname{Agree}_2(\gamma)$ for one first-order formula. It requires an
infinite limit ordinal $\gamma$, a hierarchy through $\gamma$ and a
complete satisfaction table $T$ for $V_\gamma$, including its space
of finite assignments. For every prenex $\Sigma_2$ code $d$ and
matching assignment $\vec a$ in that space, require the following agreement. On the right, the input to the local test consists of the entries for the free variables of $d$, in their specified order:
\[
                    T(d,\vec a)=1\quad\longleftrightarrow\quad
                    L(d,\vec a).
\]
Fix $i\in N_P$. Let $\operatorname{Thr}_i(t)$ say that $t$ is the
least positive threshold for this fixed instance, computed from the
available levels as in Proposition~\ref{sup-thresholds}. Using only the
original parameter tuple of $i$, form the assertion
\[
  \exists t\,\exists\gamma\,
  \bigl(\operatorname{Thr}_i(t)\land t<\gamma
       \land\operatorname{Agree}_2(\gamma)\bigr).
\]
To see that it is eventual, first work in $V$. By L\'evy reflection for
the uniform partial truth predicate, choose an infinite limit
$\lambda>\tau_i$ with $V_\lambda\prec_{\Sigma_2}V$. The prenex
$\Sigma_2$ codes paired with matching tuples from $V_\lambda$ form a set.
Above a height containing the hierarchy and satisfaction table for
$V_\lambda$, simultaneous stabilization of $L$ on these pairs gives
$\operatorname{Agree}_2(\lambda)$ at every sufficiently high level.
Proposition~\ref{sup-thresholds} also gives $\operatorname{Thr}_i(\tau_i)$
at every sufficiently high level. There $t=\tau_i$ and $\gamma=\lambda$
witness the displayed assertion.

Now fix $\rho<\delta$. Proposition~\ref{sup-thresholds} gives an
$i\in N_P$ whose threshold $t_i$, as computed in $V_\delta$, exceeds
$\rho$. Since $V_\delta$ realizes every instance in $N_P$, it satisfies
the displayed assertion for this $i$. Its witness is an infinite limit
ordinal $\gamma$ with $\rho<t_i<\gamma<\delta$. At this $\gamma$ the
table gives satisfaction in $V_\gamma$, while $L$ computes prenex
$\Sigma_2$ truth in $V_\delta$. The condition on all codes and all
matching assignments in $\operatorname{Agree}_2(\gamma)$ therefore
gives part~\ref{sup-coll:cofinal}.

For $Q(x,b,\vec p)=\forall z\,D'(x,b,z,\vec p)$, suppose
$V_\delta\models\forall x\in a\,\exists b\,Q(x,b,\vec p)$.
Choose such a reflecting $V_\gamma$ containing $a,\vec p$. For each
$x\in a$ there is $b\in V_\gamma$ with $V_\gamma\models Q[x,b,\vec p]$
by agreement on $\exists b\,Q$. Then $V_\delta\models Q(x,b,\vec p)$ by
$\Pi_1$ agreement. The collecting set is $V_\gamma\in V_\delta$.

This includes $\Delta_0$-Collection, which deals with the bounded
quantifier closure in ordinary $\Pi_1$ formulas. For bounded $D$, it
makes $\forall v\in a\,\exists w\,D$ equivalent to
$\exists B\,\forall v\in a\,\exists w\in B\,D$.
Induction on formulas now puts ordinary $\Sigma_1$ formulas in
existential prenex form, and negation gives universal prenex forms for
ordinary $\Pi_1$ matrices. Thus the collecting argument applies to
the entire ordinary $\Pi_1$ scheme.

For failure of $\Pi_2$-Collection, take $a=N_P$, which belongs to $V_\delta$
because its members are codes and finite tuples of reals. The single
relation $Q(i,\alpha)$ saying that $\alpha$ is a positive threshold
for $i$ at all available levels is ordinary $\Pi_2$.
Universally test all hierarchy graphs and all proposed negative tables.
The hierarchy check is ordinary $\Pi_1$ and the finite table recursion
is bounded in its supplied data, as in Lemma~\ref{tables}.
In $V_\delta$ this gives
\begin{align*}
 &\forall i\in N_P\ \exists\alpha\,Q(i,\alpha),\\
 &\neg\exists B\ \forall i\in N_P\ \exists\alpha\in B\,Q(i,\alpha).
\end{align*}
In fact the ordinals in any $B\in V_\delta$ are bounded in $\delta$,
whereas the least possible witnesses $t_i$ are cofinal.
\end{proof}

\begin{theorem}[The first realization and the second-order L\"owenheim number]\label{sup-gap}
Let $\ell_2$ be the supremum of all ordinals $\alpha$ for which the
predicate $x\in\alpha$ has a parameter-free $\Pi_2$ definition in $V$.
Let $u$ be the least positive height such that $V_u\models N$, and
let $c_2$ be the least infinite limit $\gamma$ such that $V_\gamma$
and $V$ agree on all prenex $\Sigma_2$ formulas with parameters in
$V_\gamma$. Reflection for the uniform partial truth predicate supplies
such a $\gamma$. Let $s$ be the least common stage of
Section~\ref{common}. Then
\[
                   \ell_2<u<c_2<s .
\]
There is an infinite limit ordinal $\gamma<u$ such that every satisfiable
finitary second-order sentence has a full model whose domain is an ordinal
$\eta<\gamma$. This model has cardinality $|\eta|\leq\eta<\gamma$.
There is a parameter-free formula that eventually defines precisely
$c_2$. In $V_u$ the same formula defines a unique ordinal strictly below $u$.
\end{theorem}
\begin{proof}
\emph{A uniform bound on ordinal domains.}
Apply Theorem~\ref{sup-coll}\ref{sup-coll:cofinal} with $P=\varnothing$,
so $\delta=u$. Fix one of the resulting infinite limit ordinals $\gamma<u$. This choice
gives agreement between $V_\gamma$ and $V_u$ for every prenex
$\Sigma_2$ formula and every matching tuple from $V_\gamma$.

Let $\sigma$ be a satisfiable finitary second-order sentence. By Choice
in $V$, we can transport a model of $\sigma$ to a nonzero ordinal.
The assertion $S_\sigma$ that some nonzero ordinal carries a full model
of $\sigma$ has a parameter-free prenex $\Sigma_2$ expression with
the domain in its leading existential block. The general
$\Sigma_2$-completeness result for full second-order satisfiability
is given in V\"a\"an\"anen~\cite[Proposition~8]{VaaSO}.

Let $K$ be the finite set of relation arities occurring in $\sigma$,
including the arity $j+1$ for each graph of a $j$-ary function used in
the translation. Write $\vec I$ for the interpretations of the nonlogical symbols
in $\sigma$, and $\vec D,\vec P$ for the lists $(D_k)_{k\in K}$ and
$(P_k)_{k\in K}$. With the bounded abbreviations defined below, take
\[
S_\sigma\ \equiv\
 \exists\eta\,\exists\vec I\,\exists\vec D\,\exists\vec P\,\forall z\,
 \left[
 \begin{aligned}
 &\Ord^+(\eta)\land A_\sigma(\eta,\vec I,\vec P)
        \land \sigma^*(\eta,\vec I,\vec P)\\
 &{}\land\bigwedge_{k\in K}\Bigl(\operatorname{Prod}_k(D_k,\eta)
     \land \bigl(z\in P_k\ \longleftrightarrow\
                    (\forall x\in z)\,x\in D_k\bigr)\Bigr)
 \end{aligned}
 \right].
\]
Here $\Ord^+(\eta)$ says that $\eta$ is a nonempty transitive set of
transitive sets. Each vector quantifier abbreviates a finite list of
individual quantifiers. The conjunction over $K$ is part of the syntax
of this particular sentence.

To recognize tuple codes in the membership language, first put
\[
\begin{aligned}
 H(d,a,b)&\equiv a\in d\land b\in d\land
                  (\forall v\in d)(v=a\lor v=b),\\
 \operatorname{Pair}(t,a,b)&\equiv
    (\exists s\in t)(\exists d\in t)
      \bigl[H(s,a,a)\land H(d,a,b)\land H(t,s,d)\bigr].
\end{aligned}
\]
The first formula says $d=\{a,b\}$. The second says
$t=\{\{a\},\{a,b\}\}$, including the case $a=b$, when $s=d$.

Code the empty tuple by $\varnothing$ and append $b$ to a tuple with
code $a$ by forming $\langle a,b\rangle$. This gives the recursion
\[
\begin{aligned}
 C_0(t)&\equiv(\forall v\in t)(v\ne v),\\
 C_{k+1}(t,\vec x,b)&\equiv(\exists q\in t)(\exists a\in q)
             \bigl[C_k(a,\vec x)\land\operatorname{Pair}(t,a,b)\bigr].
\end{aligned}
\]
In the coincident case $b=a$, the code is $t=\{\{a\}\}$. Taking
$q=\{a\}\in t$ recovers $a$ in the recursion. To see uniqueness,
suppose also $\operatorname{Pair}(t,a',b')$. Both $\{a'\}$ and
$\{a',b'\}$ belong to $t$, whose sole member is $\{a\}$. Hence
$\{a'\}=\{a',b'\}=\{a\}$, which forces $a'=b'=a$.
When $a\ne b$, the singleton member of $t$ determines $a$, and the
other member $\{a,b\}$ determines $b$ as its unique element distinct
from $a$. In either case the preceding code is accessible through
$\{a\}\in t$. Induction from $C_0$ therefore recovers every coordinate
uniquely, including repeated coordinates. For fixed $k$ the recursion
unfolds to a finite $\Delta_0$ formula. The product test is
\[
\begin{aligned}
 \operatorname{Prod}_k(D,\eta)\ \equiv\ {}&
    (\forall x_1,\ldots,x_k\in\eta)(\exists t\in D)\,C_k(t,\vec x)\\
 &{}\land(\forall t\in D)(\exists x_1,\ldots,x_k\in\eta)\,C_k(t,\vec x).
\end{aligned}
\]
Thus $D$ is exactly the set $\eta^k$ of these tuple codes. At $k=0$
the coordinate quantifiers disappear and the test gives $D=\{\varnothing\}$.

For a proposed graph $G$, write $E_j(G,\vec x,y)$ for the assertion
that the tuple of $j$ inputs $\vec x$ followed by $y$ belongs to the graph.
Evaluation and the requirement of a unique output for every input are expressed by
\[
\begin{aligned}
 E_j(G,\vec x,y)&\equiv(\exists t\in G)\,C_{j+1}(t,\vec x,y),\\
 U_j(G,\eta)&\equiv(\forall x_1,\ldots,x_j\in\eta)(\exists y\in\eta)
   \bigl[E_j(G,\vec x,y)\\[-2pt]
   &\hspace{9em}\land(\forall w\in\eta)
                 (E_j(G,\vec x,w)\longrightarrow w=y)\bigr].
\end{aligned}
\]
The function-graph check in $A_\sigma$ is
$G\in P_{j+1}\land U_j(G,\eta)$. The first conjunct ensures that
every entry of $G$ is a $(j+1)$-tuple from $\eta$ once the product
and power-set clauses hold. The second gives exactly one output for
each input tuple. Both conjuncts
are $\Delta_0$. For a constant or a $k$-ary relation symbol, $A_\sigma$
requires its interpretation to belong to $\eta$ or to $P_k$, respectively.

For a nullary function the only input is the empty tuple, with code
$\varnothing$. Put $e(y)=\langle\varnothing,y\rangle$, the code of
the one-coordinate tuple with entry $y$. Then $E_0(G,y)$ says
$e(y)\in G$. With the product and power-set clauses in force,
\[
 G\in P_1\land U_0(G,\eta)
 \quad\longleftrightarrow\quad
 (\exists!\,y\in\eta)\ G=\{e(y)\}.
\]
Indeed, $G\in P_1$ makes every member of $G$ a code $e(w)$ with
$w\in\eta$, and $U_0$ selects exactly one such value. Conversely,
the singleton $G_y=\{\langle\varnothing,y\rangle\}$ satisfies both
conditions and represents the nullary function with value $y$.

In $\sigma^*$, individual quantifiers are bounded by $\eta$ and
$k$-ary relation quantifiers by $P_k$. An atom $X(x_1,\ldots,x_k)$
becomes $(\exists t\in X)\,C_k(t,\vec x)$. Nested function terms use
$E_j$ with their intermediate values bounded by $\eta$. If $F$ is a
$j$-ary function variable and $G$ represents its graph in $\theta^*$, then
\[
\begin{aligned}
 ((\exists F)\,\theta)^*&\equiv(\exists G\in P_{j+1})
                     (U_j(G,\eta)\land\theta^*),\\
 ((\forall F)\,\theta)^*&\equiv(\forall G\in P_{j+1})
                     (U_j(G,\eta)\longrightarrow\theta^*).
\end{aligned}
\]
Equality and Boolean connectives keep their usual interpretations.
Thus every quantifier in the matrix following $\forall z$ is
membership-bounded.

To see why one $\forall z$ suffices, fix the sets $D_k,P_k$ supplied
by the existential block. Universal quantification distributes over
the finite conjunction in $S_\sigma$, giving
\[
 \forall z\,\bigwedge_{k\in K}(z\in P_k\longleftrightarrow z\subseteq D_k)
 \quad\longleftrightarrow\quad
 \bigwedge_{k\in K}\forall z\,(z\in P_k\longleftrightarrow z\subseteq D_k).
\]
Here $z\subseteq D_k$ abbreviates $(\forall x\in z)\,x\in D_k$.
If the power-set equality fails at some arity $k$, any set belonging
to exactly one of $P_k$ and $\Pow(D_k)$ witnesses the failure at
$z$. Hence $S_\sigma$ has the displayed ordinary prenex $\Sigma_2$ form.

The sentence $S_\sigma$ is true in $V$. Adding a vacuous final
existential block puts it in the form required for the first implication in
\[
 V\models S_\sigma
 \ \overset{\text{Theorem~\ref{sup-coll}\ref{sup-coll:sentences}}}{\Longrightarrow}\
 V_u\models S_\sigma
 \ \overset{\text{Theorem~\ref{sup-coll}\ref{sup-coll:cofinal}}}{\Longrightarrow}\
 V_\gamma\models S_\sigma .
\]
Take witnesses in $V_\gamma$ and let $\mathcal M$ be the resulting
structure on $\eta$. Since $\eta\in V_\gamma$ is an ordinal,
$\eta<\gamma$. Fix $k\in K$. By transitivity and bounded absoluteness,
$\operatorname{Prod}_k(D_k,\eta)$ holds in $V$, so $D_k=\eta^k$ in
$V$. Take any ambient set $R\subseteq\eta^k$. From $D_k\in V_\gamma$
we obtain
\[
               \rank(R)\leq\rank(D_k)<\gamma,\qquad R\in V_\gamma .
\]
The reflected universal quantifier in $S_\sigma$ therefore applies to
$z=R$. The bounded condition $(\forall x\in R)\,x\in D_k$ is absolute,
so its biconditional gives $R\in P_k$. Conversely, if $R\in P_k$,
then $P_k\in V_\gamma$ and transitivity gives $R\in V_\gamma$.
The same biconditional yields $R\subseteq D_k$ in $V_\gamma$, hence
also in $V$. We have proved
\[
                       P_k=\Pow^{V}(\eta^k)\qquad(k\in K).
\]
This gives the full range for each relation quantifier. For a quantified
function of arity $j$, the translation includes $j+1$ in $K$.
Recall that $\eta^j$ denotes the set of input tuple codes. To each
function $f:\eta^j\to\eta$ in $V$ assign its coded graph
\[
             G_f=\{\langle p,f(p)\rangle:p\in\eta^j\}.
\]
Appending one coordinate gives a $(j+1)$-tuple code. Thus
$G_f\subseteq\eta^{j+1}$, so $G_f\in P_{j+1}$ by the power-set
equality just proved, and $U_j(G_f,\eta)$ holds. Conversely, for
$G\in P_{j+1}$ satisfying $U_j(G,\eta)$, define $f_G(p)$ to be the
unique $y\in\eta$ such that $\langle p,y\rangle\in G$. Totality and
uniqueness supply this value for every $p\in\eta^j$. Every member of
$G$ decodes as one such pair, so $G_{f_G}=G$, and also $f_{G_f}=f$.

This bijection includes $j=0$, when $G_f$ is the singleton computed
above. The bounded test $U_j$ is absolute between $V_\gamma$ and $V$.
In the induction on subformulas, apply the induction hypothesis to
$\theta(F)$ with $F$ assigned $f$ and its graph variable assigned
$G_f$. The existential conjunction holds for some graph precisely when
$\theta(f)$ holds for some ambient function $f$. The universal
implication holds for every $G\in P_{j+1}$ precisely when
$\theta(f)$ holds for every ambient function $f$, since relations
failing $U_j$ satisfy the implication vacuously. This proves both
function-quantifier clauses of the induction. We conclude that
$\mathcal M\models\sigma$ in full semantics in $V$, with
\[
                         |\mathcal M|=|\eta|\leq\eta<\gamma .
\]
Thus the ordinal domain may depend on $\sigma$, and the same $\gamma$
works for every $\sigma$. If $\mu_\sigma$ is the least cardinality of a
full model of $\sigma$, this gives $\mu_\sigma<\gamma$ for each
satisfiable $\sigma$ and $\sup_{\sigma\ {\rm satisfiable}}\mu_\sigma\leq\gamma$.

\emph{The inequality $\ell_2<u$.}
Keep this $\gamma$ and use the definition of $\ell_2$ in the statement.
Consider any ordinal $\alpha$ whose membership predicate in $V$
is defined by a parameter-free $\Pi_2$ formula $P_\alpha(x)$.
Put the negation of $P_\alpha$ in prenex $\Sigma_2$ form in ambient
$\ZFC$, writing $F(\xi)\equiv\exists b\,\forall z\,D(b,z,\xi)$ with $D$
bounded and with finite blocks allowed. For every ordinal $\xi$,
\[
                    V\models F[\xi]\quad\Longleftrightarrow\quad
                    \alpha\leq\xi .
\]
The subscript on $P_\alpha$ labels our choice of formula. In particular
$F$ has no set parameter and its only free variable is $\xi$. Thus
$\exists\xi\,(\Ord(\xi)\land F(\xi))$ is a true parameter-free
$\Sigma_2$ sentence, witnessed in $V$ by $\xi=\alpha$. The ordinal test is
bounded, so the quantifiers for $\xi$ and $b$ form one existential block.
Adding a vacuous final existential block gives the $\Sigma_3$ form of
Theorem~\ref{sup-coll}\ref{sup-coll:sentences}, so $V_u$ agrees with $V$ on this sentence. Agreement between $V_u$ and $V_\gamma$ now
gives an ordinal $\xi<\gamma$ with $V_\gamma\models F[\xi]$.

With this $\xi$ as parameter, the same prenex $\Sigma_2$ agreement
gives $V_u\models F[\xi]$. Choose $b\in V_u$ witnessing its existential
block there. By Proposition~\ref{sup-thresholds}, $V_u\prec_{\Sigma_1}V$
with all parameters in $V_u$. It follows by negation that the
$\Pi_1$ assertion $\forall z\,D(b,z,\xi)$ holds also in $V$.
Thus $V\models F[\xi]$ and $\alpha\leq\xi<\gamma$. Since $\gamma$
was fixed independently of $\alpha$, taking the supremum gives
\[
                           \ell_2\leq\gamma<u .
\]
The uniform bound is needed here. By Example~\ref{sup-cf},
$\cf(u)=\omega$, so a countable family of ordinals below $u$ can
have supremum $u$.

\emph{The inequality $u<c_2$.}
Work with the actual real $N\subseteq\omega$ formed in the ambient
universe $V$. Its members are the codes of the parameter-free sentences
true in every $V_\beta$ from some positive height onward. The true
$\Sigma_1$ sentence asserting the existence of a nonzero limit ordinal
fails in $V_\omega$. Thus $c_2$ is a limit above $\omega$, and
$N\in V_{\omega+1}\subseteq V_{c_2}$.

For any real $B$ consisting of sentence codes, let
\[
 \Phi(B)\quad\Longleftrightarrow\quad
 \exists\eta>0\;\bigl[(V_\eta,\in)\models B\bigr].
\]
Here $\eta$ ranges over ordinals. With $B$ as a free set variable,
$\Phi(B)$ has a prenex $\Sigma_2$ presentation. Existentially specify
$\eta$, the hierarchy graph through $\eta$, and the satisfaction table
for $V_\eta$ with its assignment space and syntax data. The hierarchy
check is $\Pi_1$: at a successor it asserts that every subset of the
preceding level belongs to the next one. The table recursion is bounded
in the supplied data. So is the requirement that for each $e\in B$ the
table records truth at every adequate assignment for $e$. Such assignments
exist because $\eta>0$ (Lemma~\ref{tables}).

In $V$, Replacement on $N$ gives the set of least thresholds
$\{\tau_e:e\in N\}$. Its supremum witnesses $\Phi(N)$.
Now apply $\Sigma_2$-correctness with $B$ assigned the very same set
$N$ on both sides:
\[
 V\models\Phi(N)\quad\Longrightarrow\quad
 V_{c_2}\models\Phi(N).
\]
The only occurrence of $B$ in the expanded formula bounds the
quantifier over sentence codes $e\in B$. Thus $V_{c_2}$ uses the
actual $N$ as a set parameter throughout the argument. Let $\eta$ be the reflected
ordinal. The accompanying hierarchy graph is correct
in $V$, since $V_{c_2}$ contains every subset of each of its members.
The table is then the actual satisfaction relation of $V_\eta$ by its
defining recursion. Hence $V_\eta\models N$ in $V$. Since
$\eta\in V_{c_2}$, minimality of $u$ gives $u\leq\eta<c_2$.

V\"a\"an\"anen uses reflection with a real of formula codes in his proof
of $\ell_2<t_2$~\cite[Lemma~5.8, p.~418]{Vaa}. In the proof
of $u<c_2$ the parameter is $N$ itself, and the reflected ordinal is
the height of a level realizing all its sentences.

\emph{The inequality $c_2<s$ and the ordinal defined in $V_u$.}
Take the parameter-free formula $\psi(\gamma)$ saying that $\gamma$ is the least
ordinal satisfying $\operatorname{Agree}_2$. To verify its output, take the set of all
prenex $\Sigma_2$ instances with parameters from $V_{c_2}$. Bound
one complete local verification for each true instance as above.
Enlarge the bound to contain the hierarchies, assignment spaces and
tables for every infinite limit $\gamma\le c_2$. In every level
above this bound, $\operatorname{Agree}_2(\gamma)$ is equivalent, for each such $\gamma$,
to actual prenex $\Sigma_2$ correctness of $V_\gamma$ in $V$.
In particular $\operatorname{Agree}_2(c_2)$ holds and every smaller candidate fails.
Thus $\psi$ defines $c_2$ uniquely in every sufficiently high level.
By Corollary~\ref{exactstage}, $c_2\in V_s$, so $c_2<s$.
The sentence asserting that $\psi$ has a unique ordinal value belongs
to $N$ and therefore holds in $V_u$. Its value there is an ordinal
$\xi$ with $\xi<u<c_2$.

One obtains the same $c_2$ by including bounded quantifier closure in
the definition of ordinary $\Sigma_2$. To see this, suppose an infinite
limit $V_\gamma$ agrees with $V$ on prenex $\Sigma_2$ formulas.
For a prenex $\Pi_1$ relation total on $a\in V_\gamma$ there, each
input has an ambient witness in $V$ by the agreement. Ambient
Collection and Choice give a function on $a$ selecting witnesses.
Existence of such a function has prenex $\Sigma_2$ form, since a
supplied function and its values have bounded graph checks and the
matrix on each selected value is universal bounded. Reflection into
$V_\gamma$ gives Collection for these matrices. As above, this gives
$\Delta_0$-Collection and normalization of ordinary $\Pi_1$ formulas.
At the next step it collects the witnesses in
$\forall v\in a\,\exists w\,Q(v,w)$ for $Q$ ordinary $\Pi_1$.
After bounding $w$ by the collecting set the remaining condition is
ordinary $\Pi_1$ and can be normalized. Induction therefore gives the
same prenex $\Sigma_2$ normal forms in $V_\gamma$ and $V$.

\end{proof}

The ordinal $s$ also has a classical description. Full second-order
quantifiers range over all relations of the indicated finite arities on
the domain. The Hanf number is the least cardinal $\kappa$ such that
every sentence having a model of size at least $\kappa$ has models of
arbitrarily large size. The L\"owenheim number is the least cardinal
$\kappa$ such that every satisfiable sentence has a model of size at
most $\kappa$~\cite[Definition~4.5]{Vaa}. V\"a\"an\"anen's characterization
\cite[Definition~5.15 and Theorem~5.16]{Vaa} uses a transitive
rudimentarily closed parameter set $A$. Take $A=V_\omega$. Each
rudimentary operation on hereditarily finite sets has hereditarily
finite output. The sentences and vocabularies coded in $A$ give
finitary second-order logic up to renaming symbols. Finite sorts in
the source can be coded by unary predicates partitioning one domain,
which preserves infinite model sizes. Each allowed individual parameter
has a parameter-free bounded singleton definition obtained recursively
by listing its members. Thus omitting these parameters preserves
$\Pi_2$ definability: if $D_a$ defines $a$, replace $P(x,a)$ by
$\forall z\,(D_a(z)\to P(x,z))$. Corollary~4.7(2) of~\cite{Vaa}
then identifies $\ell_2$ with the L\"owenheim number of finitary
second-order logic with full semantics.

V\"a\"an\"anen takes the supremum of ordinals $\lambda$ at which a formula
with such a parameter holds in every $V_\beta$ for $\beta\ge\lambda$
and fails at arbitrarily high indices below $\lambda$. For an infinite
such $\lambda$, replacing the hereditarily finite parameter with its
definition yields an eventual sentence of least threshold $\lambda$.
This gives one bound on the supremum. Conversely, fix $e\in N$ and
write $\tau=\tau_e$. Form the parameter-free sentence saying that
there is no largest ordinal, or there is a limit ordinal strictly
greater than the value of $t_e$. Compute $t_e$ by literal
relativization to available levels as in Section~\ref{common}.
At $V_{\tau+n}$ for sufficiently large finite $n>0$ the hierarchy
through $\tau$ exists, so $t_e$ has the true value $\tau$. There is
a largest ordinal and no limit ordinal strictly between $\tau$ and
$\tau+n$. The sentence therefore fails cofinally below
$\lambda=\tau+\omega$. At $V_\lambda$ there is no largest ordinal.
At every $V_\beta$ with $\beta>\lambda$, the limit ordinal $\lambda$
is present above the true computed threshold. Thus $\lambda$ meets
the source's condition (take the dummy parameter $\varnothing$).
For every $e\in N$ this gives a weakly first-order describable ordinal
$\tau_e+\omega>\tau_e$. Hence the two suprema are equal, and
Theorem~5.16 of~\cite{Vaa} gives $s=h$.

To identify the classical strict inequality, let $t_2$ and $h_2$ have
V\"a\"an\"anen's meanings. The first is the least $\alpha$ with
$V_\alpha\prec_{\Sigma_2} V$. Such a height must be a limit above
$\omega$. At a successor height, taking the largest ordinal as parameter
falsifies the $\Sigma_1$ assertion that a larger ordinal exists.
At heights at most $\omega$ the existence of a nonzero limit ordinal
fails. The normalization at the
end of the proof above therefore gives $t_2=c_2$. The ordinal $h_2$
is the supremum of the ordinals $\alpha$ for which $x\in\alpha$ has
a parameter-free $\Sigma_2$ definition. Lemma~5.9 of~\cite{Vaa}
gives this definability for $t_2$ and proves $t_2<h_2$.
Corollary~5.7(1) identifies $h_2$ with the Hanf number $h$ on taking
$A=V_\omega$. V\"a\"an\"anen credits Krawczyk and Marek with earlier independent
proofs of the L\"owenheim and Hanf number identifications in these
two corollaries (see~\cite[pp.~413, 418]{Vaa} and~\cite{KM}). Combining these identifications with the two
inequalities for the first realization height yields
\[
                   \ell_2<u<c_2=t_2<h_2=h=s .
\]

\section{The Collection bound for well-founded models}\label{lower}

Work in $\ZFC$ for the construction of the countermodel. The assertion of well-foundedness tested \emph{in} a candidate foundation is
\[
 \WF(D,E)\quad\longleftrightarrow\quad
 \forall X\subseteq D\,\bigl(X\ne\varnothing\ \longrightarrow\
 \exists x\in X\,\forall y\in X\;\neg(yEx)\bigr).
\]
Here $E\subseteq D\times D$. Thus the subsets available to the foundation enter the test. The next two lemmas let us carry out a descent entirely with set structures.

Call $V_\lambda$ \emph{good} if $\lambda>\omega$ is a limit and
\[
 V_\lambda\models\forall x\,\exists\nu\,\exists f\,
 (\nu\text{ is an ordinal}\ \land\ f:x\hookrightarrow\nu).
\]
Write $G(\lambda)$ for this condition on an available level. The axioms of the auxiliary theory $U$ are precisely the axioms of $\ZRC$, ordinary $\Pi_1$-Collection, and the following two additions. In the second line take one axiom for each ordinary bounded formula $D(z,\vec p)$.
\begin{align*}
 &\forall\alpha\in\Ord\;\exists\lambda\in\Ord\;(\lambda>\alpha\land G(\lambda)),\\
 &\forall\lambda\in\Ord\;\forall\vec p\in V_\lambda\,
 \bigl(G(\lambda)\land\exists z\,D(z,\vec p)
       \ \longrightarrow\ \exists z\in V_\lambda\,D(z,\vec p)\bigr).
\end{align*}
In this notation each entry of the finite tuple lies in the indicated level. The converse in the second line follows from bounded absoluteness.

\begin{lemma}\label{good}
There is a transitive set model of $U$.
\end{lemma}
\begin{proof}
In the ambient universe a good $\lambda$ is a cardinal. Otherwise $\kappa=|\lambda|<\lambda$ and $\Pow(\kappa)\in V_\lambda$ would inject into an ordinal of cardinality at most $\kappa$. For every $\xi<\lambda$, goodness also gives $|V_\xi|<\lambda$. Consequently
\[
 V_\lambda=H_\lambda=\{x:|\operatorname{tc}(\{x\})|<\lambda\},
\]
where $\operatorname{tc}$ is transitive closure. The forward inclusion follows by bounding a transitive closure inside an earlier level. For the reverse inclusion, the ranks represented in a transitive set form an initial segment of the ordinals. Indeed below the rank of an element each smaller ordinal is either attained by a member or lies below the rank of a member, to which induction applies. A transitive set of size $<\lambda$ therefore has no element of rank $\ge\lambda$. This reasoning includes singular $\lambda$.

For parameters from $H_\lambda$ and a true $\exists z\,D(z,\vec p)$, choose a level containing a witness. By downward L\"owenheim--Skolem~\cite[Ch.~12]{Jech}, choose an elementary substructure containing the witness and every element of $\operatorname{tc}(\{\vec p\})$ (equivalently, take the closures of the individual parameters). Its size can be taken to be at most the maximum of $\aleph_0$ and the sizes of these finitely many closures, hence less than $\lambda$. Its transitive collapse fixes the parameters. The image of the witness belongs to $H_\lambda$ and satisfies the same bounded matrix by absoluteness. Good levels are unbounded. At arbitrarily large fixed points of the beth function, the earlier levels have cardinality below the fixed point and the injections witnessing goodness have ranks below the given limit ordinal, because for every relation $f\subseteq A\times B$, Kuratowski coding gives $\rank(f)\le\max\{\rank(A),\rank(B)\}+3$.

Finite L\'evy reflection says that for each fixed finite list $\Phi$ and ordinal $\rho$ there is a limit $\theta>\rho$ such that
\[
 \forall\varphi\in\Phi\;\forall\vec a\in V_\theta\
       \bigl(\varphi[\vec a]\leftrightarrow V_\theta\models\varphi[\vec a]\bigr)
 \qquad\text{\cite[Theorem~12.14]{Jech}.}
\]
Here is the finite list needed for the schemes. Let $S_0(j,\vec a)$
express truth of a coded bounded matrix by evaluating it in a transitive
level containing its arguments. Bounded absoluteness makes the answer
independent of this level. Put
$S_1(j,q,b)\equiv\forall z\,S_0(j,q,b,z)$, where $q$ codes an input
and the parameters. Reflect the cofinality of good levels, the downward
witness implication with $D$ replaced by $S_0$ and its code universally
quantified, and the Collection assertion with $Q$ replaced by $S_1$ and
its code universally quantified. All three are single first-order
sentences. The third holds in $V$ by Collection for the one fixed
formula $S_1$ on a set of input tuples. In a reflecting limit
$V_\theta$ above $\omega$, a lower level contains any given argument
tuple, and a truth table for that level lies below $\theta$. Hence $S_0$ evaluates
the bounded matrices correctly there, and the universal quantifier in
$S_1$ ranges over exactly $V_\theta$. The reflected sentences therefore
yield each required instance. Full Separation holds there because each subset of a member belongs to the level. The hierarchy axioms and the remaining axioms of $\ZRC$, including Choice, follow by closure of a limit level under constructions that increase set rank by at most a fixed finite ordinal. Thus $V_\theta\models U$.
\end{proof}

\begin{example}
Consider $G(\lambda)$ at two limit heights. At $\lambda=\omega+\omega$, the set $\Pow(\omega)$ belongs to $V_\lambda$, whereas every ordinal below $\lambda$ is countable. An injection as in the definition would contradict Cantor's theorem. For a positive example put $\xi_0=\omega$, $\xi_{n+1}=\beth_{\xi_n}$ and $\lambda=\sup_{n<\omega}\xi_n$, where $\beth_0=\aleph_0$, $\beth_{\alpha+1}=2^{\beth_\alpha}$ and limit values are suprema. Continuity gives $\beth_\lambda=\lambda$ and $|V_\xi|<\lambda$ for $\xi<\lambda$. The injections into smaller ordinals belong to $V_\lambda$ even though $\cf(\lambda)=\omega$.
\end{example}

\begin{lemma}\label{collapse}
In $\ZR+\Delta_0\text{-}\Coll$, a well-founded extensional relation $E$ on a set $D$ has a transitive collapse.
\end{lemma}
\begin{proof}
A partial collapse is a function $f$ on a downward closed subset of $D$ satisfying $\mathord{f(t)=\{f(s):sEt\}}$ for each $t$ in its domain. For a proposed graph this condition is bounded because one tests both inclusions by quantifying over the elements of $f(t)$ and over entries of $f$. Any two partial collapses agree on their common domain by $E$-induction, which follows from well-foundedness and full Separation. Prove by the same induction that every $t$ is in the domain of some partial collapse. Collect partial collapses for all predecessors of $t$ by bounded Collection, discard invalid graphs, and unite the rest. The set of values at the predecessors is obtained by Separation from a bound on the range supplied by iterated Union. Extend the union by assigning this set to $t$ if needed. A second collection over $D$ and a union produce a collapse with domain $D$. Its range is transitive. For injectivity, induct on $t$ in the assertion $\forall t'\in D\,(f(t)=f(t')\to t=t')$: equal images match their predecessor images in both directions, the induction hypothesis identifies the matched predecessors, and extensionality gives $t=t'$.
\end{proof}

\begin{proof}[Proof of the lower bound in Theorem~\ref{scale}]
Among transitive set models of $U$ choose $W$ of least external rank.
Lemma~\ref{good} supplies a witness whose rank bounds the search for the minimum.
Suppose that, in $W$, a structure $(D,E)$ satisfies
$\WF(D,E)$ and realizes $N^W$, the sentences eventual along the levels
of $W$. Extensionality is eventual. Apply Lemma~\ref{collapse} \emph{in}
$W$ to obtain there a transitive realization. Its transitivity is absolute.
Thus the use of $\WF$ requires only the subsets of $D$ that belong to
$W$. Among transitive realizations belonging to $W$, choose $M$ of least
external rank. The natural numbers of $W$ are standard, and satisfaction
for a fixed set structure in $W$ is absolute, by induction on formulas.
We show that $M\models U$. Since $M\in W$ implies
$\rank(M)<\rank(W)$, this will contradict the choice of $W$.

\emph{The base axioms.} If $M$ has a largest set $g$ by inclusion, then $g$ is transitive because every $x\in g$ belongs to $M$ and is a subset of $g$. For every $e\in N^W$ the assertion that a largest set, if present, satisfies $e$ is eventual in $W$. Indeed at a successor level this set is the preceding level. It follows that $g$ is a smaller transitive realization. Thus $M$ has no largest set. For each axiom $A$ of $\ZRC$, the sentence ``if there is no largest set, then $A$'' is eventual in $W$. All sufficiently high limit levels there satisfy $A$, and successor levels satisfy the conditional. Hence $M\models\ZRC$.

\emph{The ordinals used for descent.} For $e\in N^W$ let $t_e$ denote the formula computing the least positive threshold on the available levels, as in Lemma~\ref{first}. It stabilizes in $W$, so it has a unique value $t_e^M$ in $M$. These values are cofinal in $\Ord^M$. Otherwise a positive bound $\alpha\in\Ord^M$ would give $V_\alpha^M\in M$ satisfying every $e\in N^W$, again contradicting minimality. Indeed $M$ has a hierarchy through that $\alpha$. For each
$e\in N^W$, the meaning of $t_e^M\leq\alpha$ gives the literal
relativization of $e$ to the set $V_\alpha^M$. Since $M$ is transitive,
$M$ and $W$ agree on satisfaction by $V_\alpha^M$. The level $V_\alpha^M$
belongs to $W$ and has smaller external rank than $M$. The comparison uses the particular set
$V_\alpha^M$ and allows its powersets to differ from those in $W$.

\emph{Reflection into the good levels of $M$.} For each $e\in N^W$, the sentence asserting an available good level above $t_e$ is eventual in $W$. Fix one such level beyond the true threshold, and take a level containing its hierarchy. Consequently good levels are cofinal in $M$. For each bounded $D$, the downward witness implication in the definition of $U$ is also eventual in $W$. A witness in a level is a witness in $W$ by bounded absoluteness, and the hierarchy graph of each available good level agrees with its graph in $W$. Reflection in $W$ supplies the smaller witness. Transferring this sentence gives the required implication in $M$.

\emph{Collection in $M$.} Fix $Q(x,b,\vec p)=\forall z\,D(x,b,z,\vec p)$ with $D$ bounded. Define $J(x,\vec p)$ to say that some available good level containing the arguments satisfies $\exists b\,Q(x,b,\vec p)$. If a level of $W$ satisfies $J$, its local witness satisfies $Q$ in $W$. Any counterexample to $D$ would reflect into the good level. In $M$ we also have $\exists b\,Q\to J$ because a good level containing the parameters and a witness exists and $Q$ is downward absolute. For each $e\in N^W$, the following sentence, including the existence of $t_e$ and its level, is eventual in $W$:
\begin{equation}\label{transfer}
 \exists B\;\forall x,\vec p\in V_{t_e}\,
 \bigl(J(x,\vec p)\to\exists b\in B\,Q(x,b,\vec p)\bigr).
\end{equation}
To see this, work in $W$ with the true threshold. Separate from the finite product of its level all tuples satisfying $J$. On this set every tuple has an ambient witness. More explicitly,
$\operatorname{Dec}(q,x,\vec p)$ checking the fixed tuple code is
ordinary bounded. For these valid codes collect with the prenex formula
\[
 \forall x\,\forall\vec p\,\forall z\,
 [\operatorname{Dec}(q,x,\vec p)\longrightarrow D(x,b,z,\vec p)].
\]
Uniqueness of decoding gives exactly $Q$ for the intended coordinates.
This instance of $\Pi_1$-Collection gives $B$. In every sufficiently
high level of $W$, both $B$ and the hierarchy through the true $t_e$
are present. A positive local $J$ there displays an actual good level
of $W$, so the tuple was included in the domain used for Collection.
Transitivity puts its chosen witness from $B$ in this level, where $Q$
continues to hold by downward absoluteness. This proves eventuality. Now (\ref{transfer}) holds in $M$. For a total instance on $a$, choose $e$ so that $a$ and the parameters belong to $V_{t_e^M}^M$. For each $x\in a$, $M\models J(x,\vec p)$, so (\ref{transfer}) supplies the collecting set in $M$. This completes the descent.
\end{proof}

\begin{corollary}\label{strictimp}
The transitive model $W$ just constructed satisfies $\K+\Comp$ and has no internally well-founded model of $N^W$. In particular, over $\K$, agreement on $N,F$ in an abstract model do not imply either a well-founded realization or a common stage.
\end{corollary}
\begin{proof}
Full Separation in $W$ gives $\Comp$ and gives set induction from Foundation by separating possible counterexamples on a transitive level. For $\Dp$-Collection, include in the witness a hierarchy through a level containing the arguments and proposed value. Check the hierarchy by an ordinary $\Pi_1$ test. Inside the exhibited level all subset quantifiers of the given formula become ordinary bounded quantifiers with bounded inclusion tests. Because levels are closed under subsets of members, the check is equivalent to the original matrix. Encode the value, ordinal and hierarchy in a single fixed tuple. Check
that it has this format by an ordinary bounded test, then quantify
universally over all proposed decodings and the variable of the $\Pi_1$
hierarchy test. The resulting Collection matrix is prenex $\Pi_1$.
Any level containing the collecting set contains the value coordinate of
every valid tuple in that set by transitivity, and is therefore a
collecting bound for the original instance. The result follows from Theorem~\ref{three} and the fact that a common stage supplies an actual realizing level.
\end{proof}

\section{The Separation bound for abstract models}\label{hull}

\begin{theorem}\label{ordinary}
Over $\K$, the least $n$ for which ordinary $\Sigma_n$-Separation suffices for structural soundness is $3$. The least $n$ for correct judgments is also $3$. The upper bound uses one instance on $\omega$. In $\ZFC$ there is a countable transitive model $A$ of $\K$ with Choice, ordinary $\Sigma_2$-Separation, and ordinary $\Pi_1$-Collection on every domain. In $A$ every set is natural, structural soundness fails, and ordinary $\Pi_2$-Collection with arbitrary parameters holds on every internally countable domain.
\end{theorem}

For the upper bound apply Separation on $\omega$ to membership in $N$. The sentence stabilization predicate $\Tail(e,\alpha)$ is ordinary $\Pi_2$ for a specified threshold $\alpha$ (Lemma~\ref{tables}), so the defining predicate is ordinary $\Sigma_3$. Lemma~\ref{truth} and Theorem~\ref{three} give both assertions. The construction below shows why Collection on $\omega$ alone cannot replace this Separation step.

\begin{lemma}\label{singleton}
In $\K$, suppose $\exists!x\,P(x)$, where $P(x)\equiv\exists u\,\forall v\,\theta(x,u,v)$ is parameter-free and $\theta\in\Dp$. Its unique solution is natural.
\end{lemma}
\begin{proof}
Choose $V_\xi$ containing the solution $a$ and some $u$ with $\forall v\,\theta(a,u,v)$. In $V_\xi\times V_\xi$ separate the pairs $(x,w)$ with $x\ne a$. On this entire set, $\exists v\,\neg\theta(x,w,v)$ holds by uniqueness of the first coordinate in the hypothesis. By $\Dp$-Collection there is one set $C$ containing a counterexample for each such pair.

Define a parameter-free formula as follows. In the structure in which it is evaluated, write $E(\eta)$ if $\eta$ is an ordinal, the cumulative hierarchy through $\eta$ exists there, and
\[
  \exists y,w\in V_\eta\;\forall v\;\theta(y,w,v).
\]
Require that $x$ is the first coordinate of such a pair in $V_\eta$ for the least such $\eta$. To verify this definition, work in $\K$ and evaluate the formula in $V_\beta$ for any sufficiently large $\beta$. Choose $\beta$ large enough to contain $C$, $a,u$, and the graph of the hierarchy through $\xi$. A level containing the hierarchy graph already contains each of its restrictions, since they are subsets of that graph. In $V_\beta$ the ordinal $\xi$ has the required property by $\Dp$-absoluteness. Internally available hierarchies through earlier ordinals have the same values as the ambient hierarchy, by uniqueness and the fact that $V_\beta$ contains every subset of each of its members.

To justify taking the least index, form in the surrounding theory $\K$ the satisfaction table of $V_\beta$ (Lemma~\ref{tables}). With this table and its assignment space, bounded Separation on $\xi+1$ gives the set of indices $\eta\leq\xi$ for which $V_\beta\models E[\eta]$. Its least element $\eta$ therefore satisfies the defining minimality clause in $V_\beta$. Every candidate pair at $\eta$ belongs to $V_\xi\times V_\xi$. If its first coordinate differs from $a$, a member of $C$ refutes the universal condition in $V_\beta$, again by $\Dp$-absoluteness. There is a candidate at $\eta$, so its first coordinate must be $a$. The same formula thus defines precisely $a$ in every $V_\beta$ of sufficiently large height.

\end{proof}

\begin{proof}[Proof of Theorem~\ref{ordinary}, lower bound]
Work in G\"odel's constructible universe $L$ \cite[Ch.~13]{Jech}. Until we form the collapse, the ambient hierarchy, power sets and satisfaction relations in this construction are those of $L$. Let $H$ consist of all $a$ for which some parameter-free $P(x)$ of the form in Lemma~\ref{singleton} has $a$ as its unique solution in $L$. This is a countable set in $L$. There is a uniform partial truth definition for the indicated syntactic class. Evaluate each coded subset-bounded matrix in a level containing its arguments, where it is absolute, and then quantify the two leading blocks over $L$. Separation on formula codes and Replacement for the unique outputs now give $H$. We use the structure $(H,{\in}\cap(H\times H))$ without assuming that $H$ is transitive.

\emph{Witness closure.} For $\vec p\in H$, suppose that $L\models\exists u\,\forall v\,\theta(u,v,\vec p)$ with $\theta\in\Dp$. Take the first such $u$ in the constructible well-order $<_L$. We verify that $u$ belongs to $H$. Use an ordinal $\eta$, a set $J=L_\eta$ containing $u$, and its canonical order $R={<_L}\mathbin{\upharpoonright}J$. The graphs of $\eta\mapsto L_\eta$ and of $\eta\mapsto {<_L}\mathbin{\upharpoonright}L_\eta$ have existential definitions with ordinary bounded matrices in $L$ \cite[Lemma~13.14, Theorem~13.18 and the proof of Lemma~13.19]{Jech}. Thus there is a fixed ordinary bounded test $B(\eta,J,R,q)$ with additional certificate $q$ such that $\exists q\,B$ specifies these two sets. For $\eta<\nu$, the canonical order on $L_\nu$ end extends that on $L_\eta$. Hence every global predecessor of $u$ belongs to $J$ and is recognized by $R$.

Apply Collection in $L$ on the set of these predecessors to get $C$ satisfying
\[
 \forall w\in J\;\bigl(w\mathrel R u\ \longrightarrow\
              \exists z\in C\,\neg\theta(w,z,\vec p)\bigr).
\]
To define $u$, existentially specify $\eta,J,R,q,C$, with $u\in J$, $B(\eta,J,R,q)$ and the displayed bounded requirement. Append $\forall v\,\theta(u,v,\vec p)$. For each parameter $p_j$ also specify $p_j$ and the existential witness to its fixed parameter-free defining predicate, retaining the corresponding universal test. Put all the existential variables first and merge the finitely many universal blocks. The matrix is $\Dp$. The resulting parameter-free predicate holds of $u$ and of no other set since it requires the $<_L$-least witness. This proves witness closure. It applies also to an existential formula with a $\Dp$ matrix, since one can add a vacuous universal quantifier.

We next establish which formulas agree between $(H,\in)$ and $L$. First induct on ordinary bounded formulas. Atomic formulas agree, Boolean operations preserve agreement, and for $\exists w\in p\,D(w,\vec p)$ a witness in $L$ can be chosen in $H$ by the closure just proved, using $w\in p\land D$ as matrix. In the other direction use the induction hypothesis for a witness already in $H$. Thus $w\subseteq p$ is absolute on $H$, and extensional distinction is witnessed in $H$. If $a\ne b$ in $H$, an element of their symmetric difference lies in $H$. Repeat the induction for $\Dp$ with the additional case $\exists w\subseteq p\,D(w,\vec p)$, using this time the matrix $w\subseteq p\land D$. This establishes $\Dp$ agreement. A counterexample to $\forall v\,\theta(v,\vec p)$ in $L$ can now be chosen in $H$, and a counterexample in $H$ remains one in $L$. Hence the universal tests agree. Finally, witness closure applied to a true $\exists u\,\forall v\,\theta$ in $L$ and agreement on the universal tests give agreement in both directions for the entire class \eqref{normal}, now allowing parameters in $H$. The restricted relation is well-founded and extensional, so its transitive collapse $A$ exists in $L$.

\emph{Axioms inherited by the collapse.} For specified inputs, witnesses for Empty Set, Pairing, Union, Power Set, Infinity, Choice, both hierarchy axioms and $\Dp$-Separation have subset-bounded checks. For example $y=\Pow(x)$ is expressed by $\forall z\in y\,(z\subseteq x)\land\forall z\subseteq x\,(z\in y)$. Agreement transfers these witnesses to $H$. Extensionality has already been checked and full set induction follows from external well-foundedness. For $\Dp$-Collection, totality in $H$ implies totality in $L$, since otherwise $\exists x\in a\;\forall y\,\neg\theta(x,y,\vec p)$ would transfer a failure back to $H$. The existence of a collecting set in $L$ is existential with a subset-bounded check, so it transfers to $H$. For a predicate $\exists w\,\theta(x,y,w,\vec p)$ with $\theta\in\Dp$, a failure of totality in $L$ would be expressed by $\exists x\,[x\in a\land\forall y,w\,\neg\theta(x,y,w,\vec p)]$ and would transfer to $H$. In $L$ collect pairs $\langle y,w\rangle$ witnessing totality. Existence of a set of such witnesses, one or more for each $x\in a$, is existential over a subset-bounded matrix and therefore transfers to $H$. Two unions of that set bound the first coordinates there.

Separation for $\exists u\,\theta(x,u,\vec p)$, with $\theta\in\Dp$, follows by transferring the following true $\exists\forall\Dp$ assertion. There are $d\subseteq a$ and $c$ such that
\[
 \bigl(\forall x\in d\;\exists u\in c\;\theta(x,u,\vec p)\bigr)
 \ \land\ \forall v\;\forall x\in a\setminus d\;\neg\theta(x,v,\vec p).
\]
The first conjunct gives witnesses for each $x\in d$. The second excludes all witnesses for $x\in a\setminus d$.

\emph{Ordinary Separation and Collection.} We give the translation here because its correctness in the particular hull matters. For an ordinary $\Pi_1$ formula $Q(\vec p)=\forall z\,D(z,\vec p)$, we give an equivalent $\exists\Dp$ formula in $L$. Exhibit a transitive set $X$ containing $\omega$ and each $p_j$, an ordinal $\gamma$, the product $Y=\gamma\times X$, and the hierarchy through $\gamma$. The requirements are
\[
 \vec p\in V_\gamma,\qquad
 \forall f\subseteq Y\;(f\text{ is not an injection }\gamma\to X),
 \qquad \forall z\in V_\gamma\ D(z,\vec p).
\]
Here membership of a tuple in $V_\gamma$ means membership of each coordinate. With the displayed data supplied, product correctness is membership-bounded and the remaining tests are $\Dp$. If $Q$ holds, choose $X$ as above followed by $\gamma$ at least $|X|^+$ and large enough for the parameters. Conversely, if $Q$ fails, choose a level containing $X$ and a counterexample. In $L$ take an elementary substructure of this level of size $|X|$ containing the counterexample and every element of $X$. Since $X$ is transitive, the collapse fixes each $p_j$. Its transitive range has size at most $|X|$, so each member has rank below $|X|^+$ by the transitive-closure argument in Lemma~\ref{good}. The image of the counterexample still violates $D$ by bounded absoluteness and lies in $V_\gamma$, since the no-injection clause implies $|X|^+\leq\gamma$ in $L$. This contradicts the last displayed condition.

For parameters in $H$, both sides of this equivalence agree with $L$ by the two elementarity inductions. Applying the equivalence in $H$ to each value of an additional variable gives
\[
 \Pi_1\ \longrightarrow\ \exists\Dp,\qquad
 \Sigma_2\ \longrightarrow\ \exists\Dp,\qquad
 \Pi_2\ \longrightarrow\ \forall\Dp.
\]
Each arrow means that every formula of the class on the left has an equivalent formula on the right, with the same free variables, in $H$. One merges the new existential block with the leading existential block of a $\Sigma_2$ formula, and negates this translation for $\Pi_2$. Collection for $\exists\Dp$ and Separation for $\exists\Dp$, proved above, give ordinary $\Pi_1$-Collection and $\Sigma_2$-Separation, respectively.

It remains to prove Collection on internally countable domains. Let
$R(n,y,\vec p)\equiv\forall v\,\theta(n,y,v,\vec p)$ with $\theta\in\Dp$, and suppose that $H$ regards $R$ as total on $\omega$. The set $\omega$ is uniquely defined by the bounded condition of being the least nonzero limit ordinal. Each finite ordinal also has a parameter-free bounded definition. Thus $\omega\in H$ and $\omega^L\subseteq H$. For every $n\in\omega^L$ we consequently have a $y\in H$ for which the universal formula holds in $H$ and, by agreement, in $L$.

Use Collection and Choice in $L$ to select a function on $\omega$ whose values witness $R$ in $L$. Only the existence of this function will be transferred. With function evaluation expressed by bounded quantification over graph entries and their coordinates, its assertion of existence is
\[
 \exists f\;\bigl[f\text{ is a function with domain }\omega\ \land\
        \forall v\;\forall\langle n,y\rangle\in f\;
                        \theta(n,y,v,\vec p)\bigr].
\]
This has form~\eqref{normal}. Hence $H$ has a function witnessing the same assertion internally. For a nonempty $a$ which $H$ can inject into $\omega$, use an internal injection $i:a\to\omega$ and an $x_0\in a$. Bounded Separation on $\omega\times a$ gives the graph of the internal surjection $h:\omega\to a$ defined by $h(i(x))=x$ and $h(n)=x_0$ for $n$ outside the range of $i$. Apply the result on $\omega$ to $R(h(n),y,\vec p)$, using bounded quantification over the entries of $h$. The range of the resulting function collects witnesses for $a$. The empty domain admits the empty collecting set. The translation for ordinary $\Pi_2$ formulas gives the asserted scheme with arbitrary parameters.

\emph{Failure of a separator.} For $a\in H$ let $P$ define $a$ uniquely in $L$. For every $b\in H$, pointwise agreement gives $H\models P[b]$ exactly when $L\models P[b]$, hence exactly when $b=a$. This proves uniqueness in $H$ without an elementarity assertion for the sentence $\exists!x\,P(x)$. Thus by Lemma~\ref{singleton} each element of $A$ is natural in $A$. In the language of $A$ consider the two fixed parameter-free formulas
\begin{align*}
 P_-(n)&\equiv\exists r\,(r\subseteq\omega\land\operatorname{Out}(n,r)\land n\notin r),\\
 P_+(n)&\equiv\exists r\,(r\subseteq\omega\land\operatorname{Out}(n,r)\land n\in r).
\end{align*}
By Lemma~\ref{tables}, the output test has an existential threshold followed by a universal block and a $\Dp$ matrix. Both formulas therefore have form \eqref{normal}. If both held, a level above both thresholds would give the same unique output and contradictory membership answers. If $s\subseteq\omega$ separated the two classes, choose $n$ such that $\operatorname{Out}(n,s)$ in $A$, using naturality of every element there. If $n\notin s$, $P_-(n)$ forces $n\in s$. If $n\in s$, $P_+(n)$ forces $n\notin s$. Thus a single instance of $\Sep$ fails, and Theorem~\ref{three} excludes an internal set model of $N^A$. Here naturality is evaluated in the internal levels $V_\beta^A$ of the transitive collapse. Its power sets are the power sets computed in $A$. In the ambient universe $A$ is still countable and transitive since the enumeration in $L$ is still an enumeration, and satisfaction for this fixed set structure is absolute.
\end{proof}

\begin{corollary}\label{domain}
Let $A$ be the model in Theorem~\ref{ordinary}. For every $a\in A$, all instances of ordinary $\Pi_2$-Collection on $a$, with arbitrary parameters in $A$, hold in $A$ if and only if $A$ contains an injection $a\to\omega$. One fixed ordinary $\Pi_2$ relation, with fixed syntax parameters, suffices to characterize these domains.
\end{corollary}
\begin{proof}
For a formula $R(x,t,\vec p)$ abbreviate its Collection instance on $a$ by
\[
 \mathsf C_R(a,\vec p)\ \equiv\
   (\forall x\in a\;\exists t\;R(x,t,\vec p))
   \ \longrightarrow\
   \exists c\;\forall x\in a\;\exists t\in c\;R(x,t,\vec p).
\]
Fix the arithmetic syntax data $\vec d$ of Lemma~\ref{tables} in $A$. Define $Q(x,t,\vec d)$ to assert that $t$ is a Kuratowski pair and that
\[
  \forall e,\alpha\,
  [t=\langle e,\alpha\rangle\ \longrightarrow\
       \operatorname{StabVal}(e,\alpha,x)] .
\]
Here $\operatorname{StabVal}$ includes validity of the one-variable code and positivity of the ordinal threshold. The condition that $t$ is a pair is bounded: its coordinates can be sought among the members of its members. By Lemma~\ref{tables}, value stabilization with a specified threshold is ordinary $\Pi_2$. The new universal quantifiers join its initial universal block. This gives one ordinary $\Pi_2$ formula for $Q$, uniformly in the domain $a$. Every $x\in A$ is natural in $A$, so $Q$ is total there.

It suffices to show
\[
 A\models\mathsf C_Q(a,\vec d)\quad\Longrightarrow\quad
 A\models\exists g\,(g:a\hookrightarrow\omega).
\]
Work inside $A$. Let $c$ collect witnesses for $Q$ on $a$. By hierarchy containment choose $\beta>0$ with $a\cup\bigcup\bigcup c\subseteq V_\beta^A$. Every threshold $\alpha$ of a witnessing pair in $c$ is then an ordinal less than $\beta$. Put $D=V_\beta^A$ and form its satisfaction table and assignment space by Lemma~\ref{tables}. With these fixed sets, the relation
\[
 U(e,x)\ \equiv\ e\text{ is a valid one-variable code}\ \land\ x\in D
   \ \land\ \forall z\in D\,[\Sat_D(e,z)\leftrightarrow z=x]
\]
is bounded, because $\Sat_D(e,z)$ asserts that the table marks as true some adequate assignment giving $z$ to the designated free variable. This quantifier is bounded by the supplied assignment space. All such assignments give the same truth value since the formula has only that one free variable. Each $x\in a$ has such a code by stabilization. Bounded Separation on $a\times\omega$ forms the graph
\[
 g=\{\langle x,e\rangle\in a\times\omega:
               U(e,x)\ \land\ \forall j\in e\,\neg U(j,x)\}.
\]
It is total by leastness in $\omega$. If $g(x)=g(x')=e$, uniqueness of the solution of $e$ in the single structure $D$ gives $x=x'$. This constructs the required injection in $A$. Conversely, Theorem~\ref{ordinary} gives every instance $\mathsf C_R(a,\vec p)$ on an internally countable $a$, for each ordinary $\Pi_2$ formula $R$ and all $\vec p\in A$, including the chosen instance for $Q$. This proves both assertions.
\end{proof}

\begin{example}
In $A$, Collection holds on $\omega$ and on $\omega\times\omega$ for every ordinary $\Pi_2$ formula with parameters. Take instead $a=\Pow^A(\omega)$. Cantor's diagonal argument in $A$ excludes an injection of this set into $\omega$. The proof of Corollary~\ref{domain} identifies a particular total relation whose witnesses have no collecting set on $a$: it asks for a definition and a threshold for each real. Externally $A$ itself is countable, so the word ``internally'' in the corollary is essential.
\end{example}

\paragraph{Comparison with earlier results.}
Chong's $\Sigma_n$-cofinality of a Jensen hierarchy set $J_\alpha$ measures the least ordinal domain of a definable map with cofinal range~\cite{Chong}. McKenzie proves that, for $n\geq1$, the minimum model of $\mathsf Z+\Pi_n$-Collection (Extensionality, Empty Set, Pairing, Union, Power Set, Infinity, Foundation, full Separation, and ordinary $\Pi_n$-Collection) fails an instance of $\Pi_{n+1}$-Collection~\cite[Corollary~3.3]{McEnd}. That conclusion gives no classification of the domains on which every instance holds. Pointwise definability by itself is compatible even with full Collection~\cite{HLR}. The property used here is more specific: each $x\in A$ has a single formula defining it at all sufficiently large internal heights. Collecting its thresholds on $a$ gives one set structure in which every member of $a$ has an individual definition.

\paragraph{Why the other axioms of $A$ matter.}
A simpler example distinguishes the domain characterization by itself from its conjunction with global $\Pi_1$-Collection. In the ambient $\ZFC$ let $\delta=\omega_1\cdot2$. In $V_\delta$ every formula admits Collection on each internally countable domain. Indeed, a countable family of witnesses has ranks bounded below $\delta$ because $\cf(\delta)=\omega_1$. Countability is absolute here: any ambient injection of a member of $V_\delta$ into $\omega$ belongs to $V_\delta$ by the finite bound on the ranks of ordered pairs. For an uncountable $a\in V_\delta$, choose an injection $j:\omega_1\to a$ and the lexicographic well-order $W$ on $2\times\omega_1$, with the first coordinate compared first. Both graphs belong to $V_\delta$. For $x=j(i)$ require a witness consisting of an ordinal and an isomorphism onto it from the predecessors of $(1,i)$ in $W$. For $x$ outside the range of $j$, require the empty set. With $\omega_1$, the ordered domain, $W$, and $j$ as parameters, all verifications are membership-bounded. Each required isomorphism belongs to $V_\delta$ individually, since its graph has rank at most a fixed finite amount above the ranks of its two domains. Its unique target ordinal is $\omega_1+i$. These ordinals are unbounded in $\delta$, so no member of $V_\delta$ collects the witnesses on $a$. In this example even ordinary $\Delta_0$-Collection fails on uncountable domains. The model $A$ of Theorem~\ref{ordinary} retains ordinary $\Pi_1$-Collection on every domain.

\section{Consistency strength and the ambient universe}\label{strength}

For a recursively axiomatized theory $T$ in classical first-order logic, let $\Con(T)$ denote the arithmetic assertion that no integer codes a $T$-proof of $\bot$. A proof code includes certificates for the enumeration of any axioms it uses. For precision about the base of comparison, use classical first-order primitive recursive arithmetic ($\mathsf{PRA}$) with equality. Its language has zero, successor, and symbols for primitive recursive functions with specified constructions. Its nonlogical axioms are $Sx\ne0$, $Sx=Sy\to x=y$, the defining equations of the basic zero and projection functions, composition and primitive recursion, and induction for every quantifier-free $B$ with parameters. In particular the recursion and induction schemes are
\begin{align*}
 f(0,\vec x)&=g(\vec x), & f(Sn,\vec x)&=h(n,f(n,\vec x),\vec x),\\
 B(0,\vec x)\land\forall n\,(B(n,\vec x)\to B(Sn,\vec x))
 &\ \longrightarrow\ \forall n\,B(n,\vec x).&&
\end{align*}
The other equations are $Z(\vec x)=0$, $P_i^k(x_1,\ldots,x_k)=x_i$ and $f(\vec x)=h(g_1(\vec x),\ldots,g_m(\vec x))$ for the corresponding constructions. All free variables in the axioms are universally closed. Write
\[
 S<_{\rm con}T\quad\Longleftrightarrow\quad
 \begin{cases}
 \mathsf{PRA}\vdash\Con(T)\to\Con(S),\\
 \mathsf{PRA}\nvdash\Con(S)\to\Con(T).
 \end{cases}
\]

\begin{theorem}\label{strict}
Let $S$ have any of the following axiom lists, with Choice optionally adjoined in each case.
\begin{gather*}
 \K^-+\mathsf E,\quad \K+\Sep,\quad \K+\Comp,\quad \K+\Bound,\quad \ZR,\\
 \ZRC+\Pi_2\text{-}\Coll,\quad \ZRC+\Pi_3\text{-}\Coll,\quad \K+\Sigma_3\text{-Separation},\\
 \ZR+\text{the least-threshold Replacement instance of Proposition~\ref{single}}.
\end{gather*}
Then $\ZFC$ proves that $S$ has a transitive set model and proves $\Con(S)$. If $\ZFC$ is consistent, then $S<_{\rm con}\ZFC$ and $S\nvdash\Con(\ZFC)$.
\end{theorem}
\begin{proof}
Inside $\ZFC$ one level suffices for all the lists. By finite reflection, choose a reflecting limit level $V_\theta$ above $\omega$ for these finitely many uniform assertions.
\begin{enumerate}
\item Collection holds for all coded ordinary $\Pi_2$ and $\Pi_3$ matrices and all coded $\Dp$ matrices, with parameters.
\item For every lightface predicate \eqref{normal} there exist its set of true integer instances and one ordinal bounding witnesses for all these instances.
\end{enumerate}
A single first-order formula $\operatorname{Tr}_0(e,\vec a)$ evaluates the coded ordinary bounded or subset-bounded matrix by using the satisfaction table of a level containing its arguments. The subset-bounded syntax can be expanded into membership syntax for the evaluation. The result is independent of the chosen level by subset-bounded absoluteness. To interpret a prenex code, evaluate its matrix by $\operatorname{Tr}_0$ and leave the finitely many indicated alternating blocks as set quantifiers (assignments to a block are coded by finite tuples). This construction only supplies a uniform truth predicate for the indicated fixed classes of formulas. The resulting two uniform assertions hold in $\ZFC$. For (1), apply Collection to the appropriate partial predicate, including its code as a parameter. For (2), separate the positive instances, collect their witnesses on this set, and use containment in the hierarchy to bound the witnesses.

Reflect these two assertions together to a limit $\theta>\omega$. Within $V_\theta$ every finite tuple of parameters lies in a common earlier level and all tables for that level are available. For every matrix code and assignment from $V_\theta$, the internally computed $\operatorname{Tr}_0$ therefore agrees with that matrix's value in the structure $V_\theta$. This follows by induction on its code, using closure under subsets of members in the subset-quantifier clause. A tuple of values in $V_\theta$ for a finite block has its assignment code in $V_\theta$. Reading the leading blocks now shows that the reflected uniform assertions give the required internal instances, including every axiom code in the arithmetic of the ambient theory.

For full Separation in $V_\theta$, separate a subset of a given $a\in V_\theta$ in the ambient theory using the satisfaction table for the set $V_\theta$. The resulting subset belongs to $V_\theta$. For a coded induction instance that failed there, the same table would give a nonempty set of counterexamples in $V_\theta$ in the ambient theory, and Foundation would give a membership-minimal one. The hierarchy graphs, power sets, choice functions and the remaining base witnesses belong to the level by its closure under constructions that increase set rank by at most a fixed finite ordinal. The reflected assertions supply the restricted schemes. Comprehension gives a separator by taking the set for the first predicate. Full Separation gives $\mathsf E$ by taking $N^{V_\theta}$. Full Separation together with $\Pi_2$-Collection gives the specified functional Replacement instance by separating its range from a collecting set. Thus one proof in $\ZFC$ verifies in this structure every axiom code of each theory on the list. Formal soundness gives $\Con(S)$.

There is also a primitive recursive translation of $S$-proofs into $\ZFC$-proofs. For $\Comp$ and $\Sep$ substitute the given predicate into the Separation scheme, and for $\Bound$ collect witnesses on the separated domain and bound their ranks. The usual derivation of Collection from Replacement uses for each input the least ordinal $\xi$ for which $V_\xi$ contains a witness for that input. For set induction apply Foundation to the separated set of counterexamples in a transitive set containing an alleged counterexample. The two hierarchy axioms and $\mathsf E$ have fixed proofs. These substitutions into fixed proof patterns are verifiable in $\mathsf{PRA}$ and give $\Con(\ZFC)\to\Con(S)$. If $\mathsf{PRA}$ proved the reverse, then $\ZFC$, which proves $\Con(S)$, would prove $\Con(\ZFC)$. Here $\ZFC$ is recursively axiomatized, interprets arithmetic on $\omega$ and uses the ordinary proof predicate just described. Under the assumed consistency this contradicts G\"odel's second incompleteness theorem~\cite[Section~3.7]{Enderton}. A proof of $\Con(\ZFC)$ by $S$ would likewise translate into one by $\ZFC$.
\end{proof}

\begin{example}
If $\ZFC$ is consistent, adding the single axiom $\neg\Con(\ZFC)$ to its listed axioms gives a consistent theory by the same incompleteness theorem. It still proves the internal constructions above. Its models have nonstandard integers, including integers they regard as codes for a contradiction proof. This example locates precisely the arithmetic relative to which an internal construction is asserted. Even when the ambient set model is transitive and its integers are standard, its powersets may differ from those of a larger universe, so agreement with a separately specified hierarchy requires a hypothesis relating the two.
\end{example}

Finally let $\mathrm{Mod}(\ZFC)$ assert the existence of a set structure satisfying every axiom of $\ZFC$. Formal soundness gives $\mathrm{Mod}(\ZFC)\to\Con(\ZFC)$ already in the weak bases used for this comparison. Thus, assuming consistency of $\ZFC$, none of the theories $S$ in Theorem~\ref{strict} proves that the sought universe of mathematics is itself a model of full $\ZFC$.

\section{From the common stage to a suitable level}\label{from-common}

We work first in ambient $\ZFC$. Theorem~\ref{scale} gives the axioms needed in the surrounding universe to obtain $s$. We now ask which of those axioms hold inside $V_s$ and which can be secured by moving to a higher level.

\subsection{An explicit construction that fails at the common height}

Each eventual sentence has a least threshold. Can $V_s$ collect those ordinals into a set?

\begin{proposition}\label{practical-limit}
In ambient $\ZFC$, $\cf(s)=\omega$. Inside $V_s$ a particular ordinary $\Pi_2$-Collection instance fails on the parameter set $N\subseteq\omega$. The corresponding functional least-threshold Replacement instance also fails there.
\end{proposition}
\begin{proof}
For each $e\in N$ the true least positive threshold $\tau_e$ is natural, by the threshold construction in Section~\ref{common}. Thus $\tau_e\in V_s$, so $\tau_e<s$. By the definition of a common height,
\[
                         s=\sup_{e\in N}\tau_e .
\]
This is a countable supremum with no maximum. Hence $s$ is a limit of cofinality $\omega$. In particular every nonempty level of smaller height and its truth table are available in $V_s$, and $N\in V_s$ since $\omega\in V_s$ and $N\subseteq\omega$.

Let $L(e,\alpha)$ be the ordinary $\Pi_2$ least-threshold relation of Proposition~\ref{single}, interpreted in $V_s$. For $e\in N$ the sentence with code $e$ holds in every $V_\beta$ for $\tau_e\le\beta<s$. For each positive $\zeta<\tau_e$ there is already a failure at some $\beta$ in $[\zeta,\tau_e)$; otherwise $\zeta$ would be a true threshold. Thus
\[
             V_s\models L(e,\alpha)\quad\Longleftrightarrow\quad
             \alpha=\tau_e
             \qquad(e\in N,\ \alpha\in V_s).
\]
Here $N$ is the actual real used as a parameter. This reasoning requires no assumption about the truth value of $\mathsf N(\bar e)$ in $V_s$ for codes $e\notin N$. Inside $V_s$ the relation is total and functional on that parameter set. Any proposed collecting set $B\in V_s$ contains only ordinals smaller than $\rank(B)<s$, whereas the $\tau_e$ are cofinal in $s$. In particular,
\[
 V_s\models
  (\forall e\in N\,\exists!\alpha\,L(e,\alpha))
  \ \land\ \neg\exists B\,\forall e\in N\,\exists\alpha\in B\,L(e,\alpha).
\]
This gives the failures of both schemes on the stated domain.
\end{proof}

\begin{corollary}[The level at the least common stage as a surrounding universe]
The structure $V_s$ agrees on $N,F$ and computes the actual output of each natural definition. In $V_s$ itself, demand \textup{(iii)} fails.
\end{corollary}
\begin{proof}
For each $e\in N$, the proof of Proposition~\ref{practical-limit} shows that the fixed formula $t_e$ also computes $\tau_e$ in $V_s$: all lower levels are available there and the same refutations exclude smaller thresholds. This gives $e\in N^{V_s}$. Now fix a valid sentence code $d\notin N$. For each $e\in N$ the sentence asserting that some available level above the value of $t_e$ refutes $d$ is eventual. Indeed, fix one such level above the true $\tau_e$ and take a level containing its hierarchy graph and high enough that $t_e$ has its eventual value. Since $V_s\models N$, it satisfies this assertion for every $e\in N$. As the $\tau_e$ are cofinal in $s$, this proves $d\notin N^{V_s}$.

For a valid definition code outside $F$ the same argument gives, above each $\tau_e$, a failure of uniqueness or two levels with different unique values. For a code in $F$, the first and third sentences in Lemma~\ref{propagate} hold in $V_s$. They identify its current value with its internal eventual value, and the definition of a common stage identifies its current value with the ambient output. Thus $N^{V_s}=N$ and $F^{V_s}=F$ on their respective valid codes. Being a limit level above $\omega$, $V_s$ satisfies $\K^-$. Apply Corollary~\ref{exactstage} inside it. The real $N^{V_s}$ exists there, but the least-threshold Replacement instance on that very real fails by Proposition~\ref{practical-limit}. This proves the last assertion.
\end{proof}

There is also a direct size obstruction to the Grothendieck closure condition in the introduction. Choose, in the surrounding universe, ordinals $\xi_n<s$ cofinal in $s$. Every $\xi_n$ and the indexing set $\omega$ belong to $V_s$, while $\bigcup_{n\in\omega}\xi_n=s\notin V_s$. The sequence as a whole lies outside $V_s$. Proposition~\ref{practical-limit} strengthens this observation by giving a definable internal relation whose witnesses cannot be collected. Likewise, Section~\ref{sup-first} supplies an internal $\Pi_2$ failure already at $V_u$. Neither $s$ nor $V_s$ is itself natural. Otherwise Corollary~\ref{exactstage} would give $s\in V_s$ or $V_s\in V_s$, respectively.

\subsection{The least suitable height above the common stage}\label{suitable-heights}

Every $V_t$ with $t\ge s$ realizes the eventual sentences and gives every natural definition its actual value. This follows from the definition of a common stage. The collecting set missing from $V_s$ in Proposition~\ref{practical-limit} belongs to the next level. In the surrounding universe form
\[
                       B=\{\tau_e:e\in N\}.
\]
Its members are ordinals below $s$, cofinal in $s$. Thus $\rank(B)=\sup_{e\in N}(\tau_e+1)=s$, and $B\in V_{s+1}\setminus V_s$. For every limit $t>s$ and every $e\in N$, all levels below $t$ and their individual truth tables are available in $V_t$. The threshold $\tau_e$ satisfies the defining universal condition there, and every smaller positive candidate has a refutation below $\tau_e$. Hence, for $\alpha\in V_t$,
\[
           V_t\models L(e,\alpha)\quad\longleftrightarrow\quad
           \alpha=\tau_e\qquad(e\in N).
\]
In particular $B\in V_t$ is the exact range of this internal relation on the given set $N$. To use $V_t$ as a foundation we would also like it to recognize which codes belong to $N$ and $F$ and to collect witnesses for other relations.

\begin{definition}[Suitable height]\label{suitable-def}
Write $T_n=\ZRC+\Pi_n\text{-}\Coll$. The theory required of $V_t$ at a suitable height $t$ is $T_2$. Its axioms are Extensionality, Empty Set, Pairing, Union, Power Set, Infinity, Foundation, full Separation, Choice, existence of hierarchy graphs, containment in the hierarchy, and ordinary $\Pi_2$-Collection. These are precisely (1)--(7), full (9), (12)--(14), and (10) for every ordinary $\Pi_2$ formula in Section~\ref{sec:axioms}. The last scheme allows arbitrary parameters $\vec p$ and all sets $a$ as domains. Its universally closed instances are
\[
 (\forall x\in a\,\exists y\,Q(x,y,\vec p))
 \ \longrightarrow\
 \exists b\,\forall x\in a\,\exists y\in b\,Q(x,y,\vec p)
 \qquad(Q\in\Pi_2).
\]
Call $V_t$ a \emph{suitable level}, and $t$ a \emph{suitable height}, if $t$ is a limit ordinal greater than $s$ and satisfies the following three requirements.
\begin{align*}
 &V_t\models T_2,\\
 &\forall e\in\omega\quad \bigl[(V_t\models\mathsf N[e])\longleftrightarrow e\in N\bigr],\\
 &\forall e\in\omega\quad \bigl[(V_t\models\mathsf F[e])\longleftrightarrow e\in F\bigr].
\end{align*}
On the right $N,F$ are computed in the surrounding universe. On the left $V_t$ applies the same first-order tests to its own hierarchy. The formulas include the syntactic conditions for valid sentence and one-variable formula codes, respectively. Write $\operatorname{Suit}(t)$ for this property.
\end{definition}

\begin{theorem}[Unboundedness and the least suitable height]\label{least-suitable}
In $\ZFC$,
\[
 \forall\rho\in\Ord\ \exists t\in\Ord\,
       \bigl(t>\max\{\rho,s\}\ \land\ \operatorname{Suit}(t)\bigr).
\]
Consequently the ordinal
\[
                  t_{\min}=\min\{t\in\Ord:\operatorname{Suit}(t)\}
\]
exists. Every suitable $V_t$, in particular $V_{t_{\min}}$, contains $V_s$ as a set and computes $s$ as its own least common stage.
\end{theorem}
\begin{proof}
Fix $\rho$. To reflect the entire Collection scheme using a finite list of formulas, let $U_2(d,x,y,p)$ be the partial truth predicate for an ordinary prenex $\Pi_2$ formula with code $d$ and parameter tuple coded by $p$. As in Theorem~\ref{strict}, for a coded formula $\forall\vec u\,\exists\vec v\,D$ put the two unbounded blocks in front of the evaluation of the bounded matrix $D$. The blocks quantify over finite assignments of the indicated lengths. Evaluate $D$ by a satisfaction table for a level containing its arguments. Write $G(d,p)$ for the syntax and arity check. The single first-order sentence
\[
 \forall d\in\omega\,\forall p\,\forall a\;
 \left[
 \begin{aligned}
   &\bigl(G(d,p)\land \forall x\in a\,\exists y\,U_2(d,x,y,p)\bigr)\\
   \longrightarrow\;&\exists b\,\forall x\in a\,\exists y\in b\,U_2(d,x,y,p)
 \end{aligned}
 \right]
\]
holds in $V$ by Collection for the one formula $U_2$ with parameters $d,p$.

Apply finite L\'evy reflection to this sentence and the two formulas $\mathsf N(e),\mathsf F(e)$, at a limit height $t>\max\{\rho,s\}$~\cite[Theorem~12.14]{Jech}. Every finite tuple from $V_t$ belongs to an earlier level, and the truth table for that level is again in $V_t$. Bounded absoluteness gives the correct matrix values. Each unbounded block in $U_2^{V_t}$ ranges over all assignments in $V_t$ of the indicated finite length. Thus the reflected sentence gives every ordinary $\Pi_2$-Collection instance inside $V_t$. For full Separation, apply ambient Separation to a member of $V_t$ using the satisfaction relation for the set $V_t$. The resulting subset belongs to $V_t$. The other axioms of $\ZRC$ hold at every such limit. In particular a choice function for a family there has rank at most that of the family plus a fixed finite ordinal, and the hierarchy graph through each $\xi<t$ still belongs to $V_t$. Reflecting the two formulas with $e$ free gives agreement for every $e\in\omega$. This proves unboundedness.

Take one suitable ordinal $t_0$. Suitability is a first-order property in the ambient universe. Satisfaction by the set $V_t$ is definable, the axioms of $T_2$ are effectively specified, and the two code tests are fixed formulas. Separate the suitable ordinals from $t_0+1$ and take the least member of this nonempty set. This specifies $t_{\min}$ without parameters, since $s,N,F$ themselves have parameter-free specifications in $V$. Its height exceeds $s$, so $t_{\min}$ cannot itself be an eventual output, since every natural ordinal belongs to $V_s$.

Finally fix any suitable $t$. Both $s$ and $V_s$ belong to $V_t$. Its lower levels are the actual $V_\beta$ for $\beta<t$. For each $e\in F$, its actual output $a$ belongs to $V_s$ and is the unique value at every $V_\beta$ with $s\le\beta<t$. Hence $V_t$ recognizes $a$ as the eventual output using $s$ as a threshold. Suitability gives it exactly the ambient codes in $N$ and $F$. Thus $s$ satisfies the definition of a common stage in $V_t$. If $0<b<s$, choose $e\in N$ with $b<\tau_e$. Some $V_\beta$ with $b\le\beta<\tau_e$ refutes $e$, and the corresponding counterexample belongs to $V_t$. No such $b$ can be an internal common stage.
\end{proof}

\begin{example}[An arbitrarily high limit of the form \(\lambda+\omega\)]\label{omega-limit-example}
Let $\lambda>s$ be any ordinal and put $t=\lambda+\omega$. The parameter $\lambda$ and every ordinal $\lambda+n$ for $n\in\omega$ belong to $V_t$. Let $Q(n,f,\lambda)$ say that $f$ is a function with domain $n+1$ and
\[
              f(0)=\lambda,\qquad
              \forall i\in n\quad f(i+1)=f(i)\cup\{f(i)\}.
\]
This is a membership-bounded test on a proposed graph. Check its ordered pairs in $f$, its indices in $n$ or at $n$, and the successor equation by the two inclusions between the indicated sets. The coordinates of a Kuratowski pair are found by bounded membership in the pair. For each $n$ the unique finite graph belongs to $V_t$ because its finitely many pairs have ranks below $\lambda+\omega$. Its last value is $\lambda+n$. Therefore
\[
 V_t\models
   (\forall n\in\omega\,\exists! f\,Q(n,f,\lambda))
   \ \land\
   \neg\exists C\,\forall n\in\omega\,\exists f\in C\,Q(n,f,\lambda).
\]
Indeed, if $C\in V_t$ contained those graphs, then $\lambda+n<\rank(C)$ for every $n$. Their supremum is $t$, whereas $\rank(C)<t$. Thus even $\Delta_0$-Collection fails. Replacement also fails for the definable function $n\mapsto\lambda+n$, whose range would have rank $t$.

The same level distinguishes realizing eventual sentences from recognizing them. Let $\sigma$ say that there is a largest ordinal. Every $\beta$ with $\lambda+1\le\beta<t$ is a successor, so $V_\beta\models\sigma$. All these levels are available in $V_t$, which therefore judges $\sigma$ eventual. In the ambient hierarchy arbitrarily high limit levels refute $\sigma$. Hence
\[
           V_t\models N,\qquad
           \cl{\sigma}\in N^{V_t}\setminus N.
\]
The first assertion follows from $t\ge s$ and concerns the sentences true \emph{at} $V_t$. The second concerns what $V_t$ calls eventually true \emph{along its earlier levels}. Increasing $\lambda$ gives arbitrarily high examples of both failures.
\end{example}

\section{The axiom strength of suitable levels}\label{suit-strength}
Theorem~\ref{least-suitable} used finite reflection in $\ZFC$. We now vary the axioms of the surrounding theory, keeping the requirements on a suitable level fixed. In the notation of Definition~\ref{suitable-def}, put
\[
  \one\ \equiv\ \exists t\in\Ord\ \su(t),\qquad
  \unb\ \equiv\ \forall\rho\in\Ord\ \exists t\in\Ord\,(\rho<t\land\su(t)).
\]
Both assertions use the surrounding universe's $N,F,s$. When they are considered over a base weaker than $T_2$, include the existence of the common stage in their formulation. In $T_2$ full Separation already gives $N$ and $F$. The ordinary $\Pi_2$ presentation of $\Tail(e,\alpha)$ in Lemma~\ref{tables} and Collection on $N$ give a single threshold for all its sentences. Lemma~\ref{propagate} shows that all natural definitions give their actual values at every height greater than or equal to that threshold, and minimization below a witness gives $s$ (Proposition~\ref{single}). Similarly, once $\one$ holds, full Separation on $t_0+1$ for any suitable $t_0$ gives $t_{\min}$. We therefore have to determine which surrounding theories prove the existence of one suitable level.

For ordinary Replacement write $R_n$ for $\ZRC$ with scheme (11) of Section~\ref{sec:axioms} for every ordinary $\Pi_n$ formula. Thus $T_n$ and $R_n$ have the axioms (1)--(7), full (9), and (12)--(14), together respectively with the restricted scheme (10) or (11), with arbitrary parameters. Smaller indices are included by adding vacuous unbounded quantifiers. An instance on $\omega$ takes $a=\omega$ as its domain and permits a parameter such as the starting height.

\begin{theorem}[Sharp bounds for ordinary Collection and Replacement]\label{suit-sharp}
In the notation just introduced,
\[
 \begin{array}{c@{\qquad}c}
 T_3\vdash\unb, & T_2\nvdash\one,\\
 R_3\vdash\unb, & R_2\nvdash\one .
 \end{array}
\]
The two nonprovability assertions hold in the ambient $\ZFC$. Since $\unb$ implies $\one$, the least sufficient index for either assertion is $n=3$ in each hierarchy. Over $T_2$, one parameterized $\Pi_3$-Collection instance on $\omega$ suffices for $\unb$, as does one parameterized $\Pi_3$-Replacement instance on $\omega$.
\end{theorem}
The upper bounds are proved in Sections~\ref{suit-coll} and~\ref{suit-repl}. The lower bounds and the comparison of the two existence assertions follow in Section~\ref{suit-one-many}.

\subsection{The Collection upper bound}\label{suit-coll}
We specialize McKenzie's construction by finite approximations to obtain, above any prescribed height, a level correct for ordinary prenex $\Sigma_3$ formulas with parameters in it~\cite[Definition~4.1, Lemma~4.5(ii) and proof of Theorem~4.6]{Mc}. We keep track of the single Collection instance needed beyond $T_2$.

\begin{proof}[Proof of the Collection upper bound in Theorem~\ref{suit-sharp}]
\emph{Bounding the witnesses from one level.}
Use one $\Pi_2$ test $Q(p,w)$, where $p$ codes a formula and a finite tuple of parameters and $w$ codes the leading witness tuple. The tests $\exists w\,Q(p,w)$ cover all prenex $\Sigma_3$ instances, with vacuous quantifiers for smaller indices. Uniform truth for an ordinary bounded matrix has both existential and universal definitions over this base. Supply a transitive set containing the arguments, together with the syntax, assignments and boundedly verified truth table for that set. The bounded verification of assignments and the truth table is given in Lemma~\ref{tables}. Bounded absoluteness gives an existential test for a positive answer. An existential test for a negative answer gives the dual presentation. In the prefix $\forall u\,\exists v\,D$ use the existential presentation of matrix truth, merging its certificate into the last block. Each unbounded block ranges over tuple codes of the length read from the formula: a universal block uses an implication whose antecedent specifies the length, and an existential block conjoins the length condition with its matrix. The conditions on formula and tuple codes use fixed arithmetic data, which may be included in the initial parameter. This gives one prenex formula $Q(p,w)=\forall u\,\exists v\,D(p,w,u,v)$ with ordinary bounded $D$, false on invalid inputs.

For sets $X,Y$ put
\[
 J(X,Y)\quad\longleftrightarrow\quad
 \forall p\in X\,\forall w\,\bigl(Q(p,w)\to\exists y\in Y\,Q(p,y)\bigr).
\]
Here is a direct complexity check. Failure is witnessed by $p\in X,w$, and a function $g$ on $Y$ with
\[
 Q(p,w)\quad\land\quad
       \forall y\in Y\,\forall v\,\neg D(p,y,g(y),v).
\]
Indeed, if every $y\in Y$ fails $Q$, $\Pi_1$-Collection supplies a set $C$ containing a refuting $u$ for every $y\in Y$. Separate the family of nonempty witness fibers from $\Pow(C)$, use Choice on that family, and separate the resulting graph $g$ from $Y\times C$. This constructs the selection in $T_2$. Conversely such a function refutes every candidate in $Y$. Express the condition for $g(y)$ by universally quantifying $u$ with antecedent $\langle y,u\rangle\in g$. After the existential data have been supplied, the remaining test is $\Pi_2$. Thus $J$ is $\Pi_3$.

For ordinals $\xi,\eta$ define $\operatorname{Step}(\xi,\eta)$ to mean that $\omega<\xi<\eta$, both indices are limit ordinals, and $J(V_\xi,V_\eta)$ holds. For every limit $\xi>\omega$ there is an $\eta$ with $\operatorname{Step}(\xi,\eta)$. Separate the positive inputs from $V_\xi$, collect witnesses by $\Pi_2$-Collection, and take a larger limit level containing the collecting set. Larger limit ordinals exist in this base. Bounded Collection on $\omega$ collects the finite successor sequences starting at any given ordinal $\xi$, whose endpoints have supremum $\xi+\omega$. If $X^{\prime}\subseteq X$ and $Y\subseteq Y^{\prime}$, then $J(X,Y)$ implies $J(X^{\prime},Y^{\prime})$.

\emph{Collecting the finite chains.}
Start at a limit ordinal $\xi_0>\max\{\rho,s,\omega\}$. For each $n\in\omega$, full induction gives indices $\xi_0,\ldots,\xi_n$ with $\operatorname{Step}(\xi_i,\xi_{i+1})$ for each $i<n$. A certificate $c$ is the pair consisting of the sequence of its $n+1$ indices and the hierarchy graph through its last index. Write $c=\langle f,h\rangle$ for a proposed certificate. Besides the format and domain checks, $P(n,c,\xi_0)$ requires $f(0)=\xi_0$, $\mathcal H(f(n),h)$, that all $f(i)$ are limit ordinals above $\omega$, and
\[
 \forall i\in n\;\bigl[f(i)<f(i+1)\ \land\
                 J\bigl(h(f(i)),h(f(i+1))\bigr)\bigr].
\]
The test $P$ is ordinary $\Pi_3$. The hierarchy check is $\Pi_1$. With the graph given, form universally quantified implications whose antecedents specify the indices and graph entries and whose consequents are the $\Pi_3$ formulas for the successive pairs. Require by a bounded formula that $c$ is a pair. Quantify its coordinates universally with the decoding equation as antecedent, without adding a leading existential block. The fixed instance used is
\begin{equation}\label{suit-omega-instance}
 \forall \xi_0\,\bigl[(\forall n\in\omega\,\exists c\,P(n,c,\xi_0))\to
       \exists C\,\forall n\in\omega\,\exists c\in C\,P(n,c,\xi_0)\bigr].
\end{equation}
Fixed coding parameters are understood. Choose one ordinal $\lambda$ strictly above every index in the valid certificates in $C$, by containment in the hierarchy and transitivity.

The collected chains need not extend one another. Form the set $\{(\xi,\eta)\in\lambda^2:\operatorname{Step}(\xi,\eta)\}$. Starting with $\xi_0$, choose the least $\eta<\lambda$ related to the current index by $\operatorname{Step}$. To see why this recursion continues, fix any length $n$ and a certified chain $a_0,\ldots,a_n$ of that length in $C$. Its first index is $\xi_0$. If the least-choice index $\ell_i$ has been constructed and $\ell_i\le a_i$ for $i<n$, then $a_{i+1}>\ell_i$ and $J(V_{\ell_i},V_{a_{i+1}})$ holds by shrinking the source. Hence the least next choice below $\lambda$ exists and satisfies $\ell_{i+1}\le a_{i+1}$. Induction gives a least-choice history through $n$. Separate the finite histories following this rule from $\mathcal P(\omega\times\lambda)$ and take their union. This produces a single increasing sequence $(\xi_i:i\in\omega)$. In particular \eqref{suit-omega-instance} collects finite sequences satisfying the displayed condition together with their hierarchy graphs. Taking the least possible next index gives sequences agreeing on their common domains.

\emph{Truth and Collection at the limit.}
Put $t=\sup_i\xi_i$. Then $t>\rho,s$ and
\[
                           V_t\prec_{\Sigma_3}V
\]
for prenex formulas with all parameters in $V_t$. Given such a parameter tuple, some $V_{\xi_i}$ contains the code of the instance with that tuple. If a prenex $\Sigma_i$ formula for $1\le i\le 3$ holds in $V$, the next level contains an ambient witness to its matrix. Start with bounded absoluteness. Inductively suppose there is agreement for the matrices with one fewer block. The induction hypothesis transfers the matrix of a witness from $V$ to $V_t$, and transfers it back to $V$ for any witness in $V_t$. Negation gives the dual clauses. This proves the assertion simultaneously on codes of these fixed complexity classes. The uniform bounded truth test evaluates its matrix correctly within each limit level, since each needed tuple and the data for evaluating it in an earlier level are available there.

This agreement gives $N^{V_t}=N$ and $F^{V_t}=F$. For internal $\Pi_2$-Collection, suppose a relation with parameters is total on $a\in V_t$ inside $V_t$. Choose $\xi_i$ high enough to contain $a$, the parameters, and the codes of their tuples with each $x\in a$. The code of the fixed formula and the tuples belong to some $V_{\xi_i}$ because a limit level is closed under finite tuple formation. Agreement on the existential $\Sigma_3$ tests gives ambient witnesses for every such $x$. By $J(V_{\xi_i},V_{\xi_{i+1}})$ each instance has a witness in $V_{\xi_{i+1}}$. Agreement on its $\Pi_2$ matrix shows that it is also a witness in $V_t$. If a witness is represented as a tuple, transitivity puts its value coordinates in $V_{\xi_{i+1}}$ as well. Thus $V_{\xi_{i+1}}\in V_t$ itself is a collecting set. Full Separation in $V_t$ follows by ambient Separation using satisfaction for the set $V_t$. The subsets obtained belong to this level. Hierarchy graphs through each earlier ordinal, choice functions on families in the level, and the other base witnesses belong to the level by its closure under constructions that increase set rank by at most a fixed finite ordinal. Consequently $V_t\models T_2$ and $\su(t)$. Since $\rho$ was arbitrary, we have proved $\unb$.
\end{proof}

\subsection{The Replacement upper bound}\label{suit-repl}
Collection in \eqref{suit-omega-instance} permits several histories for the same length. For Replacement the history must already be unique when the axiom is applied. We show that choosing the least $\eta$ with $\operatorname{Step}(\xi,\eta)$ preserves the necessary formula complexity.

\begin{proof}[Proof of the Replacement upper bound in Theorem~\ref{suit-sharp}]
First work over $T_2$. We use closure of ordinary prenex classes for indices $0\le i\le 3$ under bounded quantification in this base. For a matrix of smaller quantifier complexity $H$, move a bounded universal past an existential block by collecting on its domain.
\[
 \forall i\in a\,\exists z\,H(i,z)
   \longleftrightarrow
 \exists b\,\forall i\in a\,\exists z\in b\,H(i,z).
\]
For index $k+1$ use $\Pi_k$-Collection and normalize the remaining bounded combination by the induction hypothesis for index $k$. Negation gives the dual case. Bounded existential quantification at an existential block and finite conjunctions and disjunctions within one class admit the usual direct prenex forms. In particular any Boolean combination of $\Pi_2$ formulas has both $\Sigma_3$ and $\Pi_3$ forms, also after set-bounded quantification.

Suppose $J(X,Y)$ holds, with $X=V_\xi$ and $Y=V_\eta$. For a lower candidate target $Z=V_\gamma$, the failure of $J(X,Z)$ is now equivalent to
\[
 \exists p\in X\,\exists w\in Y\
            [Q(p,w)\ \land\ \forall z\in Z\,\neg Q(p,z)].
\]
The hypothesis $J(X,Y)$ justifies the bound $w\in Y$. With the hierarchy supplied, this is a bounded combination of $\Pi_2$ and $\Sigma_2$ tests. Requiring it for every limit $\gamma$ strictly between $\xi$ and $\eta$ still has a $\Pi_3$ form. Conjoin that condition with the $\Pi_3$ formula for $\operatorname{Step}(\xi,\eta)$. Thus the assertion that $\eta$ is the least ordinal related to $\xi$ by $\operatorname{Step}$ is also $\Pi_3$. A certificate consisting of the least-step history of length $n$ and the unique hierarchy through its endpoint is now unique. There is one for each $n$ by induction. Its test is still $\Pi_3$ by the same universal quantification over decoded tuples as in \eqref{suit-omega-instance}. Let $P_{\min}(n,c,\xi_0)$ be this test, keeping as $c$ just the finite sequence of indices paired with the unique hierarchy through its last index. All auxiliary syntax data are fixed. The required instance, universally closed in $\xi_0$, is
\[
 \begin{aligned}
   &\bigl(\forall n\in\omega\,\exists!c\,P_{\min}(n,c,\xi_0)\bigr)\\
   \longrightarrow\;&\exists C\,\forall c\,\bigl(c\in C\longleftrightarrow
                         \exists n\in\omega\,P_{\min}(n,c,\xi_0)\bigr).
 \end{aligned}
\]
Its premise holds for every permitted starting height. The histories in its range agree on overlaps. By containment in the hierarchy they all lie in a common level, from which their sequence graphs can be separated; their union is the required $\omega$-sequence. The argument at the limit in Section~\ref{suit-coll} now gives a suitable level.

It remains to pass from the base $R_3$ to $T_2$. Induct through $k=0,1,2$ to obtain $\Pi_k$-Collection from the available $\Pi_{k+1}$-Replacement and the Collection schemes of smaller index. If $Q(x,y,p)$ of class $\Pi_k$ is total on $a$, replace each $x\in a$ by the unique pair $(\alpha,h)$ consisting of the least ordinal $\alpha$ with a witness in $V_\alpha$ and the hierarchy graph through $\alpha$. With $h$ supplied, require
\[
  \exists y\in h(\alpha)\,Q(x,y,p),\qquad
  \forall\gamma<\alpha\,\forall y\in h(\gamma)\,\neg Q(x,y,p).
\]
The two tests are respectively $\Pi_k$ and $\Sigma_k$ after bounded normalization using the already obtained Collection schemes of smaller index. For $k=0$ they are bounded directly. Their conjunction with the $\Pi_1$ hierarchy check has a $\Pi_{k+1}$ form. Pair well-formedness is bounded, and the coordinates can be universally quantified with their decoding equation as antecedent. A witness to $Q$ gives an upper bound for the search by containment in the hierarchy, and full Separation below that bound gives the least index. Thus the relation on $a$ is total and functional. The range supplied by Replacement consists of the pairs $(\alpha,h)$. A transitive level containing the range contains each $h(\alpha)$ and all its elements, so it collects witnesses for $Q$ on $a$. This proves $\Pi_k$-Collection. The three induction steps give $R_3\vdash T_2$ in the sense that all axioms of $T_2$ are provable there. Applying the single Replacement instance just proved sufficient gives $R_3\vdash\unb$.
\end{proof}

\subsection{One suitable level and arbitrarily high suitable levels}\label{suit-one-many}
The upper bounds place $\one$ and $\unb$ at the same least sufficient index in each sequence of axiom schemes. To distinguish them as axioms, evaluate the suitability predicate on the predecessors of the first two suitable levels.

\begin{lemma}[Suitability below a suitable height]\label{suit-absolute}
Already in $T_2$, if $\su(t)$, the level $V_t$ computes the ambient $N,F,s$. For every $\eta<t$,
\[
                 V_t\models\su(\eta)\quad\longleftrightarrow\quad\su(\eta).
\]
\end{lemma}
\begin{proof}
Agreement on $N,F$ is part of suitability. The level $V_t$ contains $s$ and every actual eventual output. Its levels $V_\beta$ for $\beta<t$ and their individual satisfaction tables belong to $V_t$ and agree with ambient satisfaction. For each code in $F$ the actual output is unique at every $\beta\in[s,t)$, so it is also the internal eventual output. Thus $s$ is a common stage in $V_t$. If $0<b<s$, there must be a failure of a sentence or of a prescribed value at some index in $[b,s)$; otherwise $b$ would be an ambient common stage. Such a failure is witnessed in $V_t$. Therefore its internal least common stage is $s$.

If $\eta\le s$ or $\eta$ is a successor, both evaluations of $\su(\eta)$ are false. For each remaining $\eta<t$, testing $V_\eta\models T_2$ uses the same level and the same arithmetic on the integer codes. The hierarchy, assignments and satisfaction table for that level all belong to $V_t$. Lemma~\ref{tables} therefore gives the same answer to satisfaction of the axioms in both structures. The two eventuality predicates interpreted in the set $V_\eta$ also agree between the two surroundings, by the same satisfaction calculation. The external reference values used for comparison are $N,F,s$, just shown to agree. This gives the equivalence.
\end{proof}

\begin{example}[Zero, one, or any fixed finite number]\label{suit-count}
In $\ZFC$ let $t_0=t_{\min}$ and let $t_1$ be the next suitable height. They exist by Theorem~\ref{least-suitable}. By Lemma~\ref{suit-absolute},
\begin{align*}
 V_{t_0}&\models T_2+\neg\one,\\
 V_{t_1}&\models T_2+\one+\neg\unb .
\end{align*}
Indeed $V_{t_0}\models\neg\exists\eta\in\Ord\,\su(\eta)$. As an ordinal, $t_0$ is absent from $V_{t_0}$. In $V_{t_1}$ it belongs to the domain and satisfies the suitability predicate, and no other ordinal in the domain does. Taking $\rho=t_0$ refutes $\unb$ inside $V_{t_1}$. Exactly $k$ ordinals satisfy the suitability predicate within the $(k+1)$-st suitable level for each fixed finite $k$.

The first level witnesses the nonprovability $T_2\nvdash\one$. Full Separation together with $\Pi_2$-Collection proves $\Pi_2$-Replacement: given a total functional $\Pi_2$ relation, separate its exact range from a collecting set. Thus the same level models $R_2+\neg\one$, completing the lower bounds of Theorem~\ref{suit-sharp}. The second level witnesses $T_2+\one\nvdash\unb$.
\end{example}

\begin{theorem}[Consistency strength of the two existence assertions]\label{suit-consistency}
If $T_3$ is consistent, the following inequalities are strict:
\[
      T_2\ <_{\rm con}\ T_2+\one\ <_{\rm con}\ T_2+\unb\
          <_{\rm con}\ T_3.
\]
Here $<_{\rm con}$ is the comparison over $\mathsf{PRA}$ defined in Section~\ref{strength}.
\end{theorem}
\begin{proof}
In $T_2+\one$, any suitable level is a transitive set model of $T_2$. In $T_2+\unb$, choose two suitable heights $\eta<t$. Lemma~\ref{suit-absolute} gives $V_t\models T_2+\one$, with $\eta$ as an internal witness.

For the last inequality, work in $T_3$ and choose a $\Sigma_3$-correct suitable $V_t$ by the construction in Section~\ref{suit-coll}. Use the actual sets $s,N,F$ and the recursive set $A$ of axiom codes of $T_2$ as parameters, all in $V_t$. For each given $\rho$, the assertion that some suitable height exceeds $\rho$ now has a $\Sigma_2$ presentation \emph{in these parameters}. Exhibit a limit $\eta>\max\{\rho,s\}$, its hierarchy, and the satisfaction, assignment and arithmetic tables for $V_\eta$. The hierarchy check is ordinary $\Pi_1$, and the implications expressing the recursion clauses on supplied tables are bounded. Check all axioms by bounded quantification over $A$ and both fixed code tests on $\omega$ against the supplied reals $N,F$. This gives the claimed complexity, without placing the definition of $s$ or the global definitions of $N,F$ inside the test. For each $\rho<t$ the assertion holds in $V$ by the upper bound. By $\Sigma_2$ agreement it holds in $V_t$. The level $V_t$ computes the supplied $s,N,F$ correctly by Lemma~\ref{suit-absolute}; it also has the same arithmetic test defining $A$. Thus $V_t\models T_2+\unb$.

We have therefore proved the following implications by exhibiting transitive set models:
\begin{align*}
 T_2+\one&\vdash\Con(T_2),\\
 T_2+\unb&\vdash\Con(T_2+\one),\\
 T_3&\vdash\Con(T_2+\unb).
\end{align*}
Here we use formal soundness for set satisfaction as in Theorem~\ref{strict}. The axiom inclusions and the fixed derivations of $\one$ from $\unb$ and of $\unb$ in $T_3$ give primitive recursive proof translations. If primitive recursive arithmetic proved a reverse consistency implication, the stronger theory would prove its own consistency, contradicting G\"odel's second incompleteness theorem under the hypothesis \cite[\S3.7]{Enderton}. This proves all three strict comparisons.
\end{proof}

The second inequality describes the additional strength of unboundedness. A universe with one suitable level contains a model of $T_2$. A universe with arbitrarily high suitable levels can take a second such level as a model of $T_2$ that already contains the first. Under $\Con(\ZFC)$, Theorem~\ref{strict} also places $T_3$ strictly below $\ZFC$ in consistency strength.

\section{Finite and countably infinite families of suitable levels}\label{suit-families}

What changes if we require two suitable levels, or ten, or one for each natural number?
The following distinction enters at the passage from finite lists to lists of length $\omega$. A theory can have an
axiom for each standard integer, while a single sentence of the theory can quantify
over all the integers of the model. We compare these requirements over the same base
$T_2$, with the axiom list in Definition~\ref{suitable-def}. Throughout this section,
a sequence in a model means a function whose graph is a set in that model.

\subsection{The finite axioms and the uniform sentence}

For an ordinal $\alpha$, let $A(\alpha)$ abbreviate the following fixed formula in
the membership language:
\[
 \exists f\,\bigl[f\text{ is a function}\ \land\ \operatorname{dom}(f)=\alpha
     \ \land\ \forall i\in\alpha\,\su(f(i))
     \ \land\ \forall i,j\in\alpha\,(i<j\to f(i)<f(j))\bigr].
\]
Here $\su$ is the predicate of Definition~\ref{suitable-def}. Thus $A(1)$ is equivalent
to $\one$, and $A(\omega)$ asserts the existence of an increasing sequence of
suitable heights. For each standard integer $k\ge 0$, let $\bar k$ be its numeral.
The complete axiom lists of the theories to be compared are given by adjoining the
displayed axioms to $T_2$:
\[
\begin{aligned}
 S_k &= T_2+\{A(\bar j):0\le j\le k\},&
 S_{\mathrm{fin}} &= T_2+\{A(\bar j):j\in\mathbb N\},\\
 S_\omega &= T_2+A(\omega),&
 S_{\mathrm{unb}} &= T_2+\unb .
\end{aligned}
\]
Restriction of the witnessing function shows that $S_k$ is deductively equivalent to
$T_2+A(\bar k)$. In particular $S_0$ is just $T_2$ up to deductive equivalence.
The union $S_{\mathrm{fin}}=\bigcup_{k<\omega} S_k$ has a recursive enumeration of
its extra axioms. The $j$ in this enumeration is an index in the metatheory.
Compare it with the bound variable in the single object-language sentence
\begin{equation}\label{suit-uniform-sentence}
                       I\ \equiv\ \forall n\in\omega\,A(n).
\end{equation}
In a model $M$, this quantifier ranges over $\omega^M$. Thus $I$ implies each
standard instance by substitution. For the converse, even proving every instance
separately supplies no first-order inference with all of them as premises.

To prove the nonimplication in ambient $\ZFC$, number the
suitable heights in increasing order starting with $t_0=t_{\min}$, and for now
take any finite initial segment. A proposed proof of $I$ from $S_{\mathrm{fin}}$
would use finitely many extra axioms, all indexed by some $j\le k$. Use $k=0$
if it uses none. The level $V_{t_k}$ satisfies $T_2$ and has exactly its $k$
suitable predecessors by Example~\ref{suit-count}. It satisfies every axiom used
by this proof, yet it falsifies $A(k+1)$ and hence $I$. Soundness rules out the
proof. For example, a proof using only the assertions for one, two and three
levels can be interpreted in $V_{t_3}$, where the assertion for four fails.
This argument gives a countermodel for each proposed proof.
Example~\ref{suit-nonstandard-count} below gives a single model of the whole scheme
in which $I$ fails.

\subsection{Collecting the finite lists}

\begin{lemma}\label{suit-pack}
\[
         T_2\vdash \unb\longrightarrow I,
       \qquad T_2\vdash I\longleftrightarrow A(\omega).
\]
\end{lemma}
\begin{proof}
Assume $\unb$. The empty function witnesses $A(0)$. Given a list witnessing
$A(n)$, take a suitable height above its last entry, or any suitable height
if $n=0$, and append it at index $n$. Induction on $\omega$ gives $I$. If
$f$ witnesses $A(\omega)$, the restrictions $f\upharpoonright n$ give $I$ as well.

Suppose now that $I$ holds. The point that requires Collection is finding
\emph{one ordinal} below which all finite lengths can be witnessed. Fix the
sets $s,N,F$ of Section~\ref{suit-strength} and the set
$D\subseteq\omega$ of codes of the axioms of $T_2$. With these fixed
parameters the following presentation is available uniformly in $n$:
\begin{equation}\label{suit-list-certificate}
 A(n)\ \longleftrightarrow\ \exists c\,P(n,c;s,N,F,D)
       \qquad(n\in\omega),\qquad P\in\Pi_1 .
\end{equation}
Here is the verification. For $n>0$, $c$ supplies an increasing list of $n$
limit ordinals greater than $s$, the hierarchy through the largest, and the
simultaneous satisfaction table for its nonempty levels, with the syntax
and assignment data of Lemma~\ref{tables}. At every listed $\xi$ require
the table for $V_\xi$ to mark each sentence coded in $D$ true. For each
$e\in\omega$ require its entries for the two fixed formulas $\mathsf N[e]$
and $\mathsf F[e]$ to agree with $e\in N$ and $e\in F$, respectively.
All these checks range over supplied sets. The hierarchy check is ordinary
$\Pi_1$: at a successor it requires every subset of an earlier level to
belong to the next one. Its unbounded universal variable can be placed in
front of the bounded checks. After verifying the tuple format by a bounded formula, quantify its coordinates universally with the bounded decoding formula as antecedent.
This gives the ordinary $\Pi_1$ presentation asserted in
\eqref{suit-list-certificate}. The hierarchy through the maximum and a single
table for all levels exist by the hierarchy axiom and Lemma~\ref{tables}, so
every list of suitable heights has such a certificate. Conversely, correctness of the
hierarchy and the satisfaction clauses makes every certified entry suitable.
Use a fixed empty certificate for $n=0$.

Suppress the fixed parameters of $P$. The instance
\[
 (\forall n\in\omega\,\exists c\,P(n,c))
       \ \longrightarrow\ \exists C\,\forall n\in\omega\,
                            \exists c\in C\,P(n,c)
\]
of ordinary $\Pi_1$-Collection is available in $T_2$ by padding. Take
$C\in V_\lambda$ by containment in the hierarchy. Transitivity places every listed
height in every valid certificate in $C$ below $\lambda$. Full Separation gives
\[
                       X=\{\xi\in\lambda:\su(\xi)\}.
\]
For each $n\in\omega$ there are $n$ distinct entries in $X$. To enumerate
its first $\omega$ members within $T_2$, start with the empty list and append
the least member of $X$ unused so far. A list of length $n$ leaves a member
unused because $X$ has $n+1$ distinct entries. Induction therefore gives a
unique such history of each finite length. Each history is a subset of
$\omega\times X$. Separate all these histories from $\Pow(\omega\times X)$
and take their union. Uniqueness makes them agree on their common domains,
and the least-unused rule makes their union strictly increasing. This set
witnesses $A(\omega)$.
\end{proof}

\subsection{The strict comparisons}

\begin{theorem}[Consistency strengths for finite lists, the union of their theories and lists of length $\omega$]\label{suit-finite-chain}
Assume $S_{\mathrm{unb}}$ is consistent. For every standard $k\ge0$,
\[
  S_k <_{\rm con} S_{k+1} <_{\rm con} S_{\mathrm{fin}}
      <_{\rm con} S_\omega <_{\rm con} S_{\mathrm{unb}} .
\]
Here $<_{\rm con}$ is the comparison over $\mathsf{PRA}$ defined in
Section~\ref{strength}. The axiom $I$ gives the same theory over $T_2$
as $A(\omega)$. Consistency of $T_3$ suffices for the hypothesis by
Theorem~\ref{suit-consistency}.
\end{theorem}
\begin{proof}
\emph{One more suitable height.}
Work in $S_{k+1}$ and choose suitable $a_0<\cdots<a_k$. The level $V_{a_k}$
satisfies $T_2$ and, by Lemma~\ref{suit-absolute}, recognizes each $a_i$
for $i<k$ as suitable. Their finite list belongs to $V_{a_k}$: if $k>0$,
the largest entry is $a_{k-1}$, and the fixed finite number of extra levels
for the graph still lies below the limit $a_k$. For $k=0$ use the empty
list. Thus $V_{a_k}\models S_k$, and formal soundness yields
$S_{k+1}\vdash\Con(S_k)$. In particular $S_{\mathrm{fin}}$ proves
$\Con(S_j)$ for every fixed standard $j$, using the axiom at $j+1$.

\emph{One sequence and the whole scheme.}
Work in $S_\omega$ with a witness $f$ for $A(\omega)$. For every
$m\in\omega$, $V_{f(m)}\models T_2$ and $f\upharpoonright m\in V_{f(m)}$.
Indeed, for $m>0$ its entries are bounded by $f(m-1)$, which exceeds
$\omega$. With Kuratowski pairs the graph has rank at most $f(m-1)+3$.
This bound is independent of the length $m$ and is strictly below the
limit $f(m)$. For $m=0$ the graph is empty. Lemma~\ref{suit-absolute}
then shows that $V_{f(m)}$ satisfies $A(j)$ for every $j\le m$.

Now let $p$ be any internally coded purported proof of a contradiction from
$S_{\mathrm{fin}}$. Its axiom certificates identify the indices $j$ for the
instances $A(\bar j)$ that it uses. Take their finite maximum $m$, or take
$m=0$ if the proof uses none. Every base axiom in the proof holds in
$V_{f(m)}$ by suitability. Each extra axiom holds there by the preceding
paragraph: for the fixed formula $A(x)$ the substitution lemma identifies
satisfaction at $j$ with satisfaction of its numeral instance. More explicitly,
the numeral notation expands by a primitive recursive operation, and
induction on $j$ verifies in the set structure that its numeral denotes
the finite ordinal $j$. The proof check, the maximum, the substitution check,
and soundness by induction on proof lines all take place inside $S_\omega$.
They therefore apply even to codes with indices nonstandard from outside the
model. A contradiction cannot be the last line, and hence
$S_\omega\vdash\Con(S_{\mathrm{fin}})$.

\emph{Unboundedly many heights.}
In $S_{\mathrm{unb}}$, Lemma~\ref{suit-pack} first gives a sequence $f$.
By containment in the hierarchy and $\unb$ choose a suitable $t$ so high that
$f\in V_t$. The graph in $V_t$ has the same domain and order, and all its
entries qualify there by Lemma~\ref{suit-absolute}. Thus
$V_t\models S_\omega$ and $S_{\mathrm{unb}}\vdash\Con(S_\omega)$.

For each displayed comparison the stronger theory therefore proves the
consistency of the weaker theory. For the forward consistency implication
in $\mathsf{PRA}$ use inclusion of axioms or the indicated fixed derivations.
In particular, translating an $S_{\mathrm{fin}}$-proof into $S_\omega$
replaces each extra axiom by an instantiation of the one proof of $I$.
This translation is primitive recursive in the proof code. Each stronger
theory interprets $\mathsf{PRA}$ on its natural numbers. If
$\mathsf{PRA}$ proved the reverse consistency implication, the stronger
theory would consequently prove its own consistency, contrary to G\"odel's
second incompleteness theorem under the hypothesis~\cite[\S3.7]{Enderton}.
The assertion about $T_2+I$ is Lemma~\ref{suit-pack}.
\end{proof}

\subsection{Suitable heights in the distinguishing models}

The following examples use ambient $\ZFC$, where suitable heights are
unbounded by Theorem~\ref{least-suitable}. Write $t_n$ for the $(n+1)$-st
suitable height. This sequence exists in the surrounding universe by recursion
on $\omega$, choosing the least suitable height above the preceding one.

\begin{example}[Every standard finite count, with an internally finite total]\label{suit-nonstandard-count}
Add to $S_{\mathrm{fin}}$ the single sentence
\[
 \exists m\in\omega\ \exists g\,\bigl[
  g\text{ is an injection with domain }m\ \land\
  \forall\xi\,(\xi\in\operatorname{ran}(g)
                    \leftrightarrow (\xi\in\Ord\land\su(\xi)))\bigr].
\]
Every finite part of this theory holds in some $V_{t_k}$: take $k$ at least
as large as every scheme index present. There the list of precisely the $k$
suitable predecessors witnesses the extra sentence with $m=k$. First-order
compactness gives a model $M$ of the whole theory~\cite[\S2.6]{Enderton}.
In $M$ the bijective count $m$ exceeds each standard numeral, since
$A(\overline{j+1})$ holds for every standard $j$. But $M$ cannot have $m+1$
distinct suitable heights, by the finite pigeonhole principle inside $M$.
Ordering the $m$ suitable heights and taking initial segments gives $A(n)$
for every $n\le m$ in $\omega^M$. Every longer list would have an initial
segment of length $m+1$. Thus $M\models S_{\mathrm{fin}}+\neg I$, and
$m+1$ is the least $n\in\omega^M$ for which $A(n)$ fails.
\end{example}

Every $\omega$-standard model of $S_{\mathrm{fin}}$ satisfies $I$, because
each member of its $\omega$ is named by a standard numeral. By
Lemma~\ref{suit-pack} it also has an increasing $\omega$-sequence. This
explains why the proof of $\Con(S_{\mathrm{fin}})$ used a different level for
each proof as needed. Suppose a consistent $S_\omega$ proved that a transitive
set model of $S_{\mathrm{fin}}$ exists, with satisfaction of the recursively
enumerated axioms expressed internally. Such a model shares the surrounding
$\omega$. Uniform substitution for $A(x)$ would therefore give $I$ in that
model, and Lemma~\ref{suit-pack} would make it a model of $S_\omega$.
Formal soundness would give $\Con(S_\omega)$ inside $S_\omega$, contradicting
the second incompleteness theorem.

\begin{example}[Exactly $\omega$ suitable predecessors, with an ordinal bound]\label{suit-exact-omega}
Let $\gamma=\sup_{n<\omega}t_n$ in the surrounding universe. The only suitable
heights below $\gamma$ are the $t_n$. If $\gamma$ were suitable, then
Lemma~\ref{suit-absolute} and their cofinality would give $V_\gamma\models\unb$.
Lemma~\ref{suit-pack} would then place an increasing $\omega$-sequence of
these heights in $V_\gamma$. Every infinite subsequence of this particular
list is cofinal in $\gamma$, whereas the entries of any function in $V_\gamma$
are bounded in rank below $\gamma$. Hence $\gamma$ is unsuitable.

Let $d$ be the first suitable height above $\gamma$. The Kuratowski pair
$\langle n,t_n\rangle$ has rank $t_n+2$, so the graph $n\mapsto t_n$ has rank
$\sup_n(t_n+3)=\gamma$. It belongs to $V_d$. By Lemma~\ref{suit-absolute}
the suitable heights in $V_d$ are exactly these $t_n$, and $\gamma\in V_d$
bounds them all. Consequently
\[
                 V_d\models T_2+A(\omega)+\neg\unb .
\]
This is the first suitable level with exactly $\omega$ suitable predecessors.
It gives a transitive example of the gap between a set-sized sequence and
unboundedness.
\end{example}

\begin{corollary}[One further suitable height]\label{suit-omega-successor}
Let $S_{\omega+1}=T_2+A(\omega+1)$. Assuming consistency of $S_{\mathrm{unb}}$,
\[
                 S_\omega <_{\rm con} S_{\omega+1}
                           <_{\rm con} S_{\mathrm{unb}} .
\]
\end{corollary}
\begin{proof}
If $f$ witnesses $A(\omega+1)$, its last height $t=f(\omega)$ is suitable.
For every $n\in\omega$, the finite prefix $f\upharpoonright n$ belongs to
$V_t$ by the same rank bound as in Theorem~\ref{suit-finite-chain}, and its
entries are recognized there. Hence $V_t\models I$. By Lemma~\ref{suit-pack},
$V_t$ itself contains a sequence witnessing $A(\omega)$, even if the given
$\omega$-prefix is cofinal in $t$. This produces a set model of $S_\omega$
in $S_{\omega+1}$. In $S_{\mathrm{unb}}$, obtain an $\omega$-sequence, take
a suitable height above its graph and all its values, and append that height.
Choose a further suitable level containing the extended graph. It satisfies
$S_{\omega+1}$ by Lemma~\ref{suit-absolute}. For the forward proof translations,
restriction gives $A(\omega)$ from $A(\omega+1)$, and the construction just
given derives $A(\omega+1)$ from $\unb$. The two set models give the reverse
nonprovabilities by the same incompleteness argument as in
Theorem~\ref{suit-finite-chain}.
\end{proof}

\section{How much mathematics is inside?}\label{practice}

Two questions concern the use of these structures in ordinary mathematics. If an analyst quantifies over \emph{all} subsets of a space, does that quantifier range over the intended subsets? If one witness exists for each member of a set, can the mathematician form a set of witnesses and continue the argument? The answers depend both on the choice of universe and on the ranks of the witnesses. We work in ambient $\ZFC$ for the comparisons in this section.

\subsection{Actual objects and full ranges of quantification}

A countable $M\models N$ satisfies the structural condition of Lemma~\ref{struct}. Its interpreted arithmetic satisfies every true first-order arithmetic sentence. It can nevertheless have an integer above every standard numeral. To see this, add one constant $c$ to the membership language and require $c\in\omega^M$ and $\bar n\in c$ for each standard $n$, using the natural definition of $\omega$. Every finite list is realized in a sufficiently high level by choosing $c$ to be a sufficiently large finite ordinal. Compactness gives a countable model of the entire list together with $N$. Similarly, only countably many elements can occur in its interpreted real field. A claim about the actual real numbers and all their subsets therefore calls for the construction using a transitive hierarchy level.

\begin{proposition}[Finite types over any given sets]\label{finite-types}
Let $\lambda>\omega$ be a limit ordinal and let $X_1,\ldots,X_m\in V_\lambda$. Starting from these sets, form domains by finitely many applications of pairing, finite Cartesian product, power set and function-set formation $(X,Y)\mapsto Y^X$. Each resulting domain is an element of $V_\lambda$ and is computed there exactly as in $V$. For any formula $\theta$ whose quantifiers range over these specified domains, with parameters in them and the same specified relations and operations in $V_\lambda$,
\[
                 V_\lambda\models\theta\quad\longleftrightarrow\quad
                 V\models\theta .
\]
This includes second- and higher-order quantification of any fixed finite type when the relation and function types in question have been included.
\end{proposition}
\begin{proof}
Choose $\alpha<\lambda$ containing the initial objects in $V_\alpha$. Each power set uses one additional level; pairing and a product of two sets with Kuratowski coordinates use a fixed finite number. A function $X\to Y$ is a subset of $X\times Y$ whose graph satisfies the membership-bounded conditions for being single-valued and total. Both structures have every such subset, and the set of all such graphs lies in a further fixed finite number of levels. Every finite increase of $\alpha$ still lies below the limit $\lambda$. Induction on the construction gives equality of the domains. Atomic statements on the shared objects agree, and each quantified variable now ranges over exactly the same set. Induction on $\theta$ proves the assertion.
\end{proof}

The proposition applies to $V_u$, $V_s$ and every suitable $V_t$, including $V_{t_{\min}}$. For the usual encodings obtained from $\omega$ in finitely many levels, already $V_{\omega+\omega}$ suffices. That level does not contain the ordinal $\omega+\omega$, whose existence is itself an eventual sentence. Ordinary finite-type mathematics and realizing the entire eventual theory thus make measurably different demands. Also, only countably many sets are outputs of parameter-free definitions, yet $V_s$ contains \emph{every} real: it contains the naturally presented set $\Pow(\omega)$ and is transitive. Most of its reals have no such individual definition.

\begin{example}[Completeness of the actual real line]
Take the real line of Dedekind cuts used in the introduction. Let $\mathcal A$ be any nonempty family of cuts with an upper bound $b$ in the inclusion order. Put $d=\bigcup_{a\in\mathcal A}a$. It is nonempty, is a subset of the proper cut $b$, and is downward closed. If $q\in d$, then $q\in a$ for some $a\in\mathcal A$, which contains a larger rational; hence $d$ has no greatest element. Each $a\in\mathcal A$ is contained in $d$, and any upper bound contains their union. Thus $d$ is the least upper bound. In $V_s$ the quantifier over $\mathcal A$ ranges over the full ambient $\Pow(\mathbb R)$ and the proof constructs the same cut. The spaces $\mathbb R^\omega$, $\mathbb R^{\mathbb R}$ and the subspace $C([0,1],\mathbb R)$ likewise have their usual elements. In particular, this conclusion specifies which families of cuts the completeness assertion quantifies over.
\end{example}

\begin{example}[Ideals and quotients]
Fix a ring $R$ whose carrier and operations belong to $V_s$. Every ideal is an element of the full $\Pow(R)$. The defining tests quantify over $R$ and the proposed subset, so the set of ideals is the same on both sides. For a two-sided ideal $I$, each coset $r+I$ is a subset of $R$, and $R/I$ is a subset of $\Pow(R)$. Its usual operations are again graphs in finite products. This gives the actual quotient ring and all its homomorphisms into a second fixed ring in $V_s$. The argument uses no definability assumption on $R$ or $I$ once they have been given in the level.
\end{example}

\begin{example}[Small diagrams]
Let $\mathcal C,\mathcal D\in V_s$ be small categories in the ambient set coding. A functor consists of maps between their object sets and their arrow sets satisfying the identity and composition equations. A natural transformation is a family of arrows indexed by the objects of $\mathcal C$, subject to equations indexed by its arrows. All these function sets and tests fall under Proposition~\ref{finite-types}. Thus the functor category $[\mathcal C,\mathcal D]$ has its actual objects and arrows in the level, and its code is in the level as well. If the proposed target is instead the category of \emph{all} sets of $V_s$, its collection of objects is $V_s$ itself. This category is available as a set-sized construction in the surrounding universe and cannot have that collection as a set inside $V_s$.
\end{example}

\subsection{A foundation for the working mathematician?}

For work over specified sets and their finite types, $V_s$ already suffices. An analyst can quantify over every ambient family of reals, and an algebraist can take the quotient by any ideal of a given ring. For proofs that also use the axioms of $T_2$, the answer to the foundational question is affirmative at $V_{t_{\min}}$. This one set retains those interpretations, recognizes which definitions stabilize, and supports every instance of ordinary $\Pi_2$-Collection. It even contains $V_s$ and identifies $s$ as its own least common stage.

The minimum depends on the axioms required. In ambient $\ZFC$, adding any given finite list of true axioms to the reflection argument of Theorem~\ref{least-suitable} gives arbitrarily high suitable levels satisfying that list. Within the weaker theories the distinction between choosing a level once and being able to choose a larger one is substantive. The second suitable level can identify its first suitable predecessor (Example~\ref{suit-count}). Even a universe containing an increasing $\omega$-sequence of suitable levels can have a set $V_\gamma$ containing every level in the sequence and no suitable height above $\gamma$ (Example~\ref{suit-exact-omega}). Thus a proof that must choose a suitable universe above an arbitrary given set uses a stronger assumption than the existence of this sequence. Merely increasing the height need not secure even bounded Collection, as Example~\ref{omega-limit-example} shows. For the additional requirement that the level itself satisfy full $\ZFC$, a strongly inaccessible $\kappa>s$, if one exists, gives $V_\kappa\models\ZFC$~\cite[Lemma~12.13]{Jech}. Such a cardinal is an additional assumption.

The axioms of $T_2$ are effectively enumerable. The eventual truths in $N$ are not. Given an arithmetic sentence $\sigma$, relativize it effectively to the natural presentation of arithmetic, obtaining $\sigma^*$. Exactly one of $\sigma^*$ and $(\neg\sigma)^*$ is eventual. An enumeration of $N$ would decide true arithmetic by waiting for the first of these two codes~\cite[Chapter~3]{Enderton}.

The intended subsets are always those of the surrounding hierarchy, which may have a different power set of $\omega$ from another universe. The proof-theoretic question concerns the axioms a theorem needs. Simpson treats examples from analysis and countable algebra, and McLarty formalizes the theorems of Grothendieck's SGA and derived categories at the strength of finite-order arithmetic~\cite{Simpson,McLarty}. Here a single $V_t$ must also contain every ambient subset of each of its sets and correctly recognize eventual truth along its hierarchy. Once the surrounding universe and the axioms have been fixed, the construction here gives a classical set in which to do that mathematics. The height $s$ guarantees the intended objects. The choice of $t_{\min}$ also guarantees the principles used to reason about them.

\paragraph{AI assistance.}
OpenAI's ChatGPT was used in developing and checking the arguments, consulting references and preparing the manuscript.

\end{document}